%% file: main.tex
\documentclass{article}

\input{zstyle/preamble}

\pagecolor{white}

\begin{document}

\maketitle
\thispagestyle{empty}

\begin{abstract} \noindent
We define a version of synthetic spaces based on the restricted lower central series, whose special fibre is Lie algebraic in nature. We study the EHP sequence in this category of synthetic spaces, which specialises to Curtis' algebraic EHP sequence; the latter is effectively machine computable. This endows the EHP spectral sequence with a $C\tau$-formalism. In a companion article with with Chris Vos, we use this to compute the orders of the $2$-primary unstable homotopy groups of odd spheres to stable stem $44$.
\end{abstract}

\begin{figure}[h!]
    \centering
    \includegraphics[width=\linewidth]{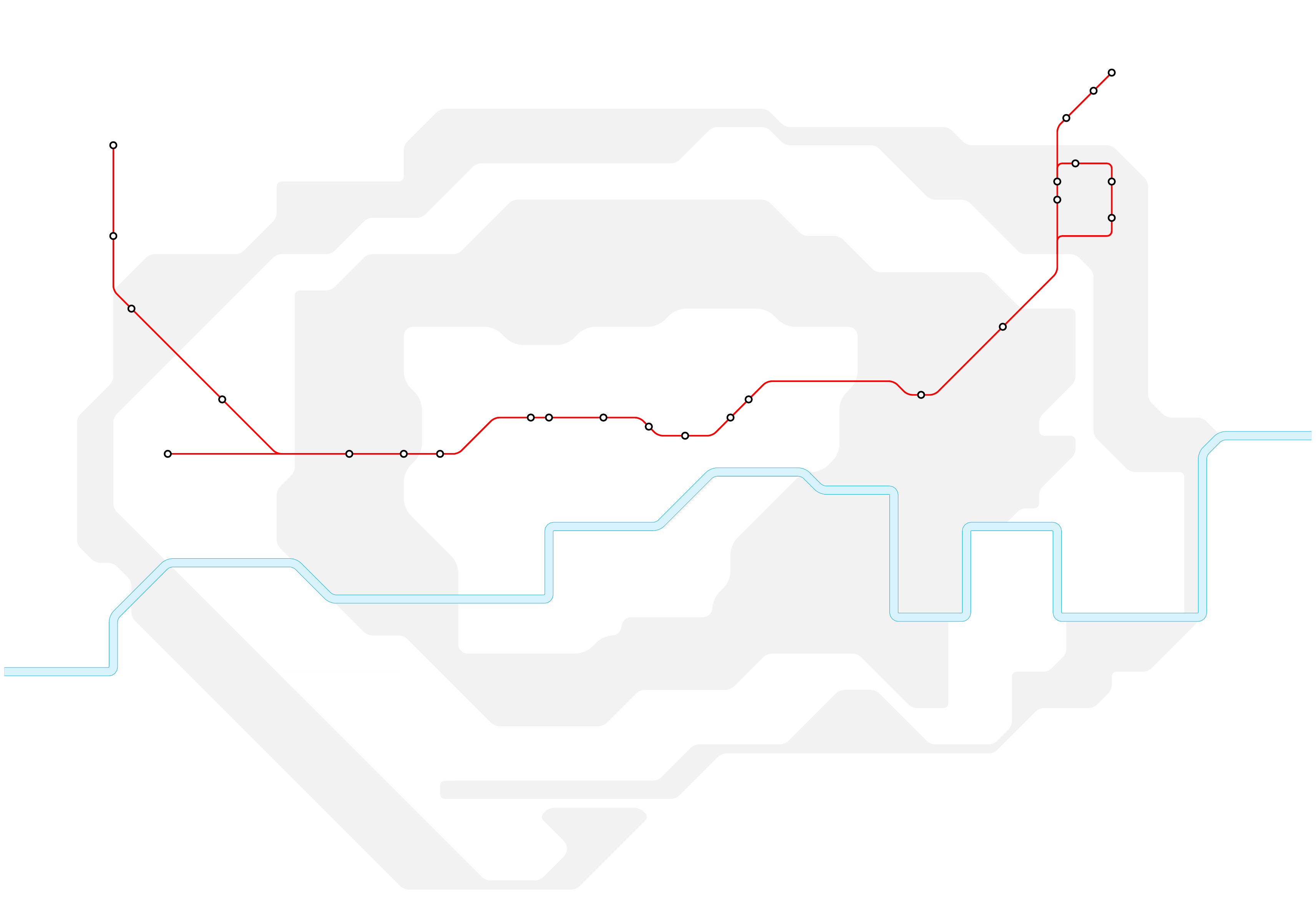}
\end{figure}

\vfill

{\scriptsize \textbf{Copyright notice:} To the greatest extent I am legally able, I refuse permission to input any of my work into LLMs or other `AI' systems, whether as training data, for personal use, or for any other purpose. For example, I exercise my right under Article 4(3) of Directive (EU) 2019/790 to opt out of the exception for TDM; I exercise similar rights whenever they apply in other jurisdictions.}

\newpage

\tableofcontents

\section{Introduction} \label{sec:intro}
\input{Sections/Intro}

\section{Some filtered algebra} \label{sec: weighted theories}
\input{Sections/Weighted_theories}

\section{Filtered basis theorems} \label{sec: filtered bases}
\input{Sections/Filtered_bases}

\section{Protosynthetic spaces} \label{sec: synthetic spaces}
\input{Sections/Synthetic_spaces}
\input{Sections/Synthetic_homotopy}

\section{The synthetic EHP sequence} \label{sec: EHP}
\input{Sections/EHP}

\begin{appendices}
\addtocontents{toc}{\protect\setcounter{tocdepth}{1}}
\crefalias{section}{appendix}

\section{\texorpdfstring{A toy example: $\theta_4$ in the SEHPSS}{Example: θ4}} \label{sec:example}
\input{Sections/Example.tex}

\section{Algebraic categories} \label{sec: algebraic categories}
\input{Sections/Algebraic_categories}

\section{D\'ecalage and successors}
\label{sec: filtrations}
\input{Sections/App_sseq}

\end{appendices}

\addcontentsline{toc}{section}{References}
\printbibliography

\end{document}

%% file: Sections/Intro.tex

Rationally, Quillen proved that DG Lie algebras provide a model for the homotopy theory of simply connected pointed spaces. It remains unclear whether Lie algebraic models exist in positive characteristic. By contrast, there \emph{do} exist a number of models for $p$-complete spaces as coconnective commutative algebras, either derived \cite{krizPadicHomotopyTheory1993,goerssSimplicialChainsField1995} or $\E_\infty$ \cite{mandellAlgebrasPadicHomotopy2001,yuanIntegralModelsSpaces2022,bachmannMathbbE_inftycoalgebrasPadic2024}. In either case, one must either work over a separably closed field, or otherwise record (as additional data) the fact that Frobenius acts as identity on the $\F_p$-cohomology of spaces. By contrast, the Milnor-Moore theorem relates restricted Lie algebras to commutative algebras with Frobenius acting as zero. One significant obstacle in defining a model of $p$-complete spaces as derived or spectral restricted Lie algebras is that one must reconcile the conditions $\Frob = 1$ and $\Frob = 0$.

In this article, we propose one approach. Rather than seeking a different category of Lie algebras, we define a category\footnote{That is, $(\infty,1)$-category} whose objects we view as providing a one-parameter deformation of any pointed connected space to a derived restricted Lie algebra. This fits with the deformation perspective of synthetic spectra, which has seen diverse recent applications \cite{pstragowskiSyntheticSpectraCellular2023,burklundBoundariesHighlyConnected2023,burklundAdamsDifferentialsClasses2025,devalapurkarSpherochromatismRepresentationTheory2025,patchkoriaAdamsSpectralSequences2026,burklundGaloisReconstructionArtin2026}. Our first result is the construction of a category with the desired properties.

\begin{defn} \label{def: intro deformations}
By a \define{one-parameter deformation}, we mean a category $\mathcal C$ equipped with the following:
\begin{enumerate}
    \item an endofunctor $[-1]$ and a natural transformation $\tau \colon [-1] \to \id$,
    \item a pair of monads $\tau^{-1}$ and $(-)/\tau$ that respectively invert and kill $\tau$,
    \item a fibre sequence $[-1] \to \id \to (-)/\tau$.
\end{enumerate}
We refer to the category of $\tau^{-1}$-modules as the \emph{generic fibre} $\mathcal C^{\tau=1}$, and the category of $(-)/\tau$-modules as the \emph{special fibre} $\mathcal C^{\tau = 0}$. We will go further and use \emph{generalisation} and \emph{specialisation} for the functors $\mathcal C \to \mathcal C^{\tau = 1}$ and $\mathcal C \to \mathcal C^{\tau = 0}$ respectively, terminology taken from \cite[\href{https://stacks.math.columbia.edu/tag/0060}{Tag 0060}]{stacks}.
\end{defn}

In this language, the following is our first main theorem:

\begin{introthm} \label{introthm: basic protosynthetic}
There exists a one-parameter deformation $\PSyn_{\F_p}$, whose objects we call \emph{$\F_p$-protosynthetic spaces}, with generic fibre equivalent to the category of pointed connected spaces and special fibre equivalent to the category of animated\footnote{or `simplicial'} restricted Lie algebras over $\F_p$.
\end{introthm}

In fact, there is also an integral version; throughout, we use $k$ to denote $\F_p$ or $\Z$ whenever our results apply interchangeably (up to adding the adjective `restricted'). In either case, the category $\PSyn_k$ categorifies the \define{lower central series filtration}, a form of unstable Adams spectral sequence defined by Curtis and Rector \cite{curtisLowerCentralSeries1963,rectorUnstableAdamsSpectral1966} that starts at the $E_1$-page. It is defined by animating a suitable $1$-category of filtered groups, and admits a \define{protosynthetic analogue} functor $\gamma_k$ from pointed connected spaces. In line with the philosophy of \cite{patchkoriaAdamsSpectralSequences2026}, this gives a setting in which one can quantify the (non)existence of Lie algebra models in positive characteristic. We give a more detailed account of \cref{introthm: basic protosynthetic} in \cref{sec: intro Curtis spaces} below, as well as a more precise statement. Our interest is not merely theoretical, and before doing so we will mention our main application. After defining $\PSyn$, we `turn the page' to define a category $\Syn_k$ of \emph{synthetic} spaces whose special fibre sees the unstable Adams $E_2$-page; it admits a synthetic analogue functor $\nu_k$, compatible with the familiar stable functor. With this in place, the following our second main theorem:

\begin{introthm} \label{introthm: basic EHP}
There is a synthetic EHP sequence
    \[ E^1_{s,a,b} = \pi_{s+b, a-1} \nu_{\F_2} \sphere{2b-1}_{(2)} \implies \pi_{s,a} \nu_{\F_2} \Sphere_{(2)}, \numberthis \label{intro:PEHPSS} \]
generalising to the classical EHP sequence and specialising to Curtis' algebraic EHP sequence.
\end{introthm}

Again, we provide background on the EHP sequence and its variants below, in \cref{sec: intro SEHP}. We only remind the reader of its raison d'être: it gives a precise method for destabilising information from stable homotopy theory, and as such a tool it remains one of the most powerful. Notable computations with the EHP spectral sequence include \cite{todaCompositionMethodsHomotopy1962,mahowaldMetastableHomotopyn1967}. Compared to stable techniques it has however remained rather inaccessible; this is due both to a density of information and a dearth of theoretical tools. In addition to the techniques in the classical works mentioned above, we are aware only of those of \cite{mahowaldImageEHPSequence1982,behrensGoodwillieTowerEHP2012}. Our work provides a notable addition to this short list: \cref{introthm: basic EHP} endows the classical EHP spectral sequence with a `$C\tau$-formalism', and hence a suite of tools familiar from recent stable computational breakthroughs such as \cite{isaksenStableHomotopyGroups2023,burklundAdamsDifferentialsClasses2025,linLastKervaireInvariant2025}. We demonstrate the effectivity of these methods in accompanying work with Chris Vos:

\begin{introthm}[\cite{morSyntheticSuspensionSequence2026}] \label{introthm: EHP computations}
With a small number of documented uncertainties, we compute the EHP spectral sequence in the range $s \leq 44$. Preliminary charts are available \href{https://www.chrisvos.net/synthetic-ehp/}{here}.
\end{introthm}

The computations take as input the form of the stable Adams spectral sequence and Tangora's computations of the Curtis algorithm; aside from this, they are independent of previous computations. They extend substantially the known range in the EHP spectral sequence and hence in the orders of the $2$-primary unstable homotopy groups of odd spheres. We also obtain detailed, but not quite complete, information about group structures and about spheres of even dimension. To our knowledge, the previous limit, computed by Oda, Inoue-Mukai and Miyauchi-Mukai \cite{oda$2$componentsUnstableHomotopy1977,oda$2$componentsUnstableHomotopy1977a,inoue2components31stemHomotopy2012,miyauchiDetermination2primaryComponents2017} was $s \leq 32$ (with partial information for $s = 33$). In fact, the current obstructions in our methods at the moment are stable, and it is possible that the range in \cref{introthm: EHP computations} could be pushed substantially if we were equipped with more complete stable data. Again, a more detailed summary follows in \cref{sec: intro SEHP} later in the introduction, with an extended example (and a primer for reading the charts) in \cref{sec:example}; we defer most quantitative discussion to \cite{morSyntheticSuspensionSequence2026}. Let us only take this opportunity to point out that most data displayed in black in the charts linked above are detected in the algebraic EHP spectral sequence\footnote{the only exceptions being differentials $\lambda^k \alpha \to \lambda^k \beta$, which are relatively rare}, and hence to emphasise the striking richness of algebraic data (the most basic in a number of tools afforded by \cref{introthm: basic EHP}).

\subsection{(Proto)synthetic spaces} \label{sec: intro Curtis spaces}
We now outline our theory of synthetic spaces. While it shares with synthetic spectra the key properties delineated in \cref{def: intro deformations}, in other ways it differs substantially from the stable setting and from the recent construction of synthetic spaces due to Balderrama-Pstr\k{a}gowksi \cite{balderramaUnstableSyntheticDeformations2026Malcev}. In the first part of the article, we define this category and investigate its basic features.


\subsubsection{Lower central series}
Classically, commutativity is a property of a group; in higher algebra this is no longer the case, and commutativity may be reached in different ways. Associativity is simpler: one reflection of this is that the free $\E_1$-group on a set agrees with the free discrete group on the same generators, and as such the theory of $\E_1$-groups is left Kan extended from the $1$-category of free groups. Consequently, one can port many classical group-theoretic constructions to the $\E_1$ setting, and further to the category $\mathcal S_*^\conn$ of pointed connected spaces by delooping.

\begin{ex}[Curtis]
Considering the lower central series as a functor
    \[ \gamma_\Z : \Grp \to \Fil_{\geq 1} \Grp, \]
we write
    \( \Lder \gamma_\Z \colon \mathcal S_*^\conn \to \Fil_{\geq 1} \mathcal S_*^\conn \)
for its left derived functor. This gives rise to a spectral sequence
    \[ E^1_{s,f} = \pi_s \gr_f \Lder \gamma_\Z(X) \implies \pi_{s+f} X, \label{eqn: basic LCSSS intro} \]
called the \define{lower central series spectral sequence} and abbreviated throughout to \emph{LCSSS}.
\end{ex}

We will presently recall the definition of the lower central series in a form convenient for our purposes. Some of its key structural properties are that it is a filtration by normal inclusions, all of whose quotients are abelian; Kan extending, this implies that $\Lder \gamma_\Z(X)$ is a filtration by principal fibrations, whose associated graded is Eilenberg-Mac~Lane. 

\begin{remark}
For any prime $p$, the \emph{$p$-restricted lower central series} is a filtration $\gamma_{\F_p}$ whose quotients are $\F_p$-vector spaces, and similarly gives rise to the \define{$p$-restricted lower central series spectral sequence} (\emph{RLCSSS}) by left Kan extension. In fact, it was proven in \cite{bousfieldModpLowerCentral1966} that the RLCSSS is, from the second page onwards, a destabilisation of the $\F_p$-Adams spectral sequence. 
\end{remark}

Our strategy for defining protosynthetic spaces will be to construct a category of `formal LCS resolutions'. To motivate the definition, we will begin by recalling the $E_1$-page of this spectral sequence.

\begin{defn}
Write $\Lie_\Z$ for the $1$-category of $\N$-graded Lie algebras over $\Z$, and $\rLie_{\F_p}$ for the $1$-category of $\N$-graded restricted Lie algebras over $\F_p$. By definition, such objects carry operations
    \[ [-,-] : \mathfrak g(i) \otimes \mathfrak g(j) \to \mathfrak g(i+j) \qquad (\text{and} \qquad \xi : \mathfrak g(i) \to \mathfrak g(pi)) \]
satisfying antisymmetry and the Jacobi (respectively Jacobson) formula. We do \emph{not} use the Koszul sign rule, and we require throughout that the Lie bracket satisfy
    \( [x,x] = 0 \);
such objects are sometimes called \define{totally isotropic}.
\end{defn}

The appearance of such Lie algebras stems from the following fundamental theorem:

\begin{thm}[Magnus-Witt \cite{wittTreueDarstellungLiescher1937}; Zassenhaus \cite{zassenhausVerfahrenJederEndlichen1939}]
\label{thm: Witt intro} \label{thm: Zassenhaus intro}
    For any group $\Pi$, there are natural maps
    \[ \lie (\Pi^\ab) \to \gr \gamma_\Z \Pi \qandq \rlie (\Pi^\ab\otimes \F_p) \to \gr \gamma_{\F_p} \Pi. \]
    Both are isomorphisms when $\Pi$ is a free group.
\end{thm}

Passing to left derived functors, one deduces that the $E^1$-page of the (R)LCSSS is given by
    \[ E^1_{s,f}(X) = \pi_s \Lder \lie(\Sigma^{-1} \widetilde C_*(X; k))_f, \]
where $\lie(-)_f$ denotes the $f$th graded part of the free graded (restricted) Lie algebra monad. Note in particular that this gives a homological description of the \emph{first} page. For example, restricting attention to spheres one obtains that the `stabilisation'
    \( \Lambda \coloneqq \colim_n \Omega^n E^1(\sphere{n}) \)
(with $\Omega$ denoting a shift in the topological degree) is the \emph{lambda algebra} of \cite{bousfieldModpLowerCentral1966}, a graded DG $\F_p$-algebra whose homology
    \[ H_{*,*}(\Lambda) \cong \Ext^{*,*}_{\steenrod}(\F_p, \F_p) \]
recovers the Adams $E_2$-page. In fact, $\Lambda$ is the Koszul resolution of the Steenrod algebra $\steenrod$ in the sense of \cite{priddyKoszulResolutions1970}, a relatively small subcomplex of the bar resolution. As a resolution of $\F_2$ over $\steenrod$, it exists in a Goldilocks region of being both of categorical origin and not too big. This gives it both theoretical and computational use, and as such it has played a significant role in many of the major achievements of unstable homotopy theory, appearing for example in Miller's proof of the Sullivan conjecture \cite{millerSullivanConjectureMaps1984}, in the construction of Brown-Gitler spectra \cite{brownSpectrumWhoseCohomology1973}, and in Mahowald's work on the $\eta_j$-family and on $v_1$-periodic unstable homotopy \cite{mahowaldNewInfiniteFamily1977,mahowaldImageEHPSequence1982}. That a topological realisation of $\Lambda$ should exist was known already to Mahowald, and formed one of the key computational techniques in the last cited work; the present article provides a conceptual explanation for some of these constructions. More recently, $\Lambda$ has played a prominent role in the striking computations of \cite{wangTriviality61stemStable2017}.

The category $\PSyn_k$ is by construction a deformation of $\mathcal S_*^\conn$ whose special fibre sees the homological algebra of this $E^1$-page, and hence differs by a page from the usual constructions (e.g. that in \cite{pstragowskiSyntheticSpectraCellular2023}). A result is that $\PSyn$ exhibits some behaviours that may be surprising by comparison to synthetic spectra: for example, the synthetic analogue functor $\gamma$ preserves all colimits. However, we see such differences as a feature, not a bug: for example, constructing the synthetic category at the $E^1$-level ensures a plentiful supply of Hopf invariant one maps in the special fibre (these being the generators $\lambda_{b-1} \in \Lambda_{b-1,1}$, which detect Hopf maps whenever they survive the Adams spectral sequence). In turn, their existence facilitates our proof that the synthetic EHP sequence is fibre. By contrast, a classical computation with the lambda algebra shows that only the classes $\lambda_{2^j-1}$ survive to the $E^2$-page.

\subsubsection{Protosynthetic spaces: basic properties}
We define the category $\PSyn = \PSyn_k \mathcal S_*^\conn$ of protosynthetic spaces in \cref{sec: synthetic spaces}, but see the next subsection for a summary. Before doing so, we summarise some of their key properties, so as to flesh out \cref{introthm: basic protosynthetic}. One might also refer to $\Z$-protosynthetic spaces as \define{Curtis spaces} and $\F_p$-protosynthetic spaces as \define{Rector spaces}.

\begin{notation}
When $k$ is respectively $\Z$ or $\F_p$, we write $\sLie_k$ for the category of \define{shifted animated $\Z$-Lie algebras} or \define{shifted animated restricted $\F_p$-Lie algebras} (usually abbreviated in either case to \define{shifted Lie algebras}). By definition, $\sLie_\Z$ is the category of modules over the monad
    \[ \slie : \Gr_{\geq 1} \Mod_\Z^\conn \xrightarrow{\Sigma^{-1}} \Gr_{\geq 1} \Mod_\Z^\cnv \xrightarrow{\Lder(\lie)} \Gr_{\geq 1} \Mod_\Z^\cnv \xrightarrow{\Sigma} \Gr_{\geq 1} \Mod_\Z^\conn, \]
transported along the adjoint equivalence $\Sigma \dashv \Sigma^{-1}$, and $\sLie_{\F_p}$ is likewise defined with $\rlie$ in place of $\lie$. For $b \geq 1$, we denote the Lie algebraic spheres by
    \[ \Lsphere{b} = \Lsphere{b}_k \coloneqq \slie(\Sigma^b k), \]
so that $\Lambda^b_{s,f} \coloneqq \pi_{s,f} \Lsphere{b} = E^1_{s,f}(\sphere{b})$. 
\end{notation}

\begin{remark}
The shifted Lie algebras $\Lsphere{b}_k$ are `simplicial' analogues of the (graded) spectra $\Lsphere{b}$ that form the layers in the Goodwillie tower of the identity: one might suggestively denote the latter by $\Lsphere{b}_\Sphere$.
\end{remark}

\begin{remark}
The category $\sLie_k$ is abstractly equivalent to the animation $\Ani(\Lie_k)$, but it will be useful for our purposes to keep the shift: for example, any object $\mathfrak g \in \sLie_k$ is equipped with a \emph{shifted} bracket
    \[ [-,-] : \pi_{s,i} \mathfrak g \otimes \pi_{t,j} \mathfrak g \to \pi_{s+t-1,i+j} \mathfrak g, \]
which matches the familiar indexing of the Whitehead bracket (to which it converges).
\end{remark}

We now state a more precise version of \cref{introthm: basic protosynthetic}, collecting the structural results of \cref{sec: synthetic spaces}. Together, these highlight the similarities between $\PSyn$ and Pstr\k{a}gowski's $\F_p$-synthetic spectra. We defer for the moment an outline of its construction.

\begin{introaltthm} \label{lem: intro Curtis spaces}
The category $\PSyn_k$ has the following salient features:
\begin{enumerate}
    \item It is presentable and generated by compact projectives, and is algebraic\footnote{That is, monadic with sifted colimit-preserving forgetful functor} over $\Fil_{\geq 1} \mathcal S$,
    \item It is a one-parameter deformation in the sense of \cref{def: intro deformations},
    \item There are canonical equivalences
        \[ \PSyn_k^{\tau = 1} \simeq \mathcal S_*^\conn \qandq \PSyn_k^{\tau = 0} \simeq \sLie_k. \]
    These fit in a commutative diagram of left adjoints
\[\begin{tikzcd}
	{\mathcal S_*^\conn} & {\PSyn_k} \\
	{\Mod_k^\conn} & {\sLie_k}
	\arrow["\gamma", from=1-1, to=1-2]
	\arrow["{\widetilde C_*}"', from=1-1, to=2-1]
	\arrow["{/\tau}", from=1-2, to=2-2]
	\arrow["\slie"', from=2-1, to=2-2]
\end{tikzcd} \label{fig: intro Syn as a deformation} \numberthis \]
    with sifted colimit-preserving right adjoints.
    \item The functors $\tau^{-1} \colon \PSyn_k \to \mathcal S_*^\conn$ and $(-)/\tau \colon \PSyn_k \to \sLie_k$ are jointly conservative and preserve fibre sequences.
\end{enumerate}
\end{introaltthm}

These claims are proven in \cref{sec: Basic properties}.

\begin{remark}
We emphasise that for any protosynthetic space $X$, the sequence
    \[ X[-1] \xrightarrow{\tau} X \to X/\tau \]
is \emph{fibre}, not cofibre. This is by design, since one desired property of $\PSyn$ is that the induced long exact sequence on homotopy groups serve as a form of spiral exact sequence. Thus $\Omega X/\tau$ is the fibre of $\tau$, which we sometimes denote by $X\{\tau\}$. One may instead think of $X/\tau$ as a quotient by the `normal' image of $\tau$, formed as the geometric realisation of a certain simplicial object encoding an action of $X[-1]$ on $X$. 

In fact, the spiral sequence may be generalised to `truncated' versions, which take the form of fibre sequences
    \[ \tau^r X/\tau^{r+s} \to X/
    \tau^{r+s} \to X/\tau^r \]
for any $1 \leq r,s \leq \infty$ (with $r < \infty$): this is proven in \cref{lem: spiral sequence for Syn^1}, and allows for precise control over the $\tau$-Bockstein spectral sequence.
\end{remark}

\subsubsection{Protosynthetic spaces: construction}
Having described the main properties of $\PSyn$, we now say a few words about its construction. Our starting point is the observation that the lower central series, as formulated below, makes sense for arbitrary \emph{filtered groups}; as such, our construction actually gives rise to a one-parameter deformation even in the $1$-categorical setting, and seems not to have been studied in that context. 

\begin{notation}
Given groups $\mathrm{P}, \Sigma \subset \Pi$, we write $(\mathrm{P}, \Sigma) \subset \Pi$ for the commutator subgroup and $\Sigma^p \subset \Pi$ for the subgroup generated by $p$th powers of elements in $\Sigma$.
\end{notation}

The following definition appears in \cite{lazardGroupesNilpotentsAnneaux1954}, but is probably much older. 

\begin{defn}
An \define{N-series} is a filtered group $G = (G(1) \supset G(2) \supset \cdots)$  with the property that
    \[ (G(i),G(j)) \subset G(i+j) \label{eqn: intro centrality} \numberthis \]
for any $i,j \geq 1$. Fixing a prime $p$, a \define{$p$-restricted N-series} is an N-series with the further property that for any $i \geq 1$,
    \[ G(i)^p \subset G(pi). \label{eqn: intro restricted} \numberthis \]
We write $\NSer_{\F_p} \subset \NSer_{\Z} \subset \Fil_{\geq 1} \Grp$ for the full subcategories spanned by (restricted) N-series.
\end{defn}

\begin{ex}
If $\Pi$ is a group, then $G = \Z[\Pi]^\times$ is an N-series when equipped with the filtration
    \[ G(i) = 1 + \Delta^i, \]
where $\Delta$ is the augmentation ideal. Similarly, $\F_p[\Pi]^\times$ is a restricted N-series.
\end{ex}

\begin{ex}
The lower central series $\gamma \Pi$ of a group $\Pi$ is the initial N-series under $\Pi$ (viewed as a filtered group with $G(i) = 0$ for $i>1$). 
\end{ex}

Extending the second example, the following is central to our construction of synthetic spaces:

\begin{defn}
\begin{enumerate}
    \item The lower central series $\gamma_\Z \colon \Fil_{\geq 1} \Grp \to \NSer_\Z$ is the left adjoint to the inclusion.

    \item The restricted lower central series $\gamma_{\F_p} \colon \Fil_{\geq 1} \Grp \to \NSer_{\F_p}$ is the left adjoint to the inclusion.
\end{enumerate}
\end{defn}

In particular, the commutator subgroups $(G(i),G(i))$ live in higher filtration, and so the associated graded $\gr G$ of an N-series is abelian and $\F_p$-linear if $G$ is moreover restricted. More is true: (restricted) N-series are defined so that the operations
    \[ [\overline x, \overline y] \coloneqq \overline{(x,y)} \qquad (\, \text{and} \qquad \xi(\overline x) \coloneqq \overline{x^p} \, ) \]
are well-defined on homogeneous elements, and make $\gr G$ into a Lie algebra over $\Z$ (respectively, restricted Lie algebra over $\F_p$). In particular, the canonical map $G \to \gr G$ factors over maps
    \[ \gr G^\ab \to \lie \gr G^\ab \to \gr G \qandq \gr G^\ab \otimes \F_p \to \rlie (\gr G^\ab \otimes \F_p) \to \gr G \]
which are those appearing in \cref{thm: Witt intro,thm: Zassenhaus intro}. In fact, we prove filtered versions of those theorems:

\begin{introthm}[\cref{lem: filtered Witt,lem: Magnus-Zassenhaus}]
Suppose that $G$ is a free filtered group, i.e. that it admits a filtered set of free generators. Then the maps
    \[ \lie \gr G^\ab \to \gr \gamma_\Z G \qandq \rlie \gr (G^\ab \otimes \F_p) \to \gr \gamma_{\F_p} G \]
are isomorphisms.
\end{introthm}

This is not an immediate consequence of the unfiltered version, since the lower central series of an arbitrary filtered group can look rather different to that of a group. Nevertheless, our proof generalises one appearing in the unfiltered setting in \cite{reutenauerFreeLieAlgebras1993}.

If $\mathcal C$ is a category, recall that $\mathcal C^\cp$ denotes the full subcategory spanned by compact projective objects. The filtered version of the Magnus-Witt-Zassenhaus theorem allows us to deduce that the following square commutes (from top left to bottom right), and that every functor therein preserves finite coproducts:
\[\begin{tikzcd}
	{\Grp^\cp} & {\NSer_k} \\
	{\Mod_k^\heartsuit} & {\Lie_k}
	\arrow["\gamma", shift left, from=1-1, to=1-2]
	\arrow["{(-)^\ab \otimes k}"', from=1-1, to=2-1]
	\arrow["{\ev_1}", shift left, from=1-2, to=1-1]
	\arrow["\gr", from=1-2, to=2-2]
	\arrow["\lie"', from=2-1, to=2-2]
\end{tikzcd} \label{fig: intro NSer as a deformation} \numberthis \]
Since both
    \[ \mathcal S_*^\conn \simeq \Grp(\mathcal S) \simeq \Ani(\Grp) \qandq \sLie_k \simeq \Ani(\Lie_k) \] 
may be obtained by animating suitable algebraic theories, a natural guess is that one should define $\PSyn$ by animating the category of N-series. By construction, \cref{fig: intro NSer as a deformation} then animates to the desired diagram \cref{fig: intro Syn as a deformation}, and the other items in \cref{lem: intro Curtis spaces} are relatively straightforward to check. There is a small subtlety (discussed at length in \cref{sec: strict filtrations}) that means this does not literally work as stated: we do not know if $\NSer$ has projective objects. We may nonetheless make the following ad hoc definition:

\begin{defn}
Write $\NSer^\ff \subset \NSer$ for the essential image of $(\Fil_{\geq 1} \Grp)^\cp$ under the localisation $\gamma$. The category of \define{$k$-protosynthetic spaces} is the sifted cocompletion
    \[ \PSyn_k \coloneqq \mathcal P_{\Sigma}(\NSer^\ff_k). \]
Equivalently, this may described as the category of algebras for the derived monad $\Lder \gamma$ on $\Fil_{\geq 1} \mathcal S_*^\conn$.
\end{defn}

As an example, a consequence of \cref{lem: intro Curtis spaces} is a version of the `omnibus theorem' of \cite{burklundBoundariesHighlyConnected2023,nigtevechtIntroductionFilteredSynthetic2025} for protosynthetic spaces (\cref{lem: tau-Bockstein omnibus}). The proof is essentially identical to the stable setting, and deferred to \cite{morSyntheticSuspensionSequence2026}. 

\begin{remark}
The category $\PSyn_k$ is constructed using the (R)LCS resolution as a particularly nice choice of unstable Adams resolution, but one could also try to work similarly with other $E^1$-pages. In this sense the name $k$-protosynthetic is a misnomer, and \define{$\gamma_k$-protosynthetic} would be more apt. We allow ourselves this mild abuse in the interest of legibility.
\end{remark}

\subsubsection{Turning the page}
As mentioned above, the stabilisation of the RLCSSS agrees from the second page onwards with the usual Adams spectral sequence: for example, after stabilising one has that $\gamma_{\F_p} \Sphere \in \Fil_{\geq 1} \Sp$ is an Adams resolution in the classical sense. Relatedly, the category $\PSyn$ is the first of two deformations that we consider: with its definition in hand, we apply d\'ecalage (in the unstable incarnation of \cite{lawsonFilteredSpacesFiltered2024}) to turn the page. We obtain in this way a category $\Syn$ of \define{synthetic spaces} more directly related to the usual category of synthetic spectra.

\begin{remark}
We will refer to the `d\'ecal\'ee' RLCSSS as the \define{unstable Adams spectral sequence} (UASS). Our use of this terminology is somewhat nonstandard: there are multiple ways to `destabilise' the stable ASS, which are provably inequivalent even after the $E_2$-page. On sufficiently nice spaces (for example, spheres), the different definitions do coincide. We will not use the unstable Adams spectral sequence as constructed (for example) by Bendersky-Curtis-Miller \cite{benderskyUnstableAdamsSpectral1978} in this document; Balderrama-Pstr\k{a}gowski take the latter as their starting point in \cite{balderramaUnstableSyntheticDeformations2026Malcev}, and we return to the relations between the two constructions in \cite{morKoszulDualityProtosynthetic2026}.
\end{remark}

Let us now describe the category $\Syn$, whose definition relies on Lawson's unstable version of the d\'ecalage functor
    \( \dec \colon \Fil \mathcal S \to \Fil \mathcal S \).
As in the stable setting, this has the following key properties:
\begin{itemize}
    \item it `turns the page': the filtered space $\dec X$ has
        \[ \pi_{*,*} \dec(X)/\lambda = H^{-*}(\pi_{*-\bullet,\bullet} X/\tau, d^1), \]
    where $d^1$ denotes the usual differential on the $E^1$-page $\pi_{*,*} X/\tau$.
    \item it satisfies a `Geometric Boundary Theorem': $\dec$ preserves those fibre sequences $X \to Y \to Z$ with the property that $X/\tau \to Y/\tau \to Z/\tau$ is short exact on homotopy groups.
\end{itemize}

\begin{notation}
In \cite{lawsonFilteredSpacesFiltered2024}, Lawson associates a certain $\Fil \mathcal S$-enriched category $\mathcal C^\dagger$, called the \define{successor}, to any $\Fil \mathcal S$-enriched category $\mathcal C$. It has the following informal description\footnote{We diverge slightly from Lawson's notation}: The categories $\mathcal C$ and $\mathcal C^\dagger$ have the same space of objects, and to avoid confusion we write $X^\dagger$ for $X \in \mathcal C$ viewed as an object of $\mathcal C^\dagger$. Moreover,
    \[ \enrMap(X^\dagger, Y^\dagger) = \dec \enrMap(X,Y) \in \Fil \mathcal S. \]
\end{notation}

\begin{defn}
The category of \define{$k$-synthetic spaces} is the successor of a $\Fil \mathcal S$-linear structure defined on $\PSyn_k$ in \cref{sec: action}. It is equipped with a synthetic analogue functor
    \( \nu_k : \mathcal S_*^\conn \to \Syn \)
and a deformation parameter that we denote
    \( \lambda \colon [-1] \to \id, \)
following \cite{burklundAdamsDifferentialsClasses2025}.
\end{defn}

For example, it follows that for any $Y \in \mathcal S_*^\conn$,
    \[ \pi_{s,a} \nu_k (Y) / \lambda = E^2_{s,a}(Y) \]
is the $E^2$-page in the UASS, reindexed via $f = p^a$ to match the usual Adams grading.

\subsection{The synthetic EHP sequence} \label{sec: intro SEHP}
The second part of the article is concerned with constructing an EHP sequence in $\Syn$. We begin by recalling the classical setup.

\subsubsection{Stabilisation and the EHP sequence}
The category of shifted Lie algebras is homological in the sense that it is monadic over the derived category of $k$; as demonstrated by Curtis' work (and formulated concisely in \cref{introthm: basic protosynthetic}), this captures the structure in a canonical enhancement of the derived abelianisation functor. A more primitive notion of abelianisation in higher algebra is the \emph{stabilisation}
    \[ \Omega^{\infty-1} \Sigma^{\infty-1} X \coloneqq \colim_n(X \to \Omega \Sigma X \to \Omega^2 \Sigma^2 X \to \cdots). \label{eqn: stabilisation colimit} \numberthis \]
From this formula, one obtains a filtration on the stabilisation whose $n$th level is the delooping of the $\E_n$-group freely generated by $G = \Omega X$. It leads for example to the following:

\begin{question}[Sphere of birth problem]
Given an element $\alpha \in \pi_{s} \Sphere$, find the minimal $b < \infty$ for which $\alpha$ lifts to $\pi_{s+b} \sphere{b}$.
\end{question}

Since the \emph{stable} homotopy groups of spheres are much better understood than the unstable groups, determining $b$ (the sphere of \define{birth}) for interesting $x$ is a central problem in unstable homotopy theory.

\begin{ex}
The class $\eta \in \pi_1 \Sphere$ is born on $\sphere 2$ as the classical Hopf map $\sphere 3 \to \sphere 2$, and generates $\pi_3 \sphere 2 \cong \Z$. Moreover, $2\eta$ dies on $\sphere 3$.
\end{ex}

Computations of this kind have been carried out by the Toda school. These are facilitated by the following landmark theorem of James:

\begin{thm}[EHP sequence \cite{jamesSuspensionTriad1956}]
For any $b \geq 2$, there is a $2$-local fibre sequence
    \[ \sphere{b-1} \xrightarrow{e} \Omega \sphere{b} \xrightarrow{h} \Omega \sphere{2b-1}. \label{eqn: EHP sequence intro} \numberthis \]
\end{thm}

The map $h$ may be taken to be the Hilton-Hopf invariant, which takes the form $h \colon \Omega \Sigma X \to \Omega \Sigma X^{\wedge 2}$ for any pointed space $X$. Combining \cref{eqn: stabilisation colimit,eqn: EHP sequence intro} gives rise to the \define{EHP spectral sequence} (EHPSS)
    \[ E^1_{s,b} = \pi_{s+b}\sphere{2b-1}_{(2)} \implies \pi_s \Sphere_{(2)}, \]
using which one may begin to attack the sphere of birth problem. As mentioned above, this has been studied in \cite{todaCompositionMethodsHomotopy1962,oda$2$componentsUnstableHomotopy1977,oda$2$componentsUnstableHomotopy1977a,mahowaldMetastableHomotopyn1967,mahowaldImageEHPSequence1982,behrensGoodwillieTowerEHP2012}. The spectral sequence quickly becomes extremely dense, and the rate of progress has been correspondingly slow. This should be contrasted with the Adams spectral sequence, which has recently been used to compute the stable homotopy groups of spheres to stem $90$ \cite{isaksenStableHomotopyGroups2023}. One extremely fruitful technique in that computation has been the use of \emph{motivic} or \emph{$C\tau$-methods}, and one principal motivation for this project was to implement similar techniques in the EHP spectral sequence.

\subsubsection{The algebraic EHP sequence}
In \cite{curtisSimplicialHomotopyTheory1971}, Curtis proved that there is an \emph{algebraic EHP sequence} (AEHPSS) at the level of $E^2$-pages of the restricted lower central series spectral sequence. Its compatibility with the classical EHP sequence may be phrased in the form of the Miller square below:
\[\begin{tikzcd}
	{\bigoplus_{a,b} E^2_{s,a-1,b}(\sphere{2b-1})} & {\bigoplus_{b} \pi_{s+b} \sphere{2b-1}} \\
	{\bigoplus_{a} E^2_{s,a}(\Sphere)} & {\pi_{s} \Sphere}
	\arrow["{\text{RLCS}}", Rightarrow, from=1-1, to=1-2]
	\arrow["{\text{AEHP}}"', Rightarrow, from=1-1, to=2-1]
	\arrow["{\text{EHP}}", Rightarrow, from=1-2, to=2-2]
	\arrow["{\text{Adams}}"', Rightarrow, from=2-1, to=2-2]
\end{tikzcd} \label{fig: Miller square} \numberthis \]

The synthetic EHP spectral sequence (SEHPSS) of \cref{introthm: basic EHP} provides a substantial strengthening of this result, capturing in a precise way the interaction between EHP and unstable Adams differentials. In an accompanying article \cite{morSyntheticSuspensionSequence2026}, we illustrate the power of these techniques. Our main application is to provide an independent and extremely formal computation of the classical EHPSS to stem $44$; we do this by hand slightly beyond the Toda range, and beyond that use a computer program written by Vos and based on the techniques proven here. We hope that these computations will serve as a proof of concept, and we repeat that it appears they may be pushed substantially further. Let us also point out that in the range of interest, the left and bottom spectral sequences in \cref{fig: Miller square} are completely understood; using the usual $\tau$-Bockstein dictionary, this gives detailed information about the trigraded groups $\pi_{s,a,b} \fil_{\EHP} \nu \Sphere$. Reversing the flow of information, knowledge of these trigraded homotopy groups allows us to recover almost complete information about the top and right arrows, which are classically far more difficult to access. A striking reflection of this is that one may compute the SEHPSS in this range using only the rudiments of the synthetic theory, together with the algebraic and stable input: for example, arguing only with naturality with respect to the AEHPSS already increases sparsity of the SEHPSS by an order of magnitude. We found the power of these techniques rather surprising.

Finally, let us mention that related computations are carried out in forthcoming work of Baer-Balderrama-Belmont-Isaksen. Their methods seem to be related but complementary; for example, they have used minimal resolutions to produce AEHP data well beyond the data from \cite{tangoraComputingHomologyLambda1985} that we use.

\begin{remark}
The Miller square \cref{fig: Miller square} has a stable analogue
\[\begin{tikzcd}
	{\bigoplus_{a,b} E^2_{s,a-1,b}(\Sigma^{2b-1}\Sphere)} & {\bigoplus_{b} \pi_{s+b} \Sigma^{2b-1}\Sphere} \\
	{\bigoplus_{a} E^2_{s,a}(\R \Proj^\infty)} & {\pi_{s} \R \Proj^\infty}
	\arrow["{\text{Adams}}", Rightarrow, from=1-1, to=1-2]
	\arrow["{\text{AAH}}"', Rightarrow, from=1-1, to=2-1]
	\arrow["{\text{AH}}", Rightarrow, from=1-2, to=2-2]
	\arrow["{\text{Adams}}"', Rightarrow, from=2-1, to=2-2]
\end{tikzcd} \label{fig: stable Miller square} \numberthis \]
called the \emph{Mahowald square} in \cite{xuMahowaldSquareAdams2019}, which underlies the principal innovation of \cite{wangTriviality61stemStable2017}. The vertical arrows in \cref{fig: stable Miller square} denote the (stable) Atiyah-Hirzebruch spectral sequence for $\R \Proj^\infty$. In fact, the synthetic formalism gives a precise way to relate the two diagrams: for this, recall that the AHSS is related to the EHP sequence by the Snaith maps of \cite{kuhnGeometryJamesHopfMaps1982}, giving a commutative cube with \cref{fig: Miller square,fig: stable Miller square} as front and back faces. As we have learned from Nikolai Konovalov, these maps in fact admit a synthetic lift too. This is used in the machine computations of \cite{morSyntheticSuspensionSequence2026}, in which the limiting factor at the time of writing is our imperfect knowledge of the AEHP and synthetic Atiyah-Hirzebruch spectral sequences; both are entirely stable/algebraic problems.
\end{remark}

\subsubsection{Lifting to (proto)synthetic spaces}
We now detail our approach to \cref{introthm: basic EHP}. The Hilton-Hopf invariant alters the (unstable) Adams filtration in a nontrivial way, and it follows that the synthetic EHP sequence cannot be obtained as the synthetic analogue of a sequence of spaces; we do not know if there is a construction directly at the $E^2$-page level, though the constructions of \cite{bachmannMotivicEilenbergMacLane2026} seem to be related. Instead, our strategy is to define it at the protosynthetic level: here there is a very natural definition of the Hilton-Hopf invariant, whose interaction with the lower central series also explains the shift.

For simplicity, we specialise at this point to $k = \F_2$ (both in the introduction and the main text).

\begin{introthm}
There is a Hilton-Hopf invariant in $\F_2$-protosynthetic spaces, which takes the form of a natural transformation
    \[ h_\psyn \colon \Omega \gamma \Sigma \to \Omega \gamma \Sigma (-)^{\Daya 2} \]
of functors $\Fil_{\geq 1} \mathcal S_* \to \Fil_{\geq 1} \mathcal S_*$. This generalises to the classical Hilton-Hopf invariant and on spheres specialises to Curtis' algebraic Hilton-Hopf invariant: that is,
    \[ \tau^{-1} h_\psyn \simeq h_\cl \qandq h_\psyn(\gamma \sphere b)/\tau \simeq h_\alg(\Lsphere b). \]
\end{introthm}

Here $\Daya$ denotes the Day convolution with respect to $+$ on $\Z_{\geq 1}\op$ and $\wedge$ on $\mathcal S_*$. The construction of the Hilton-Hopf map is in fact very close to the topological version: we construct such a map naturally on the category of N-series using a certain commutator, and subsequently left Kan extend. The key point is the existence of a Hilton-Milnor splitting in $\NSer$ which restricts respectively to the group and the Lie theoretic Hilton-Milnor splitting. We prove this as the following result in classical universal algebra:

\begin{introthm}[\cref{lem: HM in NSer}]
For any finite filtered sets $T$ and $T'$, there is an isomorphism of filtered sets
    \[ \nser(T \vee T') \cong \nser(T) \times \nser(T' \Daya \fmon(T)) \]
up to completing the right-hand side. This splitting may be chosen functorially in the pair $(T,T')$.
\end{introthm}

Here $\nser$ denotes the composite $\gamma \circ \grp \colon \Fil_{\geq 1} \Set_* \to \NSer$. Given this, we may define the Hilton-Hopf map $h_\psyn$ on generators by composing the squaring map with the projection onto the quadratic factor of $\nser(T \vee T)$; we animate to obtain the desired natural transformation on protosynthetic spaces. It is immediate that $h_\psyn$ generalises to $h_\cl$, since the latter may be defined in the same way. What remains to prove is that $h_\psyn$ specialises to $h_\alg$, which Curtis defines by hand on the basis elements $\lambda_I \in \Lambda$. We instead proceed by proving a priori that $h_\alg \coloneqq h_\psyn/\tau$ fits in an EHP sequence:

\begin{introthm}[\cref{lem: algebraic EHP,lem: synthetic EHP}]
Fix $b \geq 2$ and let $k = \F_2$.
\begin{enumerate}
    \item \label{item: intro EHP sequence in Lie} Recall that $\Lsphere{b} = \slie(\Sigma^b k)$ denotes the Lie algebraic $b$-sphere. The Lie algebraic EHP sequence
        \[ \Lsphere{b-1} \xrightarrow{e} \Omega \Lsphere{b} \xrightarrow{h_\alg} \Omega \Lsphere{2b-1}[\cdot 2] \]
    in $\Gr_{\geq 1} \Mod_{\F_2}^\conn$ is fibre, and $h_\alg$ is split by an explicit class
        \( \lambda_{b-1} \in \pi_{2b-1,2} \Lsphere{b}. \)
    \item The protosynthetic EHP sequence
        \[ \gamma \sphere{b-1} \xrightarrow{e} \Omega \gamma \sphere b \xrightarrow{h_\psyn} \Omega \gamma \sphere{2b-1}[\cdot 2] \]
    is a $2$-local fibre sequence.
\end{enumerate}
\end{introthm}

In fact, \cref{item: intro EHP sequence in Lie} mirrors the computation of $\Lambda$ in \cite{bousfieldModpLowerCentral1966}, with such a fibre sequence proven there using a simplicial argument that we find slightly opaque. We take the opportunity to reorganise some of the foundational results proven there and in \cite{curtisSimplicialHomotopyTheory1971}, giving in particular a more conceptual proof of the algebraic EHP sequence that is close to (and easier than) James' proof in the topological setting. Viewed in this light, Curtis' formula for the algebraic Hilton-Hopf invariant is an easy consequence. The splitting of the EHP sequence in $\sLie$ is also the crucial fact that allows us to turn the page. 

\begin{remark}
Below, we write $\Omega^\dagger$ for the successor of the (categorical) loops functor on $\Fil \mathcal S_*$; in terms of the $\Fil_{\geq 1} \mathcal S$-enrichment on $(\Fil \mathcal S_*)^\dagger$, we have $\Omega^\dagger = \Omega(-)$. We leave to the reader the task of applying to this their favourite element of $\mathrm{GL}_2(\Z)$.
\end{remark}

\begin{defn}
Write $h_\syn \coloneqq h_\psyn^\dagger \colon \Omega^\dagger \nu \Sigma \to \Omega^\dagger \nu \Sigma (-)^{\Daya 2}$ for the successor of the protosynthetic Hilton-Hopf map.
\end{defn}

\begin{remark}
The multiplicative scaling in the Hilton-Hopf map (which is encoded in the Day square in the target) becomes additive on passing to successors: we use a `multiplicative' action in our definition of successor, which therefore hides a logarithmic rescaling.
\end{remark}

With this in hand, we can finally formulate the promised synthetic EHP sequence:

\begin{introaltthm}[\cref{lem: synthetic EHP}] \label{lem: intro synthetic EHP}
For $b \geq 2$, the sequence
    \[ \Omega^\dagger \nu \sphere{b-1} \xrightarrow{e} \Omega^{\dagger,2} \nu \sphere{b} \xrightarrow{h_\syn} \Omega^{\dagger,2} \nu \sphere{2b-1}[+1] \]
in $\Syn$ is $2$-locally fibre. The synthetic EHP spectral sequence takes the form
    \[ E^1_{s,a,b} = \pi_{s+b, a-1} \nu \sphere{2b-1}_{(2)} \implies \pi_{s,a} \nu \Sphere_{(2)}, \label{eqn: SEHPSS} \numberthis \]
with differentials $d^r_\syn$ of tridegree $(s,a,b) = (-1,1,-r)$. It is compatible with both the topological and algebraic EHP spectral sequences, in the following sense.
\begin{enumerate}
    \item There is a map from the SEHPSS to the AEHPSS, induced by the unit map $\Omega X \to X \{\lambda\}$. Both maps
        \begin{align*}
            \pi_{s+b,a-1}^\syn \nu \sphere{2b-1}_{(2)} &\to H_{s+b,p^{a-1}}(\Lambda^{2b-1}) = E^2_{s+b,a-1}(\sphere{2b-1}_{(2)}), \\
            \pi_{s+b,a}^\syn \nu \Sphere_{(2)} &\to H_{s+b,p^a}(\Lambda) = E^2_{s+b,a}(\Sphere_{(2)})
        \end{align*}
    send a class $\alpha$ to the permanent cycle $x$ detecting it in the ASS.

    \item There is a map from the SEHPSS to the EHPSS, induced by the unit $X \to \lambda^{-1} X$. Both maps
        \begin{align*}
            \pi_{s+b,a-1}^\syn \nu \sphere{2b-1}_{(2)} &\to \pi_{s+b} \sphere{2b-1}_{(2)} \otimes \Z[\lambda^{\pm 1}], \\
            \pi_{s+b,a}^\syn \nu \Sphere_{(2)} &\to \pi_s \Sphere_{(2)} \otimes \Z[\lambda^{\pm 1}]
        \end{align*}
    are given by algebraically inverting $\lambda$.
\end{enumerate}
\end{introaltthm}

Combining this with the general description of the bigraded homotopy groups of a synthetic spectrum (\cref{lem: synthetic omnibus}), one obtains detailed information about the behaviour of the SEHPSS sequence by comparison with the AEHPSS. 

\subsection{Further directions} \label{sec: intro future work}
We hope that (proto)synthetic spaces will be of similar use in the unstable setting as synthetic spectra have been stably; they seem to offer a good balance between computational and theoretical utility. In particular, it seems that the definition at the $E^1$-page level makes it straightforward to `deform' many classical simplicial constructions. We offer here a number of further directions, some of which have been started during the protracted process of writing this article.


\subsubsection{Goodwillie deformation}
Work of Biedermann and Dwyer \cite{biedermannHomotopyNilpotentGroups2010} suggests a relation between the lower central series filtration and the Goodwillie tower of the identity $\gamma_\Sphere^\vee = P_\star(\id)$. One implication of their work is a comparison
    \[ \gamma_\Sphere^\vee \to \gamma_\Z^\vee : \mathcal S_*^\conn \to \Fil_{\geq 1} \mathcal S_*^\conn \]
exhibiting the tower $\gamma_\Z^\vee \coloneqq \id/\gamma_\Z$ dual to the LCS as a `derived' version of the source. Together with Max Blans we explore this connection further, constructing a deformation $\PSyn_{\Sphere}$ of $\Fil_{\geq 0} \mathcal S$ along the filtration $\gamma_\Sphere^\vee$. We anticipate that $\PSyn_\Sphere$ has the following interesting features:
\begin{enumerate}
    \item Its special fibre is the category $\Lie(\Sp)$ of graded spectral Lie algebras,
    \item There is a functor $\PSyn_\Sphere \to \PSyn_\Z$, and a Goerss-Hopkins theory for lifting along it.
\end{enumerate}
Such a comparison would have interesting ramifications for the Goodwillie spectral sequence. We further expect that there is an EHP sequence
    \[ \gamma_\Sphere^\vee(\sphere{b-1}) \to \Omega \gamma_\Sphere^\vee(\sphere{b}) \to \Omega \gamma_\Sphere^\vee(\sphere{2b-1})[\cdot 2], \]
in $\PSyn_\Sphere$, a version of the EHP sequence constructed by Behrens \cite{behrensGoodwillieTowerEHP2012}.

\subsubsection{Koszul duality}
As we have already emphasised, the category of protosynthetic spaces offers one way to partially resolve the problem of constructing Lie algebra models in positive characteristic: rather than giving an equivalence directly with some category of Lie algebras, it offers a one-parameter deformation from spaces to restricted Lie algebras. In fact, upcoming work of Konovalov shows that this is compatible with the Koszul dual picture: he defines a category of filtered derived coalgebras Koszul dual to $\PSyn_{\F_p}$, showing furthermore that it provides a one-parameter deformation between suitable categories
    \[ \coDAlg_{\F_p}^{\varphi = 1} \qandq \coDAlg_{\F_p}^{\varphi = 0} \]
of simplicial cocommutative coalgebras. 



More abstractly, the category $\PSyn_{\F_p}$ also seems to fit well in the framework of \cite[Theorem~4.20]{brantnerDeformationTheoryPartition2025} (adapted in an obvious way to the unstable setting). More specifically, it provides the filtered lift $\mathcal C^{\Fil}$ required in their `axiomatic argument', so that one may prove comonadicity of the reduced $\F_p$-chains functor
    \[ \widetilde{C}_* : \mathcal S_*^\conn \to \Mod_{\F_p}^\conn, \]
up to the usual completeness assumptions, by using the lower central series to deform to a statement about graded polynomiality of the free restricted Lie algebra monad. It would be interesting to explore this argument also in the integral case, in connection with the integral cochain models provided in \cite{antieauSphericalWittVectors2024,kubrakDerivedBinomialRings2026} in terms of derived binomial rings.

Building on this, we also view the comparison of $\Syn_{\F_p}$ with the category defined by Balderrama and Pstr\k{a}gowski as a form of Koszul duality between a Lie algebraic and a coalgebraic model for synthetic spaces; in either case, the deformation now encodes also Steenrod data on the special fibre. We explore these questions in \cite{morKoszulDualityProtosynthetic2026}.

\subsubsection{Obstruction theory}
Synthetic techniques have already been used (even unstably) in the context of obstruction theory, for example in the modern perspective of \cite{pstragowskiAbstractGoerssHopkinsTheory2022} on Goerss-Hopkins theory. A striking application of $\F_p$-synthetic spectra is Burklund's theorem on the existence of $\E_k$-algebra structures on (generalised) Moore spectra \cite{burklundMultiplicativeStructuresMoore2022}; the proof is obstruction-theoretic, using crucially a bound on the Adams filtration of certain classes obstructing the existence of multiplications, and the calculus of vanishing lines. Equipped with the category of protosynthetic spaces, one may contemplate such techniques in the unstable setting. More precisely, given any conjectural construction in spaces with a proven lambda algebra analogue, one can try lift the latter to $\PSyn$; potentially interesting examples include the Kahn-Priddy theorem and calculus form of the Whitehead conjecture \cite{linAlgebraicKahnPriddyTheorem1981,linCalculationLinsExt1980}, the construction of Brown-Gitler spectra \cite{brownSpectrumWhoseCohomology1973}, and Gray's inductive construction of $v_n$-self maps on $\Lambda$ \cite{grayEHPSpectraPeriodicity1993}.

\subsection{Outline of the document}
We begin in \cref{sec: weighted theories} with some algebraic preliminaries. We then recall the (restricted) lower central series in a convenient form, as well as related classical constructions from \cite{wittTreueDarstellungLiescher1937,zassenhausVerfahrenJederEndlichen1939,lazardGroupesNilpotentsAnneaux1954,quillenAssociatedGradedRing1968,reutenauerFreeLieAlgebras1993}. Importantly for the construction (but not so surprisingly), we show that these extend to arbitrary filtered groups. These are applied in \cref{sec: filtered bases}, where we prove versions of the Magnus-Witt, Magnus-Zassenhaus and Hilton-Milnor theorems for filtered groups; these form the basis for the definition of protosynthetic spaces, which we give in \cref{sec: synthetic spaces}. We study the basic categorical properties of $\PSyn$, and recall some useful properties of its special fibre $\sLie$ that we expect to be known. Using the successor construction, we define the category $\Syn$ and relate its stabilisation to synthetic spectra. In \cref{sec: EHP}, we assemble these parts to define the synthetic EHP sequence: first, we define synthetic Hilton-Hopf maps by using the filtered algebra of \cref{sec: weighted theories,sec: filtered bases}. We then prove that the resulting EHP sequences specialise to split fibre sequences; in fact, this recovers the computation of $\Lambda$ in \cite{bousfieldModpLowerCentral1966} in a way that we find to be conceptually clarifying. Since by construction these sequences generalise to the classical EHP sequences, we deduce the desired EHP sequences at both protosynthetic and synthetic levels.

We also provide three appendices. In \cref{sec:example} we discuss, as an example, the behaviour of the Kervaire class $\theta_4$ in the SEHPSS; we also provide a manual for reading the SEHP charts linked in \cref{introthm: EHP computations}. In \cref{sec: algebraic categories} we recall the theory of algebraic categories in higher algebra, which provides a convenient setting for unstable constructions. Everything we prove there is well-known in the $1$-categorical setting, but in some cases we don't know of a higher categorical reference. In \cref{sec: filtrations} we recall Lawson's theory of unstable d\'ecalage and \emph{successors}, providing the statements of some results that we prove in \cite{morNoteUnstableDecalage2026}.

\subsection{Acknowledgements}
This work began from my trying to understand the articles of Curtis and collaborators as part of a reading seminar on the unstable Adams spectral sequence, held at MPIM in 2024. I am extremely grateful to its organisers, Nikolai Konovalov and Yuqing Shi, for introducing me to this area and for numerous enlightening conversations. I am also grateful to Konovalov for sharing his expertise on simplicial restricted Lie algebras, ideas from his forthcoming work, and comments on a previous version of this document. I would also like to thank Gijs Heuts and Vesna Stojanoska for continued interest in this project and ensuring that it eventually see the light of day, and Lennart Meier for comments on a previous draft. Besides this, I benefitted greatly from conversations with Ben Antieau, Francis Baer, William Balderrama, Eva Belmont, Max Blans, Robert Burklund, Emmanuel Farjoun, Paul Goerss, Kaif Hilman, Dan Isaksen, Juhan Kim, Ishan Levy, Sil Linskens, Ryan Quinn, Shauly Ragimov, John Rognes, Vignesh Subramanian and Chris Vos. I thank Rune Haugseng for allowing me to adapt the copyright notice from his webpage.

Much of this work was carried out while I was based at the Max Planck Institute for Mathematics in Bonn, and some while I was visiting the Isaac Newton Institute as part of the programme Equivariant Homotopy Theory in Context. I would like to acknowledge the excellent working conditions and research environment, as well as financial support, that I received from both. 

\subsection{Use of AI}
I have not used LLMs for any core mathematical purposes: more precisely, no original arguments or ideas that appear in this document were discussed with LLMs, neither were they used to help with understanding or conceptualising, and no version of this document was uploaded, in part or in entirity, for proofreading. In early 2026 and prior, I did use LLMs for some specific tasks:
\begin{itemize}
    \item as a lambda algebra calculator,
    \item to search literature for specific classical results: specifically, this was used to find classical sources related to the lambda algebra and derived divided power algebras,
    \item in the accompanying computations (none of which appear here), I used LLMs to write code for data manipulation, based on algorithms constructed by hand.
\end{itemize}
Since then, I have only used them as \TeX\ support: to solve package clashes, write macros, and create a template for the cover image. In all of these cases, only the free versions of the popular web-based LLMs were used.

\subsection{Notation and conventions}

\subsubsection{Conventions}
We freely use notation from \cite{htt} and \cite{ha}. Throughout, we use $\Sigma$ to denote the categorical suspension and $[+1]$ to denote a shift in filtration, or the lift of this shift to a more structured setting such as $\PSyn$.

We choose to diverge slightly from the notation of certain references:
\begin{enumerate}
    \item We use $\Lambda^n \subset \Lambda$ for the subalgebras classically (for example in \cite{bousfieldModpLowerCentral1966}) denoted $\Lambda(n)$, to emphasise their connection to the Lie algebraic spheres $\Lsphere{n} = \slie(\sphere{n})$.
    \item With regards to the successor category, we diverge from the notation of \cite{lawsonFilteredSpacesFiltered2024}: we use the symbol $X^\dagger$ to denote $X \in \mathcal C$ viewed as an object of $\mathcal C^\dagger$, whereas Lawson uses the same symbol (when $\mathcal C = \Fil \mathcal S$) for what we call $\dec X$. Similarly, we use $\Sigma$ for the categorical suspension on $\mathcal C^\dagger$ (for which Lawson uses a doubled $\Sigma$), and $\Sigma^\dagger$ for his functor $\Sigma$ (which is not the categorical suspension on $\mathcal C^\dagger$).
\end{enumerate}

\subsubsection{Indexing}
Throughout, we use $s$ for stem, $f$ for (restricted) lower central series filtration, $a$ for Adams filtration (so $f = p^a)$, and $b$ for EHP (or \emph{birth}) filtration. We set up some more notation for filtrations in \cref{sec: weighted theories}.

\subsubsection{Groups} \label{sec: group conventions}
Throughout, we use Greek letters $\Pi, \mathrm{P}, \Sigma,\dots$ for groups and Latin letters $G,H,K,\dots$ for filtered groups. For convenience, we set down some group-theoretic notation and the identities that hold with these conventions; all may be directly verified.

\begin{defn}
Let $\Pi$ be a group and $x,y \in \Pi$. We take the convention that
    \[ x^y \coloneqq y^{-1} x y \quad \text{and} \quad (x,y) \coloneqq x^{-1} y^{-1} xy, \]
so that $xy = yx (x,y)$.
\end{defn}

\begin{lem} \label{lem: basic commutator identities}
Given $x,y,z \in \Pi$, the following identities hold:
\begin{enumerate}
    \item \( xy = yx^y = yx(x,y), x^y = x(x,y), (x,x) =1, (x,y) = (y,x)^{-1} \),
    \item \( (x,yz) = (x,z)(x,y)^z = (x,z)(x,y)((x,y),z) \),
    \item \( (xy,z) = (x,z)^y(x,y) \),
    \item Jacobi identity:
        \[ (x^y,(y,z))(y^z,(z,x))(z^x,(x,y)) = 1 . \label{eqn: Jacobi in Grp} \numberthis \]
\end{enumerate}
\end{lem}

For reordering letters in a word, the following will be useful:

\begin{lem}[Tietze transformations] \label{lem: decomposition of commutators}
Given $x,y \in \Pi$, the following identities hold:
\begin{align}
    x^{-1}y &= y (x,y)^{-1} x^{-1} \\
    xy^{-1} &= y^{-1} x (x,y^{-1}) \\
    x^{-1}y^{-1} &= y^{-1} (x, y^{-1})^{-1} x^{-1} \\
    (x,y^{-1}) &= ((x,y),y^{-1})^{-1} (x,y)^{-1} \label{eqn: commutator inverse on right formula}
\end{align}
Writing $(x,y_k)$ for the iterated commutator $(\cdots ((x,y),y) \cdots, y)$ with $k$ many copies of $y$, we have for any $k \geq 1$ the identities
\begin{align*}
	(x,y^{-1}) &= (x,y_2) (x,y_4)\cdots (x,y_{2k-2})((x,y_{2k-1}),y^{-1})^{-1}(x,y_{2k-1})^{-1} \cdots (x,y)^{-1} \\
	&= (x,y_2) (x,y_4)\cdots (x,y_{2k})((x,y_{2k}),y^{-1})(x,y_{2k-1})^{-1} \cdots (x,y)^{-1} \label{eqn: iterated commutator inverse on right formula} \numberthis
\end{align*}
\end{lem}

\begin{proof}
The first two items may be directly verified. For \cref{eqn: commutator inverse on right formula}, set $z = y^{-1}$ in item $(2)$ of \cref{lem: basic commutator identities}. To deduce \cref{eqn: iterated commutator inverse on right formula}, apply \cref{eqn: commutator inverse on right formula} to obtain
    \[ ((x,y_{k}), y^{-1}) = ((x,y_{k+1}),y^{-1})^{-1}(x,y_{k+1})^{-1}. \]
From this, \cref{eqn: iterated commutator inverse on right formula} follows by induction.
\end{proof}


%% file: Sections/Weighted_theories.tex

In this section, we introduce the algebraic theories of interest. In \cref{sec: filtered bases} this will be used to reprove some classical facts about groups, Lie algebras and associative algebras in the filtered setting. We use the conventions of \cref{sec: group conventions}.

\subsection{Basic definitions}

This section sets out our conventions for filtered and graded objects, used throughout the document. It may be safely skipped on first reading and referred to as necessary.

\begin{defn}
Write $\Z$ for the poset $(\Z, \leq)$, and $\Z^\ds$ for the discrete category with the same objects. Given $I \subset \Z$ and a category $\mathcal C$, write
    \[ \Fil_{I} \mathcal C \coloneqq \Fun(I\op, \mathcal C) \quad \text{and} \quad \Gr_I \mathcal C \coloneqq \Fun(I^{\ds}, \mathcal C) \]
for the categories of $I$-filtered and $I$-graded objects. We'll mostly apply this in the case $I = [n, \infty)$, in which case we abbreviate to $\Fil_{\geq n} \mathcal C$ and $\Gr_{\geq n} \mathcal C$ respectively; thus objects of $\Fil_{\geq n} \mathcal C$ are diagrams
    \[ X(n) \leftarrow X(n+1) \leftarrow \cdots \]
When $I = \Z$ we omit the decoration.
\end{defn}

\begin{defn}
When $\mathbf C$ is a $1$-category, we will write $\Fil_{I}^s \mathbf C \subset \Fil_I \mathbf C$ for the full subcategory spanned by \emph{strict} filtrations, i.e. those for which every map is a monomorphism. 
\end{defn}

\begin{lem}
Suppose that $\mathbf C$ is a presentable $1$-category in which pullbacks commute with filtered colimits. Then the inclusion $\Fil_I^s \mathbf C \hookrightarrow \Fil_I \mathbf C$ admits a reflection, and in particular $\Fil_I^s \mathbf C$ is presentable.
\end{lem}

\begin{proof}
Note that $\Fil_I \mathbf C$ is a functor category, so presentable. For the first part, we need to show that $\Fil_I^s \mathbf C$ is closed under limits and filtered colimits. Note that limits and colimits in $\Fil_I \mathbf C$ are computed pointwise, so we need to show that the limit or filtered colimit of monomorphisms is again a mono. But a map $f$ is monic precisely if its diagonal is an isomorphism. In particular, this condition is preserved by taking limits and filtered colimits since these commute with pullbacks.
\end{proof}

\begin{remark} \label{rem: formula for subgroupification}
Take $\mathbf C = \Set$ and $I = [k, \infty)$. In this case, the reflection is given explicitly by sending $X \mapsto L X$ defined by $LX(k) = X(k)$ and inductively by taking the image $X(n + 1) \twoheadrightarrow LX(n+ 1) \hookrightarrow LX(n)$. This follows from the existence of a unique lift in the diagram
\[\begin{tikzcd}[column sep=small]
	{X(n+1)} && {Y(n+1)} \\
	{LX(n+1)} & {X(n)} & {Y(n)}
	\arrow[from=1-1, to=1-3]
	\arrow[two heads, from=1-1, to=2-1]
	\arrow[hook, from=1-3, to=2-3]
	\arrow[dashed, from=2-1, to=1-3]
	\arrow[from=2-1, to=2-2]
	\arrow[from=2-2, to=2-3]
\end{tikzcd}\]
when $Y$ is strict. The same holds for any $1$-category with (strong epi, mono)-factorisation in the sense of \cite{borceuxHandbookCategoricalAlgebra1994}. For example this is the case for any \emph{regular} $1$-category, in particular in the category of models for any Lawvere theory.
\end{remark}

\begin{defn}
When $I = [n, \infty)$, we also say that $X \in \Fil_I \mathcal C$ is \emph{complete} if $\lim X(n) = 0$. We write $\widehat{\Fil}_I \mathcal C$ for the category of \emph{complete} filtrations.
\end{defn}

\begin{remark}
Completeness in this sense is usually called \define{separatedness}, and our choice of terminology is motivated by the connection to filtered spaces.
\end{remark}

\begin{notation}
When $\mathcal C$ is (symmetric) monoidal with enough colimits, we may equip the categories of filtered objects and graded objects with the (symmetric) monoidal structure $\Daya$ given by Day convolution with respect to addition on $\Z\op$: respectively, these are described by the formulae
    \[ (X \Daya Y)(n) = \colim_{i + j \geq n} X(i) \otimes Y(j) \qandq (X \Daya Y)(n) = \coprod_{i + j = n} X(i) \otimes Y(j). \]
If $I \subset \Z$ is a (possibly nonunital) submonoid, then $\Daya$ restricts to a (nonunital) monoidal structure on $\Fil_{I} \mathcal C$ and $\Gr_I \mathcal C$.
\end{notation}

\begin{remark}
Suppose that $I \subset J$ are subsets of $\Z$. When $\mathcal C$ has enough (co)limits, the restrictions
    \[ \Fil_J \mathcal C \to \Fil_I \mathcal C \qandq \Gr_J \mathcal C \to \Gr_I \mathcal C \]
admit right (respectively left) adjoints. These are given by right (left) Kan extension along $\iota \colon I \hookrightarrow J$, and as such are fully faithful. Pointwise Kan extension gives a concrete formula for the functors $\Lan_\iota$ and $\Ran_\iota$, which for most natural choices of $I, J$ may be easily evaluated. For example, when $I = [n, \infty) \subset \Z$ we will usually view $\Fil_{\geq n} \mathcal C$ as a subcategory of $\Fil \mathcal C$ via \emph{left} Kan extension, sending $X$ to the object
    \[ \cdots = X(n) = X(n) \leftarrow X(n+1) \leftarrow \cdots \]
This has the advantage of being (symmetric) monoidal when $\mathcal C$ is so.
\end{remark}

\begin{ex}
Suppose that $\mathcal C$ is symmetric monoidal, and $I \subset \Z$ is a symmetric monoidal subcategory (possibly nonunital). We will have reason to use both the cartesian and Day monoidal structures on $\Fil_{I} \mathcal C$, and for the avoidance of doubt we write
    \[ \Fil_{I} \theory O \coloneqq \Alg_{\theory O}(\Fil_{I} \mathcal C, \times) \qandq \catname O^{\Daya} \coloneqq \Alg_{\theory O}(\Fil_{I} \mathcal C, \Daya) \]
for the respective categories of algebras over an algebraic theory or operad $\theory O$. For example, an object of $\Fil_{\geq 1} \Grp$ consists of a diagram of groups $G(1) \leftarrow G(2) \leftarrow \cdots$, while an object of $\Mon_\nonu$ is a filtered set $M$ equipped with binary operations
    \[ M(i) \times M(j) \to M(i+j) \]
for every pair $i, j$, satisfying an obvious associativity axiom for any $i,j,k$. 
\end{ex}


\begin{ex}
For much of this section we take $\mathcal C = \Set_*$ to be the category of pointed sets, and work in the nonunital symmetric monoidal categories $\Fil_{\geq 1} \Set_*$ and $\Gr_{\geq 1} \Set_*$; respectively, we have the explicit formulae
    \[ (T \Daya T')(n) = \colim_{i + j \geq n} T(i) \wedge T'(j) \qandq (T \Daya T')(n) = \bigvee_{i + j = n} T(i) \wedge T'(j). \]
In this case, the symmetric monoidal structure on $\Fil_I \Set_*$ restricts to $\Fil_I^s \Set_*$. Given $T \in \Gr_I \Set_*$ and $t \in T(n) \setminus \{0\}$, we write $d(t) \geq n$.
\end{ex}

\subsubsection{Rescaling functors}
To keep track of filtration, it will be useful to introduce names for both the additive and multiplicative shift functors. We use the same conventions for graded objects.

\begin{defn} \label{def: rescaling functors}
\begin{enumerate}
\item For $n \in \Z_{\geq 0}$, define the \define{shift} $[+n]$ on $\Fil \mathcal C$ by restricting along 
	\[ (-)-n : \Z \to \Z, \]
    so
	\( X[+n](i)  =  X(i-n). \)
Similarly, write $[-n]$ for restriction along
	\[ (-)+n : \Z \to \Z. \]
We use the same notation when $I \subset \Z$ is closed under $\pm k$.

\item For $n \in \Z_{\geq 1}$, define the \define{contraction} $[/n]$ on $\Fil \mathcal C$ by restricting along
	\[ (-) \cdot n : \Z \to \Z. \]
This is a (symmetric) monoidal functor when $\mathcal C$ is so and we use the Day convolution for $+$ on the source. We will use the same symbol whenever $I \subset \Z$ is closed under multiplication by $n$.

\item If $n \neq 0$, define the \define{dilation} $[\cdot n]$ by restricting along
	\[ \lfloor -/n \rfloor : \Z \to \Z. \]
Note that $[\cdot n]$ is right adjoint to $[/n]$: for example, this right adjoint may be computed as the right Kan extension along $(-) \cdot n : \Z\op \to \Z\op$, so that
    \[ X [\cdot n](i) = \lim_{nj \leq i} X(j) = X(\lfloor i/n \rfloor). \]
Alternatively, note that $(-)\cdot n \dashv \lfloor -/n \rfloor$ as functors $(\Z, \leq) \to (\Z, \leq)$. In particular, the functor $[\cdot n]$ is lax (symmetric) monoidal whenever $\mathcal C$ is so. Moreover, we have that $[/n] \circ [\cdot n] \simeq \id$, so that $[\cdot n]$ is fully faithful.

\item Finally, we will consider the symmetric monoidal functor $\exp_n \colon (\Z_{\geq 0},+) \to (\Z_{\geq 1}, \times)$ sending $a \mapsto n^a$. We write
    \[ [\exp_n] \coloneqq (\exp_n)_! : \Fil_{\geq 0} \mathcal C \rightleftarrows \Fil_{\geq 1} \mathcal C : [\log_n] \coloneqq (\exp_n)^* \]
for the induced adjunction, so that
    \[ [\exp_n](X)(i) = \colim_{n^j \geq i} X(j) = X(\lceil \log_n(i) \rceil) \qandq [\log_n](i) = X(p^i). \]
\end{enumerate}
\end{defn}

\begin{remark}
Our notation is slighty inconsistent in that we use
    \[ [\cdot n] = (\cdot n)_* \qandq [\exp_n] = (\exp_n)_! \]
We allow ourselves this abuse since the other adjoints will play no role.
\end{remark}

\begin{defn}
Suppose that $I \subset \Z$ and $\sh(-)$ (for shift) is any of the functors $[+n], [\cdot n], [/n]$. We extend $\sh$ to $\Fil_I \mathcal C$ by composing
	\[ \Fil_I \mathcal C \xrightarrow{\Lan} \Fil_I \mathcal C \xrightarrow{\sh} \Fil \mathcal C \to \Fil_I \mathcal C. \]
For example, when $I = [m,\infty)$ we have the following explicit description: $X[-1]$ is the obvious shift to the left, while $X[+1]$ is the object displayed below:
	\[ X(m) \xleftarrow{\id} X(m) \leftarrow X(m+1) \leftarrow \cdots. \]
In particular, the extended functor $\sh$ is not in general fully faithful, even when the $\Z$-indexed version is so. However, we \emph{do} have fully faithfulness of $[\cdot n]$ when $I = \Z_{\geq 0}$ or $\Z_{\geq 1}$, at least when $n$ is positive; indeed, in this case $[\cdot n]$ and $[/n]$ are restricted from endofunctors on $I$.
\end{defn}

\begin{defn}
We will fix some further notation for filtered objects. Fix $I \subset \Z$.
\begin{enumerate}
    \item Suppose that $\mathcal C$ has an initial (terminal) object. For each $n \in I$ there is a functor $\ev_n \colon \Fil \mathcal C \to \mathcal C$, with fully faithful adjoints
    \begin{align*}
    (\ev_n^L C)(m) = \left\{ \begin{array}{cc}
         C & m \leq n \\
         \varnothing & m > n
    \end{array} \right. \quad \text{and} \quad
    (\ev_n^R C)(m) = \left\{ \begin{array}{cc}
         * & m < n \\
         C & m \geq n
    \end{array} \right.
    \end{align*}
    We will also write $C\langle n \rangle \coloneqq \ev_n^L C$. We omit this, writing just $C$, when $n = 1$ and it is unlikely to cause confusion.

    \item Extending this notation, we write
       \[ \ev_{-\infty} \coloneqq \colim_n : \Fil \mathcal C \to \mathcal C \]
    when $\mathcal C$ has sequential colimits, and likewise $\ev_\infty$ for the limit.

    \item If $I = [n, \infty)$, there is a natural transformation $\tau \colon [-1] \to \id$, induced by the natural transformation $(-) + 1 \to \id$ in $I \op$.
\end{enumerate}
\end{defn}

\subsection{N-series and the lower central series}
In this section we introduce the theory of N-series, which categorifies the lower central series. The main tenet of this article is that N-series allow us to deform the theory of groups into that of Lie algebras; this is certainly not a new observation, but phrasing it as a statement at the level of theories gives rise to interesting categories that seem not to have been studied before.

Recall that if $\mathrm P, \Sigma \subset \Pi $ are subgroups, then $(\mathrm P, \Sigma) \subset \Pi$ denotes their commutator subgroup.

\begin{defn}[Lazard \cite{lazardGroupesNilpotentsAnneaux1954}]
An \define{N-series} is a filtered group $G \in \Fil_{\geq 1} \Grp$ satisfying the following conditions:
\begin{enumerate}
    \item $G$ is \emph{strict}: each map $G(i+1) \to G(i)$ is monic,

    \item $G$ is \define{central}: For any integers $i,j \geq 1$ we have an inclusion
        \[ (G(i), G(j)) \subset G(i+j) \]
    as subgroups of $G(1)$. \label{item: definition of centrality}
\end{enumerate}
Under the assumption of strictness, centrality is a property. Thus N-series form a full subcategory $\NSer_\Z \subset \Fil_{\geq 1} \Grp$.
\end{defn}

\begin{remark} \label{rem: diagramatic centrality}
One can reformulate \cref{item: definition of centrality} diagramatically as follows: $G$ is central if for any $i,j \geq 1$ there is a dashed arrow as below:
\[\begin{tikzcd}
	{G(i)} \\
	{G(i) \times G(j)} & {G(1)/G(i+j)} \\
	{G(j)}
	\arrow["{(\id, 0)}"', from=1-1, to=2-1]
	\arrow["{G(i \geq 1)}", from=1-1, to=2-2]
	\arrow[dashed, from=2-1, to=2-2]
	\arrow["{(0, \id)}", from=3-1, to=2-1]
	\arrow["{G(j \geq 1)}"', from=3-1, to=2-2]
\end{tikzcd}  \label{fig: centrality} \numberthis \]
In particular, the condition of centrality may be phrased using only binary products and reflexive coequalisers. Note that the dashed arrow is unique, if it exists: indeed, this follows from the fact that the canonical map $\Pi \sqcup \Sigma \to \Pi \times \Sigma$ is onto, for any groups $\Pi$ and $\Sigma$.
\end{remark}

\begin{remark}
Since $2i > i$ for positive $i$, \cref{item: definition of centrality} ensures that the associated graded of an N-series is abelian; in particular, $\overline{x^y} = \overline x$.
\end{remark}

In fact, N-series are defined so that the following stronger properties also hold:

\begin{lem}
Let $G$ be an N-series.
\begin{enumerate}
    \item For any $j \geq i \geq 1$, the exact sequence of groups
        \[ 0 \to G(j)/G(i+j) \to G(i)/G(i+j) \to G(i)/G(j) \to 0 \]
    is a central extension.

    \item $\gr G$ admits canonically the structure of a graded Lie algebra over $\Z$.
\end{enumerate}
\end{lem}

\begin{proof}
\begin{enumerate}
    \item The inclusion
        \[ G(j)/G(i+j) \to G(i)/G(i+j) \]
    is central since $(G(i), G(j)) \subset G(i+j)$.

    \item Centrality ensures that the group commutator $(-,-)$ descends to a well-defined binary operation on $\gr G$. That this is a Lie bracket follows from the group-theoretic Leibniz identity
        \[ (x^y,(y,z))(y^z,(z,x))(z^x,(x,y)) = 1. \qedhere \]
\end{enumerate}
\end{proof}

A prototypical example of N-series is the lower central series of any group. In fact, we will here \emph{define} the lower central series by specialising the following result:

\begin{prop} \label{lem: central reflection}
The inclusion $\NSer_\Z \hookrightarrow \Fil_{\geq 1}\Grp$ admits a left adjoint $\gamma_\Z \colon \Fil_{\geq 1} \Grp \to \NSer_\Z$.
\end{prop}

\begin{proof}
By \cite{adamekReflectionsLocallyPresentable1989}, we need to show that $\NSer_\Z \subset \Fil_{\geq 1} \Grp$ is closed under limits and filtered colimits. We have already shown that this holds for $\Fil_{\geq 0}^s \Grp$, so it remains to prove that centrality is preserved when taking limits and filtered colimits of strict filtrations (equivalently in $\Fil_{\geq 1}^s \Grp$ or $\Fil_{\geq 1} \Grp$).

Recall that centrality of a filtered group may be tested using only binary products and reflexive coequalisers (\cref{rem: diagramatic centrality}). This implies that $\NSer \subset \Fil_{\geq 1} \Grp$ is closed under small products and sifted (in particular filtered) colimits; we will conclude by  checking that it is closed under kernels, which we do by hand. 

Thus fix a map of N-series $f \colon G \to G'$, and write $K$ for the kernel (taken in $\Fil_{\geq 1} \Grp$). We must show that $(K(i),K(j)) \subset K(i+j)$ for any $i,j \geq 1$, so fix $x \in K(i) = \ker f(i)$ and $y \in K(j) = \ker f(j)$. We have $(x,y) \in G(i+j) \subset G(1)$ by centrality of $G$, and in $G'(1)$ we have $f((x,y)) = (f(x), f(y)) = 0$. Since $G'$ is strict we deduce that $f((x,y)) = 0 \in G'(i+j)$, so $(x,y) \in K(i+j)$. This shows that $K$ is central, which completes the proof.
\end{proof}

\begin{defn}
The \define{lower central series} is the left adjoint to
    \[ \NSer_\Z \hookrightarrow \Fil_{\geq 1} \Grp \xrightarrow{\ev_1} \Grp. \]
If $\Pi$ is group, we abuse notation by writing $\gamma_\Z \Pi$ for its lower central series, obtained explicitly by applying $\gamma_\Z$ to the filtered group $\ev_1^L \Pi = (\Pi \supset 0 \supset \cdots)$.

We write $\nser$ for the composite left adjoint
    \[ \Fil_{\geq 1} \Set_* \xrightarrow{\grp} \Fil_{\geq 1} \Grp \xrightarrow{\gamma_\Z} \NSer. \]
We also sometimes abuse notation by writing
    \( \nser(T) \)
when $T$ is a graded pointed set, in which case we mean the lower central series of the free filtered group with generators $\bigvee_{i \geq \star} T(i)$.
\end{defn}

The following shows that this matches the usual definition:

\begin{lem} \label{lem:LCS is central}
Let $\Pi$ be a group and $G = \gamma_\Z \Pi$ its lower central series. Then $G$ satisfies the following inductive formula:
    \[ G(1) = \Pi \quad \text{and} \quad G(j+1) = (\Pi, G(j)) \subset \Pi. \label{eqn: LCS formula} \numberthis \]
\end{lem}

\begin{proof}
Write $G'$ for the filtered group defined inductively by \cref{eqn: LCS formula}. It is classical \cite[Section~II.3]{serreLieAlgebrasLie1992} that $G'$ is central, and the identity morphism
    \[ \Pi \to \ev_1 G' = \Pi \]
induces a map of filtered groups $\ev_1^L \Pi \to G'$. To see that this is a unit morphism for the adjunction, note that if $N$ is any N-series then any map $\ev_1^L \Pi \to N$ extends over $G'$, since $(N(1), N(j)) \subset N(j+1)$ for each $j$; since $G'$ is strict, this extension is unique.
\end{proof}

\subsubsection{Digression: Necessity of restricting to strict filtrations} \label{sec: strict filtrations}
One might hope that the rather drastic step of restricting to $\Fil^s_{\geq 1} \Grp$ can be avoided, in which case $\NSer_\Z$ would be projectively generated. Indeed, centrality as formulated in \cref{fig: centrality} makes sense as a property without restricting to strict filtrations, and determines a full subcategory $\Fil_{\geq 1}\cen \Grp \subset \Fil_{\geq 1} \Grp$. However, the proof of \cref{lem: central reflection} fails without assuming strictness, as we demonstrate with a counterexample:

\begin{lem}
The full subcategory $\Fil_{\geq 1}\cen \Grp \subset \Fil_{\geq 1} \Grp$ is not closed under kernels.
\end{lem}

\begin{proof}
Define $G, G' \in \Fil_{\geq 1} \Grp$ as follows:
    \[ G(n) = \left\{ \begin{array}{ll}
        \grp\{x,y\} & n = 1 \\
        \ker(\grp \{x,y\} \to \grp\{x\}) & n > 1
    \end{array} \right. \qandq G'(n) = \left\{ \begin{array}{ll}
        0 & n=1 \\
        \grp \{x \wedge y\} & n>1
    \end{array} \right. \]
It is straightforward to check that $G$ and $G'$ are central: since both are constant above filtration $1$, this is almost an empty condition.

On the other hand, $G(2)$ is a free group, and $(x,y) \in G(2)\subset \grp \{x,y\}$ may be taken as one element in a generating set (this is one consequence of the group theoretic Hilton-Milnor theorem \cref{lem: HM in Grp}). In particular, we may define a map $q \colon G \to G'$ sending $(x,y) \mapsto x \wedge y$ and all other basis elements to zero; set $K \coloneqq \ker(q) \in \Fil \Grp$. Then $K$ is not central, since $(x,y) \in K(1)$ does not lift to $K(2)$: indeed, any such lift must map to $(x,y) \in G(2)$.
\end{proof}

\begin{warning}
Simple counterexamples show that the localisation $\gamma_\Z$ is not left exact, and the inclusion $\NSer \hookrightarrow \Fil_{\geq 1} \Grp$ does not preserve finite coproducts. We also do not know if there is an inductive formula for $\gamma G$ in general, as in the case $G = \Pi \langle 1 \rangle$.
\end{warning}

\subsection{Filtered Hall sets}
In the unfiltered setting, one notion of `basis' for a free group is that of a \define{Hall set} \cite[\S4.1]{reutenauerFreeLieAlgebras1993}. We will generalise this to the filtered setting.

\begin{defn}
Write $\Mag$ for the category of nonunital magmas in $(\Gr_{\geq 1} \Set_*, \Daya)$. Explicitly, such a structure consists of binary operations
    \[ M(i) \wedge M(j) \to M(i+j) \]
for all $i,j$, which are not required to be unital or associative. We write
    \[ \fmag : \Gr_{\geq 1} \Set_* \to \Mag : \forget \]
for the resulting adjunction; after forgetting, one has $\fmag = \bigvee_{r \geq 1} (\fmag)_r$, where
    \[ (\fmag)_1 \coloneqq \id \quad \text{and} \quad (\fmag)_r \coloneqq \bigvee_{i + j = r} (\fmag)_i \Daya (\fmag)_j. \]
Elements of $\fmag T$ may be represented by binary rooted trees, with leaves labelled by elements of $T$. We write $\ell(t)$ for the number of leaves (so $\ell(t) = \ell$ precisely when $t \in (\fmag)_\ell (T)$), and $d(t)$ for the degree of $t$ as an element of the underlying graded set of $\fmag T$. Any such $t$ may be written uniquely as $t = t_1 t_2$, where 
    \[ \ell(t_i) < \ell(t) \quad \text{and} \quad d(t_i) < d(t) \qquad \text{for } i = 1,2. \]
\end{defn}


\begin{defn}[Compare \cite{reutenauerFreeLieAlgebras1993}, \S~4.1] \label{def: Hall sets}
Let $T \in \Gr_{\geq 1} \Set_*$. A \define{Hall set} for $T$ is a pair $(H, \geq)$ consisting of a graded subset $H \subset \fmag T$ together with a total order on the underlying set of $H$. These are subject to the following requirements:
\renewcommand{\labelenumi}{(\arabic{enumi})}
\begin{enumerate}
    \item $T \subset H$, \label{item: Hall atioms 2}
    
    \item for any $h = h_1 h_2 \in H \setminus T$, one has $h_2 \in H$ and $h > h_2$,  \label{item: Hall atioms 3}
    
    \item for any $t = t_1 t_2 \in \fmag (T) \setminus T$, one has $t \in H$ if and only if $t_1, t_2 \in H$ and the following conditions hold:
        \begin{enumerate}
            \item $t_1 > t_2$,
            \item either $t_1 \in T$, or $t_1 = t_1' t_1''$ with $t_1'' \leq t_2$.
        \end{enumerate}
         \label{item: Hall atioms 4}

    \item if $h, h' \in H$ with $d(h) \geq d(h')$ then $h \geq h'$,  \label{item: Hall atioms 1}
\end{enumerate}
\renewcommand{\labelenumi}{\roman{enumi}}
\end{defn}

\begin{remark}
Up to reversing the ordering, \cref{item: Hall atioms 2,item: Hall atioms 3,item: Hall atioms 4} agree with Reutenauer's definition; we have chosen to reverse the ordering so as to have \cref{item: Hall atioms 1} as stated, but one could instead replace $\geq$ with the opposite ordering and take in place of \cref{item: Hall atioms 1} the axiom 
\begin{enumerate}
    \item[$(4)'$] if $d(t) \geq d(t')$ then $t \leq t'$. 
\end{enumerate}
In particular, any Hall set for $T \in \Gr_{\geq 1} \Set_*$ gives a Hall set for the underlying pointed set when we forget the grading.
\end{remark}

\begin{lem}
Let $T \in \Gr \Set_*$. Then $T$ admits a Hall set.
\end{lem}

\begin{proof}
Suppose that $\geq$ is a total order on $\fmag T$ such that
\begin{enumerate}
    \item if $d(t) \geq d(t')$ then $t \geq t'$,
    \item if $t = t_1 t_2$ then $t > t_2$.
\end{enumerate}
Then as in \cite[Proposition~4.1]{reutenauerFreeLieAlgebras1993} we may take $H = \bigcup H^{(i)}$, the union of a sequence $H^{(1)} \subset H^{(2)} \subset \cdots$ defined inductively by $H^{(1)} = T$ and for $i > 1$ by the following rule:
\begin{itemize}
    \item[$(\ast)$] given $t = t_1 t_2$ in $\fmag T$, we have $t \in H^{(i+1)} \setminus H^{(i)}$ if and only if $t_1, t_2 \in H^{(i)}$ and the conditions in \cref{item: Hall atioms 4} hold.
\end{itemize}
To conclude, we need only show that such an order $\geq$ exists. We give one possible choice: to this end, choose an arbitrary ordering on letters compatible with the grading. For arbitrary trees, set $t > t'$ if one of the following holds:
\begin{itemize}
    \item $d(t) > d(t')$,
    \item $d(t) = d(t')$, and $t \in \fmag(T) \setminus T$ is a proper tree while $t' \in T$ is a letter,
    \item $d(t) = d(t')$, both $t^{(i)}$ are proper trees and, writing $t^{(i)} = t_1^{(i)} t_2^{(i)}$, one of the following holds:
    \begin{itemize}
        \item $t_2 > t_2'$,
        \item $t_2 = t_2'$ and $t_1 > t_1'$.
    \end{itemize}
\end{itemize}
In particular, it follows that for $t = t_1 t_2$ we have $t > t_2$. In the third case, we use the fact that writing $t = t_1 t_2$ decreases the length. We may therefore use the algorithm above to define $\geq$ inductively on the subsets
    \[ (\fmag)_{\leq \ell}(T) \coloneqq \left\{t \in \fmag T: \ell(t) \leq \ell \right\}. \qedhere \]
\end{proof}


\begin{remark}
Suppose that $T \in \Gr \Set_*$ is pointwise finite, in the sense that each $T_i$ is finite. Then given a Hall set $H$ for $T$ and $h \in H$, there are finitely many $h' \leq h$. Indeed, all but finitely many $t \in \fmag T$ are greater than $h$, so there are finitely many elements of $\fmag(T)$ smaller than $h$.
\end{remark}

Our next task is to prove that Hall sets provide bases for free Lie algebras. We prove this as a filtered version of the classical Poincar\'e-Birkhoff-Witt (PBW) theorem, which follows easily from the unfiltered version.

\begin{defn}
In any algebra $A$, we denote by $[x,y] \coloneqq xy - yx$ the usual bracket on $A$. We also write $\ad(x) \coloneqq [-,x] \colon A \to A$.
\end{defn}

\begin{constr}
Fix $T \in \Gr \Set_*$, and a Hall set $H$ for $T$. We write $\Z \langle T \rangle \in \Alg^{\Daya}$ for the graded algebra of noncommutative polynomials, which is the free noncommutative algebra generated by $T$. For each $h \in H$, we define a \define{Hall polynomial}
    \( P_h \in \Z \langle T \rangle \)
by restricting to $H$ the unique magma map
    \[ \fmag T \to (\Z\langle T\rangle, [-,-]) \]
extending the inclusion of $T$.
\end{constr}

\begin{remark}
In other words, $h \mapsto P_h$ is obtained inductively by the rules
\begin{itemize}
    \item $P_h = h$ if $h$ is a letter,
    \item $P_h = [P_{h_1}, P_{h_2}]$ if $h = h_1 h_2$.
\end{itemize}
Note that by construction, each $P_h$ is homogeneous in both polynomial degree (of length $\ell(h)$) and internal degree (of degree $d(h)$): indeed, this is true for $h$ a letter and preserved by taking brackets.
\end{remark}

\begin{thm}[Graded Poincar\'e-Birkhoff-Witt] \label{lem: filtered PBW}
Let $T \in \Gr_{\geq 1} \Set_*$, and write $V = \Z \{T\}$.
\begin{enumerate}
    \item The Hall polynomials $P_h$ form a homogeneous $k$-basis for the free Lie algebra $\lie V$.

    \item The nondecreasing products
        \[ P_{h_1} \cdots P_{h_n} \qquad h_i \in H, h_1 \leq \cdots \leq h_n, \]
    including the empty product, form a homogeneous $k$-basis for the tensor algebra $\tens V$.
\end{enumerate}
In particular, the canonical map $\pi \colon \lie V \to \tens V$ is injective for any filtered free abelian group $V$.
\end{thm}

\begin{proof}
The induced map
    \[ \varphi_H : k\{ P_{h_1} \cdots P_{h_n} : h_i \in H, h_1 \leq \cdots \leq h_n \} \to \Z \langle T \rangle \]
respects the grading so long as we give $P_{h_1} \cdots P_{h_n}$ grading $d = \sum_i d(h_i)$. To check that this is an isomorphism it suffices to do so after forgetting the grading, in which case the assertion is classical, e.g. \cite[Theorem~4.9(ii)]{reutenauerFreeLieAlgebras1993}, since $H$ determines a Hall set for the underlying set of $T$. It follows from \cite[Theorem~4.9(i)]{reutenauerFreeLieAlgebras1993} that the submodule spanned by $P_h$ with $h \in H$ is the closure of $K \{ T \} \subset \tens T$ under the Lie bracket, again since this is the case when we forget the grading. To see that this really is the free graded Lie algebra $\lie T$, note that a map of graded sets
    \( T \to \mathfrak g \)
into a graded Lie algebra $\mathfrak g$ extends uniquely to a map of ungraded Lie algebras $K\{P_h\} \to L$, by the universal property in the ungraded case \cite[95]{reutenauerFreeLieAlgebras1993}. This is necessarily compatible with the grading since it is so on generators. This gives the required universal property.
\end{proof}

\subsection{Filtered algebras} \label{sec: filtered algebras}
As indicated by the proof of the filtered Hall basis theorem, it is often useful to study objects of interest by embedding them in algebras. As well as Lie algebras, this will be key in studying filtered groups; in fact, filtered algebras constitute a setting in which we can put filtered groups and graded Lie algebras on equal footing. One could more generally study filtered Hopf algebras; we expect that this is a useful persepective, but do not expand on it here.

\begin{defn}
For us, a \define{filtered algebra} $A = (R, I(\star))$ will be an associative and unital algebra in $(\Fil_{\geq 0}^s \Ab, \Daya)$. Explicitly, this consists of an associative unital algebra $R = I(0)$ equipped with a filtration by two-sided ideals $I(j)$, such that for any $i,j \geq 0$ we have
	\( I(i)I(j) \subset I(i+j). \)
We write $\FAlg$ for the category of filtered algebras, and $\FAlg_K$ for the obvious generalisation to filtered algebras over a base ring $K$.
\end{defn}

\begin{ex}
If $T \in \Fil_{\geq 1}^s \Set$, then $K\langle T \rangle \in \FAlg_K$ has underlying algebra given by the algebra of noncommuting polynomials in $T(1)$, filtered by ideals
	\[ O(n) = (T(n)) + \sum_{j = 1}^{n-1} O(j)O(n-j). \label{eqn: filtered tensor algebra} \numberthis \]
The functor $T \mapsto K \langle T \rangle$ is left adjoint to the forgetful functor $\FAlg_K \to \Fil^s \Set$. Similarly, if $(T,x_0)$ is pointed then we define $\widetilde K \langle T \rangle \coloneqq K \langle T \rangle/(x_0)$; this is left adjoint to the forgetful functor (pointed at $0$).
\end{ex}


\begin{ex}
Any $G \in \Fil_{\geq 1}^s \Grp$ has a filtered group algebra $K[G] \in \FAlg_K$. Explicitly, if $G(1) = \Pi$ then $K[G]$ has underlying algebra $K[\Pi]$, filtered by ideals
	\[ \Delta(n) = (g - 1 : g \in G(n)) + \sum_{j = 1}^{n-1} \Delta(j)\Delta(n-j). \label{eqn: filtered group algebra} \numberthis \]
The functor $G \mapsto K[G]$ is left adjoint to the functor of units $(-)^\times \colon \FAlg_K \to \Fil_{\geq 1}^s \Grp$ sending $A = (R,I)$ to
	\[ A^\times(j) = R^\times \cap (1 + I(j)) \]
for $A = (R,I)$. In particular, if $G = \ev_1^L \Pi$ then $K[G]$ has underlying algebra $K[\Pi]$, equipped with the $\Delta$-adic filtration for $\Delta$ the augmentation ideal. In this case, $D_{*}(\Pi) \coloneqq A^\times$ are the \define{dimension subgroups} of $\Pi$.
\end{ex}

The following is well-known:

\begin{prop} \label{lem: units in a filtered algebra are central}
If $A \in \FAlg_K$ then $A^\times \in \NSer$. In particular, for any $G \in \Fil_{\geq 1}^s \Grp$, the unit morphism $G \to K[G]^\times$ factors over $\gamma G$.
\end{prop}

\begin{proof}
It is obvious that $A^\times$ is strict, so we must show that it is central: that is, given units $x, y \in R^\times$ such that $x \in 1 + I(i)$ and $y \in 1 + I(j)$, we must show that $(x,y) \in 1 + I(i+j)$. For this, write
	\[ x = 1 + X, \quad y = 1 + Y, \quad x^{-1} = 1 + X', \quad y^{-1} = 1 + Y', \label{eqn: reindexing for proving that inclusion of units is magma homomorphism} \numberthis \] 
so that
	\[ (x,y) = (1+X')(1+Y')(1+X)(1+Y). \]
Now expand out and simplify using $X + X' + X'X = 0 = Y + Y' + YY'$, to deduce that
	\[ (x,y) = 1 + XY + Y'X + X'Y'X + X'XY + Y'XY + X'Y'XY \in 1 + I(i+j), \label{eqn: commutator in algebra} \numberthis \]
as claimed.
\end{proof}

\begin{warning}
In general, the inclusion $\gamma_j \Pi \subset D_j\Pi$ is strict \cite{ripsFourthIntegerDimension1972}, though it is an equality for free groups. As such, the inclusion of ideals
    \[ (g-1 : g \in \gamma_n G) \subset \Delta(n) \]
for a filtered group $G$ is in general strict.
\end{warning}

\begin{defn}
For $G$ a strictly filtered group, write $\rho \colon G \to K[G]$ for the map of filtered sets $\rho(g) = g-1$.
\end{defn}
    
\begin{lem}
The map $\rho$ induces
\begin{enumerate}
    \item a morphism $\gr G \to \mathbf G_a(\gr K[G])$ in $\Gr_{\geq 1} \Grp$,
    \item a morphism $(G, (-,-)) \to (\gr K[G], [-,-])$ in $\Mag$.
\end{enumerate}
\end{lem}

\begin{proof}
Similar to the previous lemma we write $x = 1 + X$ and $y = 1 + Y$ in $K[G]$, with $X \in \Delta(d(x))$ and $Y \in \Delta(d(y))$. For the first claim note that whenever $d(x) = d(y) = i$,
    \[ \rho(xy) = X + Y + XY \equiv \rho(x) + \rho(y) \mod \Delta(i+1) \]
so that each of the maps $\rho \colon \gr_i G \to \gr_i K[G]$ is a group homomorphism. Similarly, it follows from \cref{eqn: commutator in algebra} that
    \[ \rho((x,y)) \equiv XY + Y'X \mod \Delta(d(x) + d(y) + 1), \]
where $y^{-1} = 1 +Y'$. Since $y^{-1}y = 1$ we have
    \[ 0 = Y + Y' + Y'Y \equiv Y + Y' \mod \Delta(d(y)+1) \]
and so $\rho((x,y)) \equiv XY - YX = [\rho(x), \rho(y)]$.
\end{proof}

%% file: Sections/Filtered_bases.tex

In this section we prove some more sophisticated results in filtered algebra, which will serve as the key technical ingredients in the constructions of \cref{sec: synthetic spaces,sec: EHP}. We discuss the relation between the lower central series and free Lie algebras, which is what allows for an identification of the special fibre of $\PSyn$. Specifically, we extend the theorems of Witt and Zassenhaus to the filtered setting, respectively in \cref{sec: Magnus-Witt,sec: Magnus-Zassenhaus}. In \cref{sec: HM}, we also prove a version of the Hilton-Milnor splitting at the level of (possibly restricted) N-series, relating the classical versions for groups and Lie algebras.

As in the previous section, we use the conventions of \cref{sec: group conventions} without further mention.

\subsection{Magnus-Witt theorem} \label{sec: Magnus-Witt}
Suppose that $G$ is a filtered group. Then $\gr \gamma_\Z G$ is a Lie algebra, and so the canonical map $\gr G \to \gr \gamma_\Z G$ factors as follows:
    \[ \gr G \to \gr G^\ab \to \lie(\gr G^\ab) \xrightarrow{\theta} \gr \gamma_\Z G. \]
We will say that a filtered group is \define{free} if it admits a (strictly) filtered set of free generators: that is, it is in the essential image of the left adjoint. In this section, we use \cref{lem: filtered PBW} to prove the following:

\begin{thm}[Filtered Magnus-Witt theorem] \label{lem: filtered Witt}
For any free filtered group $G$, the map
    \[ \theta : \lie \gr G^\ab \to  \gr \gamma_\Z G \]
is an isomorphism.
\end{thm}

\begin{remark}
The conclusion of the Magnus-Witt theorem need not hold for groups that are not free.
\end{remark}

\begin{cor} \label{lem:grIsAHomomorphism}
Associated graded is a homomorphism of theories $\NSer_\Z \to \Lie_\Z$, and the following square of theories commutes:
\[\begin{tikzcd}
	\Grp & \NSer_\Z \\
	\Ab & \Lie_\Z
	\arrow["\gamma_\Z", from=1-1, to=1-2]
	\arrow["\ab"', from=1-1, to=2-1]
	\arrow["\gr", from=1-2, to=2-2]
	\arrow["\lie"', from=2-1, to=2-2]
\end{tikzcd}\]
\end{cor}

\begin{proof}
The second point is just a special case of \cref{lem: filtered Witt}. For the first, note that the composite $\gr \circ \gamma_\Z \colon \Fil_{\geq 1} \Grp \to \Lie_\Z$ preserves colimits, since $\lie \gr (-)^\ab$ is a left adjoint. But $\gamma_\Z$ is an essentially surjective left adjoint, so $\gr$ preserves coproducts too.
\end{proof}

As such, the theory $\NSer_\Z$ may be thought of as a one-parameter deformation of the theory of groups, with special fibre given by the theory of Lie algebras. We pursue this perspective more seriously in \cref{sec: synthetic spaces}.

\begin{constr}
Suppose that $G \in \Fil_{\geq 1}^s \Grp$. We extend the map $\rho \colon g \mapsto g-1$ in two ways:
\begin{enumerate}
    \item To a map $\pi' \colon \gr \gamma G \to \gr \Z[G]$. Indeed, \cref{lem: units in a filtered algebra are central} ensures that the unit $G \to \Z[G]^\times$ factors canonically over $\gamma G \to \Z[G]^\times$, so that any $x \in \gamma_i G$ has image in $1 + I(i)$; equivalently, $\rho(x) \in I(i)$. In particular, $\rho$ descends to a map $\pi'$ as desired. Note that this is a map of Lie algebras, since the Lie bracket on $\gr \gamma G$ is induced by the commutator.
    
    \item To an algebra map $\theta' \colon \tens \gr G^\ab \to \gr \Z[G]$. For this, it suffices to define a map of graded abelian groups $\gr G^\ab \to \mathbf G_a(\gr \Z[G])$. We take the map of groups $\rho \colon \gr G \to \mathbf G_a(\gr \Z[G])$, which factors over the abelianisation since the target is abelian.
\end{enumerate}
Altogether, we obtain the following commutative diagram of Lie algebras
\[\begin{tikzcd}
	{\lie \gr G^\ab} & {\tens \gr G^\ab} \\
	{\gr \gamma_\Z G} & {\gr K[G]}
	\arrow["\pi", from=1-1, to=1-2]
	\arrow["\theta"', from=1-1, to=2-1]
	\arrow["{\theta'}", from=1-2, to=2-2]
	\arrow["{\pi'}"', from=2-1, to=2-2]
\end{tikzcd} \numberthis \label{fig: diagram for proving Witt theorem} \]
\end{constr}

The map $\pi$ is an inclusion by PBW (\cref{lem: filtered PBW}). Injectivity of $\theta$ will thus follow from the following:

\begin{lem} \label{lem: theta' is injective for Witt theorem}
If $G$ is free, the map $\theta'$ in \cref{fig: diagram for proving Witt theorem} is (levelwise) injective.
\end{lem}

The statement of the lemma, and indeed \cref{fig: diagram for proving Witt theorem}, make no reference to a particular presentation. Nevertheless, the following will be used in the proof:

\begin{defn}
Suppose that $T \in \Gr_{\geq 1} \Set_*$. We define the $K$-\define{Magnus algebra} of $T$ as the filtered $K$-algebra
    \[ \widetilde K \llangle T \rrangle \coloneqq \widetilde K\langle T \rangle^\wedge, \]
the completion of the tensor algebra. The \define{Magnus embedding} is the map of monoids
    \[ \magnus: \grp T \to \mathbf M_m(\widetilde \Z \llangle T \rrangle) \label{eqn: magnus embedding} \numberthis \]
extending the map $\mon T \to \mathbf M_m( \widetilde \Z \langle T \rangle)$ defined on generators by
    \( t \mapsto 1 + t. \)
Writing $G = \grp T$, we also write $\magnus$ for its extension to a map of filtered algebras $\Z[G] \to \widetilde \Z \llangle T \rrangle$. The latter is a map of filtered algebras, i.e. satisfies $\magnus(\Delta(n)) \subset I(n)$: using the formulae \cref{eqn: filtered tensor algebra,eqn: filtered group algebra} it is enough to observe that it preserves filtration of the generators $t$, which is clear from the way $\magnus$ is defined.
\end{defn}

\begin{proof}[Proof. (\cref{lem: theta' is injective for Witt theorem})]
Since $G$ is free, we may pick a basis $G = \grp T$. This defines a Magnus embedding $\Z[G] \to \widetilde \Z\llangle T \rrangle$, and to see that $\theta'$ is injective we will prove that its composite with $\gr(\magnus)$ is so. For this, note that the diagram
\[\begin{tikzcd}[column sep=tiny]
	{\widetilde \Z \langle T \rangle} & {\tens \gr G^\ab} & {\gr \Z[G]} \\
	{\widetilde\Z \llangle T \rrangle} && {\gr \widetilde\Z\llangle T \rrangle}
	\arrow["\sim", from=1-1, to=1-2]
	\arrow["c"', from=1-1, to=2-1]
	\arrow["{\theta'}", from=1-2, to=1-3]
	\arrow["{\gr(\magnus)}", from=1-3, to=2-3]
	\arrow["q"', from=2-1, to=2-3]
\end{tikzcd}\]
commutes, as can be checked on generators. Here $c$ and $q$ denote the canonical maps; their composite is injective, since the source admits a homogenous basis (given either by monomials or by Hall polynomials) and the filtration is Hausdorff.
\end{proof}

\begin{cor}
If $G$ is free, then $\theta \colon \lie \gr G^\ab \to \gr \gamma_\Z G$ is levelwise injective.
\end{cor}

\begin{proof}
We use the diagram \cref{fig: diagram for proving Witt theorem}. In light of \cref{lem: theta' is injective for Witt theorem,lem: filtered PBW}, we see that the top right composite is injective, and hence $\theta$ is too. 
\end{proof}

To complete the proof of the Magnus-Witt theorem, it remains to prove surjectivity of $\theta$; in fact, this holds for \emph{any} $G$. The following definition will be useful, and mirrors that of the Hall polynomials.

\begin{constr}
Suppose that $G \in \Fil_{\geq 1} \Grp$, and fix a map $f \colon \grp T \to G$. We write
    \[ Q_{(-)}  = Q_{(-)}^f : \fmag T \to (G, (-,-)) \]
for the map of magmata extending the inclusion of $T$: that is, $Q_t = t$ for any generator, and $Q_{tt'} = (Q_t,Q_{t'})$ in general. Given a Hall set $H$ for $T$, we call elements of the form $Q_h$ with $h \in H$ the \define{Hall words} with respect to $H$ (and $f$).
\end{constr}

\begin{proof}[Proof. (\cref{lem: filtered Witt})]
We prove surjectivity of $\theta$ for arbitrary $G$. Note it suffices to prove the claim for finitely generated $G$. Fixing a presentation $\grp T \twoheadrightarrow G$ with $T$ finite, we prove for any $d \geq 1$ the following claim:
\begin{itemize}
    \item[$(\ast)_d$] Any $g \in G$ may be written in the form $g_1 \cdots g_d g'$, where $g_i = Q_{h_{j_1}}^{\epsilon_1} \cdots Q_{h_{j_s}}^{\epsilon_s}$ is a product of Hall words of degree $i$ and $g' \in \gamma_{d+1} G$.
\end{itemize}
Note that this implies levelwise surjectivity of $\theta$: indeed, given $a \in \gr \gamma_\Z G$ with graded components $a_i$ (and each $i \leq d$), we may lift $a$ to $g \in \gamma_\Z G$. Rewriting $g$ as in $(\ast)_d$ we deduce that $a_i = \theta(\epsilon_1 P_{h_{j_1}} + \cdots + \epsilon_s P_{h_{j_s}})$: indeed, the induced map
    \[ \overline Q_{(-)} : \fmag T \to \gr \gamma_\Z G \]
factors over $\lie G^\ab$ (since $(-,-)$ descends to $[-,-]$), with $\overline{Q}_h = \theta(P_h)$ for any $h \in H$.

To prove $(\ast)_d$, we will rewrite $g$ so as to `collect' all Hall words of weight at most $d$ on the left; we do this by following the \define{Hall collection process}, which we shall presently describe. First recall that the Hall words $h$ of weight at most $d$ are ordered by the order $<$ on $H$, and that this order is by definition compatible with weight in $G$; thus if we complete the collection process then $g$ will be in the claimed form. This also means we can extend $<$ to a partial order on $G$ by requiring $x < y$ if $y$ is in higher filtration in $\gamma_\Z G$.

We now describe the collection process underlying $(\ast)_d$, which proceeds by induction on $i$. Working in order of $h$ we collect all instances of $y = Q_h$ according to the following rules, starting with the leftmost instance of $y$ in $g'$; the induction is well-based since any element of weight one is a letter, hence a Hall word. Now if $x > y$, we recall the identities
\begin{enumerate}
    \item $xy = yx(x,y)$,
    \item $x^{-1}y = y(x,y)^{-1} x^{-1}$,
    \item $xy^{-1} = y^{-1} x(x,y_2) \cdots (x, y_{2r})((x,y_{2r}),y^{-1}) (x, y_{2k-1})^{-1} \cdots (x,y)^{-1}$,
    \item $x^{-1}y^{-1} = y^{-1} (x,y_2) \cdots (x, y_{2r})((x,y_{2r}),y^{-1})(x,y_{2k-1})^{-1} \cdots (x,y)^{-1} x^{-1}$,
\end{enumerate}
from \cref{lem: decomposition of commutators}, taking $r$ such that $d(x) + (2r+1)d(y) > d$. Using these, we may move every instance of $Q_h^{\pm 1}$ leftward past all $x > Q_h$; the cost of doing so is to introduce finitely many more words of weight $j > i$, which are Hall words whenever $j \leq d$ (indeed, the axioms for Hall sets ensure that every $(Q_{h'}, Q_h) = Q_{h'h}$ introduced is a Hall word). We may therefore collect all Hall words of weight exactly $i$ on the left in finite time and, inducting on $i$, obtain the form claimed in $(\ast)_d$.
\end{proof}

In the proof, we made choices in obtaining the particular form in $(\ast)_d$. A posteriori, these choices do not matter:

\begin{cor}[Filtered Hall basis theorem] \label{lem: filtered Hall basis theorem}
Suppose that $T \in \Gr \Set_*$. For each $g \in \grp T = G$, there is a tuple of integers $(n_g(h))_{h \in H}$ such that for any $w \geq 1$,
    \[ g \equiv \prod_{h \in H_{\leq d}} Q_h^{n_g(h)} \mod \gamma_\Z G(d+1). \label{eqn: Hall collection formula} \numberthis \]
Here $H_{\leq d}$ denotes the subset $\{h : d(h) \leq d\} \subset H$ and the product is ordered by $>$ on $H$. For any $d \geq 1$, the exponents in such an expression for $g$ are unique. In particular, the assignment $g \mapsto n_g$ determines an isomorphism of filtered \emph{sets}
    \[ \hall[\Z]: (\gamma_\Z \grp T)^\wedge \cong \Z^H. \]
\end{cor}

\begin{remark}
With more care one could make the isomorphism $\hall[\Z]$ functorial in injective maps of $T$, by choosing a functorial Hall set.
\end{remark}

\begin{proof}
Fix $g$ and $w$. The existence of the expression \cref{eqn: Hall collection formula} follows from the (unfiltered) Hall collection process as described in the proof of \cref{lem: filtered Witt}. To prove uniqueness, we fix $i \geq 1$; it suffices to prove for some $d \geq i$ that the exponents $\epsilon_k = n_g(h_{j_k})$ in the form obtained in $(\ast)_w$ are uniquely determined. But
	\[ \rho(\overline g)_i = \rho(\overline{g_i}) = \epsilon_1 P_{h_{k_1}} + \cdots + \epsilon_s P_{h_{j_s}}, \]
so that uniqueness follows from the linear indepence of Hall polynomials.
The final claim follows from \cref{eqn: Hall collection formula} by passing to the limit in $d$.
\end{proof}

\begin{remark}
When $T$ is ungraded, the image of $\gamma_\Z \grp T \subset \Z^H$ may be characterised instrinsically as consisting of the \emph{subword} functions \cite[\S 6]{reutenauerFreeLieAlgebras1993}. We have not considered the corresponding problem for graded $T$.
\end{remark}

\subsection{Restriction and Magnus-Zassenhaus theorem} \label{sec: Magnus-Zassenhaus}
We now make the necessary modifications to obtain a deformation to positive characteristic: to this end, we consider \emph{$p$-filtered} algebras, \emph{restricted} N-series and \emph{restricted} Lie algebras, and the interactions between them.

\begin{notation}
If $\Pi$ is a group, we write $\Pi^p \subset \Pi$ for the subgroup generated by $p$th powers.
\end{notation}

\subsubsection{Filtered \texorpdfstring{$\F_p$}{Fp}-algebras and restricted N-series}
Suppose that $A$ is a filtered algebra in the sense of \cref{sec: filtered algebras}, and that moreover $p = 0 \in A$. If $x - 1 \in I(n)$, then
    \[ x^p-1 = (x-1)^p \in I(n)^p \subset I(np). \label{eqn: filtered Fp algebras are restricted} \numberthis \]
This motivates the following definition, which also appears on \cite[p.~130]{lazardGroupesNilpotentsAnneaux1954}:

\begin{defn}
\begin{enumerate}
    \item A strictly filtered group $G$ is \define{$p$-filtered} if $G(n)^p \subset G(np)$ for every $i \geq 1$. Write $\Fil_{\geq 1}^p \Grp \subset \Fil_{\geq 1}^s \Grp$ for the full subcategory spanned by $p$-filtered groups.
    
    \item A \define{restricted N-series} is an N-series that is $p$-filtered, and we write
        \[ \NSer_{\F_p} \coloneqq \NSer_\Z \cap \Fil_{\geq 1}^p \Grp \subset \Fil_{\geq 1} \Grp \]
    for the full subcategory spanned by restricted N-series.
\end{enumerate}
\end{defn}

\begin{ex}
If $A$ is a filtered $\F_p$-algebra, then $A^\times \in \NSer_{\F_p}$. Indeed, this is the content of \cref{eqn: filtered Fp algebras are restricted}.
\end{ex}

\begin{prop}
The inclusion $\Fil_{\geq 1}^p \Grp \hookrightarrow \Fil_{\geq 1}^s \Grp$ admits a reflection $\fil^p \colon \Fil_{\geq 1}^s \Grp \to \Fil_{\geq 1}^p \Grp$. The inclusion $\NSer_{\F_p} \hookrightarrow \NSer_\Z$ admits a reflection, also denoted $\fil^p$.
\end{prop}

\begin{proof}
This follows again from the reflection theorem. In the second case, we use that $\NSer_\Z$ is presentable, with limits and filtered colimits computed in $\Fil_{\geq 1} \Grp$.
\end{proof}

\begin{defn}
Write $\gamma_{\F_p}$ for the reflection
    \( \Fil_{\geq 1} \Grp \to \NSer_{\F_p}. \)
\end{defn}

\begin{cor}
Suppose that $K$ is a ring of characteristic $p$. For any $G \in \Fil^s_{\geq 1} \Grp$, the map $\rho : G \to \gr K[G]$ satisfies the following:
\begin{enumerate}
    \item it is a map of groups $\gr G \to \mathbf G_a(\gr K[G])$,
    \item it is a map of magmata $(G, (-,-)) \to (\gr K[G], [-,-])$,
    \item it intertwines the $p$th power maps on $G$ and $\mathbf G_m(\gr K[G])$.
\end{enumerate}
\end{cor}

\subsubsection{Graded $\F_p$-algebras and restricted Lie algebras}
We have seen that the units in a filtered $\F_p$-algebra form a \emph{restricted} N-series. We now see how this is reflected in further structure of the underlying Lie algebra of $\gr A$. The following is classical \cite{jacobsonRestrictedLieAlgebras1941}:

\begin{lem} \label{lem: Jacobson identity}
If $B$ is a graded $\F_p$-algebra and $b \in B$ then
    \[ \ad(x^p) = \ad(x)^{\circ p}. \]
\end{lem}

\begin{proof}
Suppose given $y \in B$. Since $\ad(x)^n(y) = [\ad(x)^{n-1}(y), x]$, we may inductively deduce in any $B$ (not necessarily of characteristic $p$) that
    \[ [\ad(x)^n, y] = \sum_{i=0}^n (-1)^i \binom{n}{i} x^iy x^{n-i}. \]
Hence $p$ divides $\ad(x)^{\circ p}(y) - \ad(x^p)(y)$.
\end{proof}

%
%

\begin{remark} \label{rem: Jacobson identity comes from LCS}
Let $B$ be as above. If $K$ is a graded ring of characteristic $p$ and $B$ a $K$-algebra, the operation $x \mapsto x^p$ on $B$ satisfies
\begin{itemize}
    \item $\ad(x^p) = \ad(x)^{\circ p}$,
    \item $(a x)^p = \varphi(a)x^p$ for $a \in K$.
\end{itemize}
On the other hand, this operation is not additive since $B$ is not commutative; taking $B = K\langle x,y\rangle$, we write $\Lambda_p(x,y) \coloneqq (x+y)^p - x^p - y^p$. It follows from the Magnus-Witt theorem that $\Lambda_p(x,y)$ is a linear combination of Hall polynomials in $x$ and $y$: indeed, it is enough to show that $\Lambda_p(x,y) \in \F_p \langle x,y \rangle$ is in the image of $\lie \{x,y\}_+$. Writing $\Pi \coloneqq \grp \{x,y\}_+$ and using the notation of \cref{fig: diagram for proving Witt theorem}, this is true since $\theta'(\Lambda_p(x,y)) \in \gr \F_p [\Pi]$ is in the image of $\pi'$:
    \[ \theta'(\Lambda_p(x,y)) = \theta'(xy)^p - \theta'(x)^p \theta'(y)^p = \pi'((xy)^p (x^py^p)^{-1}) \]
since $\theta'$ is a map of algebras and $\pi'$ a map of graded groups commuting with $p$th powers.


In particular, we may evaluate the function $\Lambda_p(x,y)$ in any Lie algebra over $K$. A classical computation gives an explicit formula for $\Lambda_p(x,y)$ \cite{jacobsonRestrictedLieAlgebras1941}, but for the moment we do not need this.
\end{remark}

\begin{defn}
Fix a field $K$ of characteristic $p$. A \define{graded restricted Lie algebra} over $K$ is a pair $(\mathfrak g, \xi)$, where $\mathfrak g$ is a graded $K$-Lie algebra and $\xi \colon \mathfrak g \to \Frob^* \mathfrak g[/p]$ a unary operation called the \define{restriction} or \define{$p$-mapping}, satisfying:
\begin{itemize}
    \item[(RL1)] $\ad(\xi x) = \ad(x)^{\circ p}$,
    \item[(RL2)] $\xi(a x) = \varphi(a) \xi(x)$,
    \item[(RL3)] $\xi(x + y) = \xi(x) + \xi(y) + \Lambda_p(x,y)$.
\end{itemize}
We write $\rLie_K$ for the category of graded restricted Lie algebras over $K$. We also write $\restr \colon \Lie_K \to \rLie_K$ for the left adjoint to the forgetful functor, and $\rlie \coloneqq \restr \circ \lie$.
\end{defn}

\begin{ex}
Suppose that $\mathfrak g$ is a restricted Lie algebra. We say that $\mathfrak g$ is \define{abelian} if its bracket is zero. In this case, $\xi$ is additive and Frobenius-semilinear. In fact, the forgetful functor
    \[ \Ab(\rLie_K) \to \Mod_{K \langle \xi \rangle}(\Fil_{\geq 1} \Ab, \Daym), \]
is an equivalence between the category of abelian restricted Lie algebras over $K$ and the category of modules over the twisted polynomial ring $K \langle \xi \rangle \in \FAlg$ with
    \[ d(\xi) = 1 \qandq \xi a = \varphi(a) \xi. \]
Here $\Daym$ denotes the \emph{multiplicative} action defined as in \cref{sec: action}, so that $d(\xi(x)) = p \cdot d(x)$. 
\end{ex}

Essentially by definition, we have:

\begin{ex} \label{ex: Fp algebras give restricted Lie algebras}
If $A$ is an associative graded $\F_p$-algebra, then $A$ may be viewed as a restricted Lie algebra under the usual bracket $[x,y] = xy - yx$ and the $p$-mapping $\xi(x) = x^p$. The forgetful functor $\Alg_K^{\Daya} \to \rLie_K$ admits a left adjoint $\mathfrak U_p$, called the \define{restricted enveloping algebra}.
\end{ex}

\begin{ex}[\cite{lazardGroupesNilpotentsAnneaux1954}, Corollaire~6.8]
In any restricted N-series, then the $p$-operation
    \[ \xi : \overline x \mapsto \overline{x^p} \]
on the associated graded is well-defined, and makes it into a restricted Lie algebra over $\F_p$. This may be proven by first studying the free case. Indeed, suppose that $G = \grp T$ is a free filtered group, and consider the map $\rho : \gr \gamma_{\F_p} G \to \gr \F_p[G]$; note that it satisfies
    \[ \rho(x^p) = \overline{x^p-1} = \overline{x-1}^p = \xi(\rho(x)). \]
We will deduce from the Magnus-Witt theorem that in this case $\rho$ is injective: to see this, suppose that $a = \overline g \in \gr_i \gamma_{\F_p} G$ and write $g = Q_{h_1}^{n_1} \cdots Q_{h_s}^{n_s} g'$ as an ordered product of Hall words, with $d(g') > i$. Using the Hall collection process, we may ensure that each $n_i$ is of the form $r_i p^{m_i}$ with $0 < r_i < p$ (that is, we may move all higher $p$-adic digits to the right at the expense of adding commutators living in RLCS filtration $> d$). Thus
    \[ \pi'(a) = r_1 \xi^{m_1}(P_{h_1}) + \cdots + r_s \xi^{m_s}(P_{h_s}) \]
is nonzero, by linear independence of products of Hall polynomials. Since $\F_p[G]$ is a restricted Lie algebra, we deduce that $(\gr \gamma_{\F_p} G, \xi)$ indeed satisfies the axioms (RL1-3). It follows that the same is true in \emph{any} restricted N-series $G$.
\end{ex}

\begin{defn}
Suppose that $T \in \Gr_{\geq 1}^s \Set_*$. By the \define{restricted Hall set} $H_\xi$ associated to a Hall set for $T$, we will mean the graded set of symbols $\xi^{i}(h)$ for $h \in H$ and $i \geq 0$; we set $d(\xi^i(h)) = p^i \cdot d(h)$. We extend the ordering on $H$ to an ordering on $\coprod_i \xi^{i}(H)$ by requiring that $<$ respects degree, and otherwise that $\xi^{i}(H) < \xi^{j}(H)$ whenever $i<j$. 

When $H$ is a weighted Hall set for $T$, we have defined the Hall polynomial $P_h \in \widetilde K \langle T \rangle$ for any $h \in H$. Given $\xi^i(h) \in H_\xi$, we define the \define{restricted Hall polynomial}
    \[ P_{\xi^i(h)} \coloneqq (P_{h})^{p^i} \in \widetilde K \langle T \rangle. \]
\end{defn}

\begin{thm}[Restricted Poincar\'e-Birkhoff-Witt] \label{lem: restricted PBW}
Let $T \in \Gr_{\geq 1}^s \Set_*$ with weighted Hall set $H$, and write $V = K \{T\}$. The restricted Hall polynomials $P_{\xi^i(h)}$ for $h \in H$ and $i \geq 0$ form a homogeneous $K$-basis for the free Lie algebra $\rlie V$. In particular, the canonical map $\pi \colon \lie V \to \tens V$ is injective for any weighted free abelian group $V$.
\end{thm}

\begin{proof}
We have seen already that the ordered products of (unrestricted) Hall polynomials give an integral basis for $\tens V$, so they also give a basis over the $\F_p$-algebra $K$. In particular, this shows that the restricted Hall polynomials are linearly independent. The subspace spanned by the $P_{\xi^i(h)}$ is clearly closed under the $p$-operation, and closed under the bracket by virtue of \cref{lem: Jacobson identity}. The inclusion $V \to \tens V$ thus factors over $\rlie V \to \langle P_{\xi^i(h)} \rangle$, which must be an isomorphism: it is clearly (levelwise) surjective, and injective since all linear relations between the $P_{\xi^i(h)}$ are already imposed in the source.
\end{proof}

\subsubsection{Filtered Magnus-Zassenhaus}

Finally, we prove the restricted version of \cref{lem: filtered Witt}. With the unrestricted version in hand, this is straightforward.

\begin{constr}
Analogous to \cref{fig: diagram for proving Witt theorem}, we construct the following diagram:
\[\begin{tikzcd}
	{\rlie \gr G^\ab \otimes \F_p} & {\tens \gr G^\ab \otimes \F_p} \\
	{\gr \gamma_{\F_p} G} & {\gr \F_p[G]}
	\arrow["{\pi_p}", from=1-1, to=1-2]
	\arrow["{\theta_p}"', from=1-1, to=2-1]
	\arrow["{\theta'_p}", from=1-2, to=2-2]
	\arrow["{\pi_p'}"', from=2-1, to=2-2]
\end{tikzcd} \numberthis \label{fig: diagram for proving Zassenhaus theorem} \]
As before, both $\theta_p'$ and $\pi_p'$ extend the map $\rho : G \to \gr \F_p[G]$.
\end{constr}

\begin{thm}[Filtered Magnus-Zassenhaus theorem] \label{lem: Magnus-Zassenhaus}
For any free filtered group $G$, the canonical map
    \[ \theta_p : \rlie \gr G^\ab \otimes \F_p \to \gr \gamma_{\F_p} G \]
is an isomorphism.
\end{thm}

\begin{proof}
This follows from the Magnus-Witt theorem: indeed, considering the diagram \cref{fig: diagram for proving Zassenhaus theorem}, we have that $\theta'_p$ is injective, being obtained by basechange from the injective map of $p$-torsionfree modules $\tens \gr G^\ab \to \Z[G]$. This proves injectivity of $\theta_p$.

We conclude by showing that $\theta_p$ is surjective. This follows closely the proof of \cref{lem: filtered Witt}, so we are somewhat terse. Fix $a \in \gr_d \gamma_{\F_p} G$, and lift to $g \in \gamma_{\F_p} G(d)$. By \cref{lem: filtered Hall basis theorem}, we may in fact write
    \[ g = Q_{h_1}^{n_1} \cdots Q_{h_k}^{n_k} g', \]
where $h_i \in H_{\leq d}$ and $g' \in \gamma_\Z G(d+1) \subset \gamma_{\F_p}G(d+1)$. Writing each $n_i = \sum_j m_{i,j} p^j$ in $p$-adic form, we use the Hall collection process to reorder the words 
    \( Q_{h_i}^{m_{i,j}p^j} \)
in accordance with the ordering on $H_{\xi}$. The cost of moving $Q_{h_i}^{p^j}$ leftwards is to introduce finitely many more words of weight $v > p^j d(h_i)$, which are Hall words when $v \leq d$. Thus we obtain in finite time the form
    \[ g = Q_{h_{i_1}'}^{m_1 p^{j_1}} \cdots Q_{h_{i_s}'}^{m_s p^{j_s}} g'' g' \]
with each $m_{r} <p$, ordered according to the ordering on $H_{\xi}$ and with $g',g'' \in \gamma_{\F_p} G(d+1)$. In particular, we must have each $p^{j_r} d(h'_{i_r}) = d$ (since $g \in \gamma_{d} G$). Since $\theta_p$ is a map of restricted Lie algebras, we see that $\overline{Q_h} = \theta_p(P_h)$ for each $h \in H$, and
    \[ \overline{Q_h^{mp^j}} = m \xi^{j}\left(\overline{Q_h} \right) = m \xi^{j}(\theta_p(P_h)) = m \theta_p(\xi^j(P_h)) \]
is in the image of $\rlie \gr G^\ab \otimes \F_p$. Hence so is $a = \sum_r \overline{(h_{i_r}')^{m_r p^{j_r}}}$, as required.
\end{proof}

\subsection{Hilton-Milnor splittings}  \label{sec: HM}
A key property common to the category of groups and Lie algebras is the \emph{Hilton-Milnor splitting}, which describes the coproduct of free objects. These take the respective forms of bijections
    \[ \grp(S \vee T) \cong \grp(S) \times \grp(T \wedge \grp(S)) \label{eqn: HM map for groups} \numberthis \]
for pointed sets $S,T$ and
    \[ \free_{\catname{Lie}}(V \oplus W) \cong \free_{\catname{Lie}}(V) \otimes \free_{\catname{Lie}}(W \otimes \free_{\Alg}(V)) \label{eqn: HM map for lie} \numberthis \]
for free abelian groups $V,W$. The maps in the backward direction act respectively by
    \[ t \wedge x \mapsto (t,x) \qandq w \otimes (v_1 \otimes \cdots \otimes v_k) \mapsto \ad_{v_k}\circ \cdots \circ \ad_{v_1}(w). \label{eqn: basic HM maps} \numberthis \]
on the second factors. The more familiar form of these splittings (as infinite products indexed over Lyndon words) may be obtained by iterating the basic splittings.

We will conclude this section by proving a basic Hilton-Milnor splitting for the (restricted) lower central series of free groups. This will be used in \cref{sec: James Hopf invariants} to define the protosynthetic Hilton-Hopf invariants.

\begin{remark}
There is an asymmetry between the two splittings as stated: where \cref{eqn: HM map for lie} uses the tensor algebra, \cref{eqn: HM map for groups} uses the free group (and not the free monoid). This accounts also for the difference in the formulae \cref{eqn: basic HM maps}, in which the first map allows conjugation by arbitrary words and the second only by letters. For our purposes it seems to be preferable to lift \cref{eqn: HM map for lie}: its interaction with the lower central series is more transparent. On the generic fibre, this recovers a slight variant on \cref{eqn: HM map for groups}.
\end{remark}

\subsubsection{Lie algebraic splittings}
We begin by proving Hilton-Milnor splittings in $\Lie_\Z$ and $\rLie_{\F_p}$.

\begin{constr} \label{constr: ad map for HM splitting}
If $\mathfrak g \in \Lie_k$, the adjoint representation is the map
    \[ \ad : \env \mathfrak g \to \gl(\mathfrak g)\op \coloneqq \End(\forget \mathfrak g)\op \]
extending $\ad(x) \coloneqq [-,x]$ for $x \in \mathfrak g$, which is a map of Lie algebras by virtue of the Jacobi formula. When $\mathfrak g = \lie V$ is free, the source is a tensor algebra and the map may be constructed by extending the map of graded abelian groups
    \[ \ad : V \to \gl(\lie V)\op, \]
to a map of graded algebras
    \[ \ad : \tensnu V \to \gl(\lie V)\op \]
We emphasise the latter only in anticipation of \cref{constr: conj map for HM splitting}. Explicitly,
    \[ \ad(x_1 \otimes \cdots \otimes x_n)(y) = [[\dots [y,x_1],\dots], x_n] = (\ad(x_n) \circ \cdots \circ \ad(x_1))(y). \] 
Passing to adjoints, we obtain a map of graded abelian groups
    \[ \ad \colon \lie(V) \Daya \tensnu(V) \to \lie(V), \]
where we have ignored opposites on the underlying abelian groups.
\end{constr}

\begin{defn}
Fix $V,W \in \Gr_{\geq 1} \Ab$, and write $U = V \oplus W$. Restricting along the unit $U \to \lie(U)$, the map constructed in \cref{constr: ad map for HM splitting} induces a map of graded Lie algebras
    \[ (\id, \ad) : \lie(U \oplus (U \Daya \tensnu U)) \to \lie U. \]
Restricting further along the restriction to $V$ and $W$, we obtain the \define{basic Hilton-Milnor map}
    \[ \hilt = \hilt_{V,W} : \lie(W \oplus (W \Daya \tensnu V)) \to \lie(V \oplus W). \]
It relevance is the following result:
\end{defn}

\begin{prop}[Basic Hilton-Milnor for Lie algebras] \label{lem: HM in Lie}
Suppose that $V, W \in \Gr_{\geq 1} \Ab$ are free. Then
    \[ 0 \to \lie(W \oplus (W \Daya \tensnu V)) \xrightarrow{\hilt} \lie(V \oplus W) \xrightleftarrows{p_V}{i_V} \lie V \to 0 \label{eqn: HM sequence for graded lie} \numberthis \]
is a split exact sequence of graded Lie algebras. In particular, this determines a natural isomorphism of graded abelian groups
    \[ (i_V, \hilt) : \lie(V) \oplus \lie(W \oplus (W \Daya \tensnu V)) \cong \lie(V \oplus W). \]
\end{prop}


The following will be used in the proof, and is a straightforward consequence of the graded PBW theorem:

\begin{lem}[\cite{neisendorferAlgebraicMethodsUnstable2010}, Proposition~8.3.5] \label{lem: exact sequence in Lie gives splitting of enveloping algebras}
Suppose that
    \[ 0 \to \mathfrak g' \to \mathfrak g \leftrightarrows \mathfrak g'' \to 0 \]
is a split short exact sequence of $k$-Lie algebras, all of which are free as $k$-modules. Then there is an isomorphism of left $\env \mathfrak g'$-modules
    \[ \env \mathfrak g' \otimes \env \mathfrak g'' \cong \env \mathfrak g. \]
\end{lem}

\begin{remark}
Neisendorfer's definition of graded Lie algebra differs slightly from our, incorporating the Koszul sign rule. The two may be reconciled by doubling the degrees of any graded Lie algebra (in our sense).
\end{remark}

\begin{proof}[Proof. (\cref{lem: HM in Lie})]
Choose (pointed) bases $S$ and $T$ for $V$ and $W$, and fix a Hall set $H \subset \fmag(S \vee T)$ for $S \vee T$. We begin with exactness in the middle of \cref{eqn: HM sequence for graded lie}; note that the composite is certainly zero, so we must only show that $\hilt$ surjects the kernel of $p_V$. Consider the subset $H' \subset H \cap \fmag(S)$ spanned by monomials having all letters in $S$; it is clear from the Hall basis axioms \Cref{item: Hall atioms 1,item: Hall atioms 2,item: Hall atioms 3,item: Hall atioms 4} that $H'$ is a Hall set for $S$, and so $p_V$ restricts to an isomorphism $\Z\{H'\} \cong \lie V$. In particular, $\ker p_V$ is a free graded abelian group, with basis given by those Hall words $P_h$ with $h$ containing at least one letter $t \in T$.

To see that $P_h$ is in the image of $\hilt$, we induct on $\ell(h)$. When $\ell(h) = 1$, $h$ is a letter (necessarily in $T$), so we assume that $\ell(h) > 1$ and write $h = h_1 h_2$. 
It is clear that $\hilt$ hits $h$ if both $h_1$ and $h_2$ contain a letter from $T$, so we assume that only one of the factors (say $h_1$) does. Then $P_{h_1} \in \im(\hilt)$ by induction, so we may write it as a sum of terms
    \[ x = [[\dots[x_1, x_2],\dots], x_n] \]
with each $x_i = [[\dots[t, s_1],\dots], s_k] \in \hilt(W \oplus (W \Daya \tensnu V))$. By linearity we reduce to a single term $x$, and must show that $[x,h_2] \in \im(\hilt)$. By Jacobi and induction on $n$ this reduces to showing that $[x_i, h_2] \in \im(\hilt)$ for any fixed $i$, and by further induction on the length of $h_2$ to showing that $[x_i,s] \in \im(\hilt)$ for any $s \in S$. This is clear from the way we have defined $\hilt$. The argument when $h_2$ contains a letter $t \in T$ is similar.

To conclude, we must prove injectivity of $\hilt$, which we will do by comparing Poincar\'e series. Indeed, it follows from \cref{lem: exact sequence in Lie gives splitting of enveloping algebras} (and the identity $\chi(\tens V) = (1 - \chi(X))^{-1}$) that
\begin{align*}
    \chi(\tens(W \oplus (W \Daya \tensnu V))) &= \left(1-\chi(W \Daya \tens V)\right)^{-1} \\
    &= \left(1 - \frac{\chi(W)}{1- \chi(V)}\right)^{-1} \\
    &= \frac{1 - \chi(V)}{1- \chi(V) - \chi(W)} \\
    &= \frac{\chi(\tens(V \oplus W))}{\chi(\tens V)}
    = \chi(\env K)
\end{align*}
Since we have already proven that $\hilt \colon \lie (W \oplus (W \Daya \tensnu V)) \to K$ is surjective, we deduce that it induces an isomorphism on enveloping algebras. Invoking again PBW, we learn that $\hilt$ is also injective. 
\end{proof}

Similarly, there is a restricted version:

\begin{prop} [Basic Hilton-Milnor for restricted Lie algebras] \label{lem: HM in rLie}
Suppose that $V, W \in \Gr_{\geq 1} \Vect_{\F_p}$. Then
    \[ 0 \to \rlie(W \oplus (W \Daya \tensnu V)) \xrightarrow{\hilt} \rlie(V \oplus W) \xrightleftarrows{p_V}{i_V} \rlie V \to 0 \label{eqn: HM sequence for restricted lie} \numberthis \]
is a split exact sequence of graded restricted Lie algebras. In particular, this determines a natural isomorphism of graded vector spaces
    \[ (i_V, \hilt) : \rlie(V) \oplus \rlie(W \oplus (W \Daya \tensnu V)) \cong \rlie(V \oplus W). \]
\end{prop}

\begin{proof}
By the previous proof, every Hall monomial $P_h$ such that $h$ contains a letter $t \in T$ is in the image of $\hilt$. Since $\hilt$ is a map of restricted Lie algebras, its image also contains also $P_{\xi^i(h)}$ for every such $h$, and these span $K = \ker p_V$. To prove that $\hilt$ restricts to an isomorphism with $K$, we use the same comparison of enveloping algebras, since the restricted enveloping algebra of $\rlie U$ is just the unrestricted enveloping algebra of $\lie U$.
\end{proof}

\begin{remark}
The basic Hilton-Milnor splitting may be iterated to obtain a splitting of the underlying abelian group of $\lie(V \oplus W)$ as a sum of components $\lie(h(V,W))$ indexed over the Hall set $H$ on two letters given by Lyndon words (where we use the monoidal structure to evaluate any Hall word on the letters $V$ and $W$). Unless $V$ and $W$ are both concentrated in a single degree, this is not a graded Hall basis; it would be satisfying to have a direct proof of such splitting from the splittings
    \[ \lie(k\{x,y\}) \cong \bigoplus_H k\{h(x,y)\} \cong \bigoplus_H \lie(k\{h(x,y)\})\] 
and
    \[ \rlie(k\{x,y\}) \cong \bigoplus_{H_{\xi}} k\{\xi^i(h)(x,y)\} \cong \bigoplus_H \rlie(k\{h(x,y)\}) \]
in the case that $\dim V = \dim W = 1$, which hold for any Hall set.
\end{remark}

\begin{remark}
A short exact sequence as in \cref{eqn: HM sequence for graded lie,eqn: HM sequence for restricted lie} allows us to write $\lie V$ as the quotient of $\lie(V \oplus W)$ by the relation generated by the inclusion of the left-hand term. In the case of $\lie(V) \times \lie(W)$, we may also exhibit it (slightly more efficiently) as a `cofibre':
\end{remark}

\begin{cor} \label{lem: commutator sequence in Lie}
Given any $V,W$, the squares
\[\begin{tikzcd}[column sep = tiny]
	{\lie(V \Daya W)} & {\lie(V \oplus W)} \\
	0 & {\lie(V)\times\lie(W)}
	\arrow["{[i_V, i_W]}", from=1-1, to=1-2]
	\arrow[from=1-1, to=2-1]
	\arrow["{(p_V,p_W)}", from=1-2, to=2-2]
	\arrow[from=2-1, to=2-2]
\end{tikzcd} \qandq
\begin{tikzcd}[column sep = tiny]
	{\rlie(V \Daya W)} & {\rlie(V \oplus W)} \\
	0 & {\rlie(V)\times\rlie(W)}
	\arrow["{[i_V, i_W]}", from=1-1, to=1-2]
	\arrow[from=1-1, to=2-1]
	\arrow["{(p_V,p_W)}", from=1-2, to=2-2]
	\arrow[from=2-1, to=2-2]
\end{tikzcd} \label{fig: commutator pushouts in Lie} \numberthis \]
are cocartesian.
\end{cor}

\begin{proof}
Given the basic Hilton-Milnor splitting, we deduce this uniformly in the restricted and unrestricted cases; let $\lie$ therefore denote either one of the free functors. Iterating the Hilton-Milnor splitting twice, we obtain a short exact sequence
    \[ 0 \to \lie((W \Daya \tensnu V) \oplus (W \Daya \tensnu V \Daya \tensnu W)) \to \lie(V \oplus W) \to \lie(V) \times \lie(W) \to 0. \]
In particular, the kernel of the map $\lie(V \oplus W) \to \lie(V) \times \lie(W)$ is freely generated by brackets of the form
    \[ [[[[w,v_1] \dots, v_k],w_1] \dots, w_\ell] \]
with $k \geq 1$ and $\ell \geq 0$. Any map $\lie(V \oplus W) \to \mathfrak g$ sending all brackets $[w,v] \mapsto 0$ also kills these, so factors uniquely over $\lie(V) \times \lie(W)$.
\end{proof}

\subsubsection{Splitting for N-series}
Using the Hilton-Milnor splitting for (restricted) Lie algebras, we prove a Hilton-Milnor splitting at the level of (restricted) N-series. At this point, we adopt convention that $\gamma$ denotes the (restricted) lower central series when $k = \Z$ ($k = \F_p$).

\begin{constr} \label{constr: conj map for HM splitting}
Suppose that $T \in \Fil^s_{\geq 1} \Set$. We consider the map of filtered sets
    \[ \ad : T \to \End(\forget (\nser T))\op \]
sending $x \mapsto (-,x)$. Proceeding as in \cref{constr: ad map for HM splitting}, we extend this to a map of filtered sets
    \[ \conj \colon \nser(T) \Daya \fmonnu(T) \to \nser(T). \]
More explicitly, $\conj(y, x_1 \cdots x_n) = ((\dots (y,x_1),\dots), x_n)$. Note that unlike the adjoint representation, the map $\ad(-)$ constructed here extends to a magma homomorphism only up to higher filtration: compare the formulae in \cref{sec: group conventions}.

Now fix $S,T \in \Fil^s_{\geq 1} \Set_*$, and write $U = S \vee T$. Restricting along $U \to \nser U$, we obtain a map of N-series
    \[ (\id, \conj) : \nser(U \vee (U \Daya \fmonnu U)) \to \nser U. \]
Restricting further to $S$ and $T$, we obtain the \define{basic Hilton-Milnor map}
    \[ \hilt = \hilt_{S,T} : \nser(T \vee (T \Daya \fmonnu S)) \to \nser(S \vee T). \]
\end{constr}

\begin{remark}
Recall that if $G$ is an N-series, then the Lie bracket on $\gr G$ is given by 
    \[ [\overline x, \overline y] = \overline{(x,y)}. \]
It follows that the maps defined in this and the previous sections are related by $\ad(\overline x) = \gr (\conj(x))$, and hence $\gr(\hilt_{S,T}) = \hilt_{V,W}$ when $V = \widetilde k\{T\}$ and $W = \widetilde k\{T\}$.
\end{remark}

\begin{thm}[Basic Hilton-Milnor for N-series] \label{lem: HM in NSer}
Let $S$ and $T$ be filtered pointed sets. There is a split short exact sequence of filtered groups
    \[ 0 \to \nser(T \vee (T \Daya \fmon S))^\wedge \xrightarrow{\hilt} \nser(S \vee T)^\wedge \xrightleftarrows{p_S}{i_S} \nser (S)^\wedge \to 0. \label{eqn: HM for N series} \numberthis \]
\end{thm}

\begin{proof}
We begin with the exact sequence \cref{eqn: HM for N series}. The composite $p_S \circ \hilt{}$ is zero, and exactness on the right is clear. We must therefore show that the canonical map
    \[ \nser(T \vee (T \Daya \fmon S))^\wedge \xrightarrow{\hilt} \ker p_S \label{eqn: HM for N series NTS} \numberthis \]
is an isomorphism. Both source and target are complete, so this may be checked on associated graded. Writing $V \coloneqq \widetilde k\{S\}$ and $W \coloneqq \widetilde k\{T\}$ (the quotients by the basepoint), we have a canonical isomorphism
    \[ W \oplus (W \Daya \tensnu V) \cong \widetilde k \{T \vee (T \Daya \fmonnu S) \}, \]
under which the domain of \cref{eqn: HM for N series NTS} identifies on associated graded as
    \[ \gr \nser(T \vee (T \Daya \fmon S))^\wedge \cong \lie(W \oplus (W \Daya \tensnu V)). \]
This isomorphism is compatible with the Hilton-Milnor map on each side, as is evident from the definition of $\hilt$ in terms of the maps $\conj$. The claim therefore follows from \cref{lem: HM in Lie} (respectively \cref{lem: HM in rLie}).
\end{proof}

\begin{remark}
If $S$ is concentrated in finitely many weights $\leq w$, then $\nser S$ is already complete: indeed, it is a subobject of $\nser S'$ where $S'$ has the same generators all in filtration $w$. The latter is complete, since free groups are residually nilpotent: for example, they embed in their Magnus rings, whose adic filtrations are separated. In this case, we may omit the completions in the middle and right terms of \cref{eqn: HM for N series}.
\end{remark}

\begin{constr}
Fix $S,T \in \Fil_{\geq 1} \Set_*$. We will define a map of filtered sets
    \[ (p_S, s_S) : \nser(S \vee T)^\wedge \to \nser(S)^\wedge \times \nser(T \vee (T \Daya \fmonnu S))^\wedge, \label{eqn: underlying HM for N series} \numberthis \]
which is an isomorphism on underlying sets; this will be used in \cref{sec: James Hopf invariants}. This map is not canonical, but may be chosen to be natural in the pair $(S,T)$.

To define the map
    \[ s_S : \nser(S \vee T)^\wedge \to \nser(T \vee (T \Daya \fmonnu S))^\wedge \]
we choose any natural (set-theoretic) retract $s_S$ to the inclusion $\ker p_S \hookrightarrow \nser(S \vee T)$. For concreteness, we write $e_S \coloneqq i_S p_S$ and set
    \[ s_S : x \mapsto e_S(x)^{-1} x, \]
which is natural in $(S,T)$. Composing with the inverse to $\hilt \colon \nser(T \vee (T \Daya \fmonnu S))^\wedge \to \ker p_V$ gives the desired map. That this induces an isomorphism on underlying sets follows from the decomposition
    \( s_S \cdot e_S = \id. \qedhere \)
\end{constr}


Upon forgetting the filtration, we immediately deduce:

\begin{cor}[Basic Hilton-Milnor for groups] \label{lem: HM in Grp}
Let $S$ and $T$ be sets. There is a split short exact sequence of groups
    \[ 0 \to \grp(T \vee (T \wedge \monnu S))^\wedge_\gamma \xrightarrow{\hilt} \grp(S \vee T) \xrightleftarrows{p_S}{i_S} \grp S \to 0. \label{eqn: HM splitting for groups} \numberthis \]
where $(-)^\wedge_\gamma$ denotes completion with respect to the lower central series. In particular, there is a natural isomorphism of sets
    \[ (p_S, s_S) : \grp(S \vee T)^\wedge \to \grp(S) \times \grp(T \vee (T \wedge \monnu S))^\wedge_\gamma. \]
\end{cor}

%% file: Sections/Synthetic_spaces.tex

In this section, we construct the category of synthetic spaces and prove its basic properties. Some of these are formal consequences of the definition, while many of the more specific structural properties follow from the group-theoretic results that we proved in \cref{sec: filtered bases}.

As before, we write $k$ interchangeably for either $\Z$ or $\F_p$. We begin by deforming $\mathcal S_*^\conn$ along the $E_1$-page of the (R)LCSS; by definition, a \define{Curtis} or \define{protosynthetic space} will be an object of the resulting category $\PSyn = \PSyn_k \mathcal S_*^\conn$. To construct $\PSyn$ we use the theory of N-series studied in depth in the previous sections. After proving some basic properties of $\PSyn$, we recall a construction due to Lawson that `turns the page' of a category suitably enriched in filtered spaces. Our category $\Syn = \Syn_k \mathcal S_*^\conn$ of \define{$k$-synthetic spaces} will be obtained by applying this construction to $\PSyn$.

\subsection{(Almost) animated N-series} \label{sec: Basic properties}

We begin by defining the category of protosynthetic spaces. In this section, we adopt the notation of the previous sections, and in particular we use the symbols $\gamma_k$, $\NSer_k$ and $\Lie_k$ interchangeably for either the unrestricted versions defined over $\Z$, or the restricted versions over $\F_p$. We will often omit the decoration $k$ when this is unlikely to cause confusion.

\begin{defn}
Write $\NSer_k^\ff \subset \NSer_k$ for the the essential image of $(\Fil_{\geq 1} \Grp)^\cp$ under $\gamma_k$. The category of \define{$k$-protosynthetic spaces} is defined to be
    \[ \PSyn_k = \PSyn_k \mathcal S_*^{\conn} \coloneqq \mathcal P_\Sigma (\NSer_k^\ff ). \]
We also use the names \define{Curtis spaces} when $k = \Z$ and \define{Rector spaces} when $k = \F_p$.
\end{defn}

\begin{remark}
Since $\gamma$ is a left adjoint, the subcategory $\NSer_k^\ff \subset \NSer_k$ is closed under binary coproducts. Its objects are \emph{not} projective. In particular, the canonical functor
	\[ \mathcal P_\Sigma(\NSer^\ff; \Set) \to \NSer \]
is not an equivalence; as such, this construction gives something new even in the $1$-categorical setting, which should be viewed as a decompletion of the $1$-category $\NSer$. Alternatively, protosynthetic spaces are modules over the derived monad $\Lder \gamma$ on $\Fil_{\geq 1} \mathcal S_*^\conn$: indeed, this follows from the results of \cref{sec: algebraic categories}.
\end{remark}

\begin{remark}
More generally, one might consider the category $\PSyn_k \mathcal X_*^\conn \coloneqq \mathcal P_\Sigma(\NSer_k^\ff; \mathcal X)$ for any regular category $\mathcal X$: for example, it would be interesting to study this when $\mathcal X$ is motivic spaces. In the interest of legibility, we leave this extension to the interested reader. It would also be interesting to construct a variant that deforms the category $\mathcal S_*$ or $\mathcal S$, for example, by looking at lower central series in unpointed Malcev varieties; while the analogous definitions do exist, we do not know of a Magnus-Witt theorem in this setting, which is the first obstacle to obtaining a useful theory. The connection to Goodwillie calculus offers one way forward, and this is explored in upcoming work with Blans.
\end{remark}

With the definition in place, the rest of the subsection is devoted to proving some basic structural properties of $\PSyn$. 

\subsubsection{Consequences of Magnus-Witt}
In \cref{sec: filtered bases}, we showed that $\NSer$ may be thought of as a one-parameter deformation between $\Grp$ and $\Lie_k$. Passing to derived functors, this will similarly exhibit $\PSyn$ as a one-parameter deformation. Before spelling this out, we make more explicit the `special fibre', whose objects are often called simplicial (restricted) Lie algebras.

\begin{defn}
We define a monad $\slie$ on $\Gr_{\geq 1} \Mod_k^\conn$ by transporting $\Lder(\lie)$ along the monoidal equivalence
    \[ \Sigma \circ (-) \circ \Sigma^{-1} : \End(\Gr_{\geq 1} \Mod_{k}^\conn) \simeq \End(\Gr_{\geq 1} \Mod_{k}^\cnv), \]
as for example in \cite{brantnerPDOperadsExplicit2025}. A \define{shifted Lie algebra} is an object of
    \[ \sLie = \sLie_k \coloneqq \Mod_{\slie}(\Gr_{\geq 1} \Mod_k^\conn). \]
\end{defn}

\begin{remark}
The category $\sLie_k$ is equivalent to $\Ani(\Lie_k)$. However, we prefer to incorporate the shift, which is useful in keeping track of degrees. For example, this ensures that the Lie bracket on the homotopy of $\mathfrak g \in \sLie$ takes the form
	\[ \pi_s \mathfrak g \otimes \pi_t \mathfrak g \to \pi_{s+t-1} \mathfrak g, \]
similar to the Whitehead bracket. We further explicate the structure on $\sLie$ in \cref{sec: special fibre}.
\end{remark}

\Cref{lem: filtered Witt,lem: Magnus-Zassenhaus} then have the following manifestation:

\begin{thm} \label{lem:RLC factors through Syn}
Protosynthetic spaces fit in the following diagram of algebraic left adjoints, in which the square from top left to bottom right (and the triangle) commutes:
\[\begin{tikzcd}
	& {\Fil_{\geq 1} \mathcal S_*^\conn} \\
	{\mathcal S_*^\conn} & {\PSyn_k} \\
	{\Mod_{k}^\conn} & \sLie
	\arrow["{\gamma_!}", from=1-2, to=2-2]
	\arrow["{\ev_1^L}", from=2-1, to=1-2]
	\arrow["{\gamma_!}", shift left, from=2-1, to=2-2]
	\arrow["{\widetilde C_*(-; k)}"', from=2-1, to=3-1]
	\arrow["{(\ev_1)_!}", shift left, from=2-2, to=2-1]
	\arrow["{\gr_!}", from=2-2, to=3-2]
	\arrow["\slie"', from=3-1, to=3-2]
\end{tikzcd} \numberthis \label{fig: deformation square for Syn1} \]
Moreover, this exhibits $\PSyn$ as a deformation of $\mathcal S_*^\conn$ with special fibre $\sLie$, in the following sense:
\begin{enumerate}
	\item the functor $\gamma_! \colon \mathcal S_*^\conn \to \PSyn$ is fully faithful, and ${\ev_1}_! \gamma_! \simeq \id$,
	\item the functor $\gamma_! \colon \Fil_{\geq 1} \mathcal S_*^\conn \to \PSyn$ is a monadic left adjoint,
	\item the functors
		\( (\ev_1)_! \colon \PSyn \to \mathcal S_*^\conn\) and \(\gr_! \colon \PSyn \to \sLie \) 
	are monadic left adjoints.
\end{enumerate}
\end{thm}

\begin{proof}
The diagram is the result of applying $\mathcal P_\Sigma(-)$ to the diagram
\[\begin{tikzcd}
	& {\Fil_{\geq 1} \Grp^\cp} \\
	{\Grp^\cp} & {\NSer^\ff} \\
	{\Mod_k^\cp} & {(\Lie_k)^\cp}
	\arrow["\gamma", two heads, from=1-2, to=2-2]
	\arrow["{\ev_1^L}", from=2-1, to=1-2]
	\arrow["\gamma", shift left, from=2-1, to=2-2]
	\arrow["{K \otimes (-)^\ab}"', from=2-1, to=3-1]
	\arrow["{\ev_1}", shift left, two heads, from=2-2, to=2-1]
	\arrow["\gr", two heads, from=2-2, to=3-2]
	\arrow["\lie"', from=3-1, to=3-2]
\end{tikzcd} \label{fig: fundamental diagram of theories} \numberthis \]
in which all arrows are homomorphisms (preserve binary coproducts), and two-headed arrows are essentially surjective. Its existence follows in turn from the Magnus-Witt (or Magnus-Zassenhaus) theorem, \cref{lem: filtered Witt,lem: Magnus-Zassenhaus}: the only part to prove is that $\gr$ is a homomorphism, which, as in \cref{lem:grIsAHomomorphism}, is true since
	\[ \gr(G \sqcup G') = \lie \gr(G \sqcup G')^\ab = \lie(\gr G^\ab) \sqcup \lie(\gr {G'}^\ab) = \gr G \sqcup \gr G' \]
for free N-series $G,G'$. The claims on monadicity now follow from the results of \cref{sec: algebraic categories}.
\end{proof}

In the rest of the section we strengthen the analogy between $\PSyn$ and the category of synthetic spectra.

\begin{defn}
We alleviate the notation by making the following (mildly abusive) simplifications:
\begin{enumerate}
	\item We denote $\gamma_!$ by $\gamma$,
    
	\item We denote by $X \mapsto \tau^{-1} X$ both the functor $(\ev_1)_!$ and the monad $\ev_1^* {\ev_1}_!$,
    
	\item We denote by $X \mapsto X/\tau$ both the functor $\gr_!$ and the monad $\gr^* \gr_!$ on $\PSyn$. We also write $X \{ \tau \} \coloneqq \Omega X/\tau$.
\end{enumerate}
In particular, commutativity of the diagram \cref{fig: deformation square for Syn1} may be phrased in this language as the formula
	\[ \gamma(X)/\tau = \slie(\widetilde C(X; k)) \]
for any $X \in \mathcal S_*^\conn$.
\end{defn}

\begin{remark}
More generally, if $G \in \NSer$ then $G(i) \subset G(j)$ is normal whenever $i > j$. It would be useful to define a monad $(-)/\tau^r$ using the derived adjunction for the functor
	\[  (G/\tau^r)(n) = G(n)/G(n+r) \]
on groups. To ensure that $(-)/\tau^r$ really is the underlying functor of a monad, one must check that the functor on N-series preserves finite coproducts, at least when its codomain is suitably restricted. There is in any case no difficulty in defining the \emph{functor} $(-)/\tau^r$, simply by deriving the functor above. Similarly, we define may functors $(-)/\tau_\times^r$, where
	\[ \tau_\times \colon [/p] \to \id \]
is the evident natural transformation.
\end{remark}
	
\begin{remark}
For $X \in \PSyn$, the object $X/\tau$ plays the role that $X \otimes C\tau$ does in the stable theory (at least up to a page shift): for example, its bigraded homotopy groups capture the $E^1$-page in the (R)LCSSS. To motivate the notation, note that one may view $X/\tau$ as the \emph{quotient} by an action of $X[-1]$ on $X$ (indeed, this is the case for generators, and in general is defined by left Kan extension). On the other hand, it is not the cofibre of the map $\tau$: in fact, in \cref{lem: spiral sequence for Syn^1} we show there is a natural \emph{fibre} sequence
    \[ X[-1] \xrightarrow{\tau} X \to X/\tau \]
for any protosynthetic space $X$. This is by design: in the unstable setting, the fibre $X \{\tau\} \coloneqq \fib(\tau)$ is the more reasonable object to take, for example if one desires a $\tau$-Bockstein spectral sequence. In this light, \cref{lem: spiral sequence for Syn^1} gives a functorial delooping of $X\{\tau\}$.
\end{remark}

\subsubsection{First properties}
We begin with two conservativity results.

\begin{lem}
The forgetful functor $\PSyn \to \Fil_{\geq 1} \mathcal S_*^\conn$ is conservative. In particular, a map $f \colon X \to X'$ in $\PSyn$ is an equivalence if and only if its fibre (computed in $\Fil_{\geq 1} \mathcal S_*$) is zero.
\end{lem}

\begin{proof}
The first claim follows from essential surjectivity of $\gamma$, and the second from the corresponding statement for $\Fil_{\geq 1} \mathcal S_*^\conn$.
\end{proof}

\begin{lem}
The functors $\tau^{-1}$ and $(-)/\tau$ are jointly conservative.
\end{lem}

\begin{proof}
Since the forgetful functor $\PSyn \to \Fil_{\geq 1} \mathcal S_*^\conn$ is conservative, we may use the commutative diagram
\[\begin{tikzcd}
	{\mathcal S_*^\conn} & {\PSyn} & {\Ani(\sLie)^\conn} \\
	{\mathcal S_*^\conn} & {\Fil _{\geq 1} \mathcal S_*^\conn} & {\Gr_{\geq 1} \mathcal S_*}
	\arrow[no head, equals, from=1-1, to=2-1]
	\arrow["{\tau^{-1}}"', from=1-2, to=1-1]
	\arrow["{(-)/\tau}", from=1-2, to=1-3]
	\arrow[from=1-2, to=2-2]
	\arrow["\Omega", from=1-3, to=2-3]
	\arrow["{\tau^{-1}}", from=2-2, to=2-1]
	\arrow["{(-)\{\tau\}}"', from=2-2, to=2-3]
\end{tikzcd}\]
to reduce to showing that the bottom two horizontal functors are jointly conservative. This is clear, by inducting on the filtration.
\end{proof}

Next, we justify the analogy between $(-)/\tau$ and $(-) \otimes C\tau$.

\begin{prop}[Spiral sequences] \label{lem: spiral sequence for Syn^1}
Let $X \in \mathcal \PSyn$.
\begin{enumerate}
    \item For any $r \geq 1$ there are natural fibre sequences
        \[ X[-r] \xrightarrow{\tau^r} X \xrightarrow{u} X/\tau^r \qandq X[/p^r] \xrightarrow{\tau_\times^r} X \xrightarrow{u} X/\tau_\times^r. \label{eqn:Ctau fibre sequence} \numberthis \]
    \item For any $r,s \geq 1$ there are natural fibre sequences
        \[ X/\tau^s[-r] \xrightarrow{\tau^r} X/\tau^{r+s} \xrightarrow{u} X/\tau^r \qandq X/\tau_\times^s[/p^r] \xrightarrow{\tau_\times^r} X/\tau_\times^{r+s} \xrightarrow{u} X/\tau_\times^r. \label{eqn: truncated Ctau fibre sequence} \numberthis \]
\end{enumerate}
\end{prop}

\begin{proof}
We only do the additive case of \cref{eqn:Ctau fibre sequence}; the other three cases may be  proven identically. Write $u \colon X \to X/\tau^r$ for the unit transformation. We may choose a presentation $X = |G_\bullet|$ for some simplicial object $G_\bullet \colon \Delta\op \to \Ind(\NSer^\ff)$, in which case
    \(  X/\tau^r \simeq |G_\bullet/\tau^r|. \)
To see that $X[-r] = \fib u$ we must show that the square
\[\begin{tikzcd}
	{|G_\bullet[-r]|} & {|G_\bullet|} \\
	0 & {|G_\bullet/\tau^r|}
	\arrow["{\tau^r}", from=1-1, to=1-2]
	\arrow[from=1-1, to=2-1]
	\arrow[from=1-2, to=2-2]
	\arrow[from=2-1, to=2-2]
\end{tikzcd}\]
is cartesian; we may check this levelwise after forgetting to $\Fil_{\geq 1} \mathcal S$, in which case it follows from every $G_n \to G_n/\tau^r$ being levelwise surjective (and the exact sequences of \cref{lem:LCS is central}).
\end{proof}

\begin{cor} \label{lem: spiral exact sequence on homotopy}
Given $X \in \PSyn$ and $r \geq 1$, there are natural exact sequences
    \[ \cdots \pi_{s, f + r} X \to \pi_{s, f} X \to \pi_{s, f} X/\tau^r \to \pi_{s-1, f + r} X \to \cdots \]
for every $f \geq 1$.
\end{cor}

Equipped with the spiral sequences above, one can develop much of the $C\tau$-formalism in the unstable setting. For example, using the $\tau$-Bockstein spectral sequence one may describe the bigraded homotopy groups of a protosynthetic space in terms of its underlying spectral sequence, along the lines of the `omnibus theorem' of \cite{burklundBoundariesHighlyConnected2023}:

\begin{thm} \label{lem: tau-Bockstein omnibus}
Let $X$ be a protosynthetic space. We consider the unit map $\pi_{i,j} X \to \pi_{i,j} X/\tau$.
\begin{enumerate}
    \item  Fix $x \in \pi_{i,j} X/\tau = E^1_{i,j}$. The following are equivalent:
        \begin{enumerate}
            \item $x$ is a $t$-cycle for all $t < r$
            
            \item $x$ lifts to $\pi_{i,j} X/\tau^{r}$.
        \end{enumerate}

 \item Suppose that $x$ satisfies the equivalent conditions of $(1)$. For any $1 \leq r < \infty$, the following are equivalent:
    \begin{enumerate}
        \item $x$ is the target of a $d^r$ differential,

        \item $x$ admits a lift $\widetilde x$ with $\tau^r(\widetilde x) = 0$.
    \end{enumerate}
    In particular, $x$ survives to $E^{r+1}$ if and only if $\tau^r(\alpha)$ is nonzero for \emph{every} lift.
    
    \item If $x$ survives to $E^\infty$, then:
    	\begin{enumerate}
		\item Any lift $\widetilde x$ is sent under $\pi_{i,j} X \to \pi_i \tau^{-1} X$ to an element detected by $x$.

		\item Conversely, if $\alpha \in \pi_i \tau^{-1} X$ is detected by $x$, we may choose a lift $\widetilde x$ mapping to $\alpha$.
	\end{enumerate}
Given the choice of such an $\alpha$, we will write $\alpha$ for $\widetilde x$.
 
    \item Under convergence hypotheses on the underlying spectral sequence, the groups $\pi_{*,*} X$ are topologically generated by any suitable choice of lifts $\widetilde x$ for all $x \in Z_{*,*}^\infty (X)$.
	
\end{enumerate}
\end{thm}

Though one must take some care with low degree terms, the proof is essentially identical to that given (stably) in \cite{nigtevechtIntroductionFilteredSynthetic2025} both in its structure and its technicality. As such, we defer it (as well as a precise formulation of the adjective `suitable' in the final part of the statement) to the more computationally-minded companion \cite{morSyntheticSuspensionSequence2026}.

\begin{remark}
By construction, the functors in \cref{fig: deformation square for Syn1} preserve colimits. Regarding preservation of limits we have the following:
\end{remark}

\begin{prop} \label{lem: limit preservation for Syn^1}
\begin{enumerate}
	\item The functor $\tau^{-1}$ preserves all limits,
	
	\item For any $r$, the functor $(-)/\tau^r$ preserves all limits.
	
	\item \label{item: fibres preserved by gamma} The functor $\gamma$ preserves precisely those fibre sequences $X \to Y \to Z$ with the property that
        \[ \slie \widetilde C_*(X) \to \slie \widetilde C_*(Y) \to \slie \widetilde C_*(Z) \label{eqn: fibre sequence of Lie algebras to obtain fibre sequence on gamma} \numberthis \]
    is fibre.
\end{enumerate}
\end{prop}

\begin{remark}
It would also be useful to characterise the class of fibre sequences preserved by $\gamma$ purely in terms of homology (without reference to Lie algebras), in line with the philosophy of \cite{pstragowskiSyntheticSpectraCellular2023,patchkoriaAdamsSpectralSequences2026}. We have not yet pursued this.
\end{remark}

\begin{proof}
\begin{enumerate}
	\item A left adjoint is provided by $\gamma$, since $\gamma$ is left adjoint to $\ev_1$ at the level of N-series.
	
	\item To check that the functor $(-)/\tau$ preserves limits, it suffices to do so after postcomposing with the conservative right adjoint $\Omega \colon \mathcal S_*^\conn \to \mathcal S_*$. However, $\Omega(-)/\tau$ is just the functor $(-)\{\tau\} = \fib(\tau)$, which evidently preserves limits.

    \item Suppose given any arbitrary fibre sequence $X \to Y \to Z$ in $\mathcal S_*^\conn$. Then $\gamma X \xrightarrow{\sim} \fib(\gamma Y \to \gamma Z)$ if and only if this map is an equivalence after applying $\tau^{-1}$ and $(-)/\tau$. Using the identification of $\gamma/\tau$, this happens precisely when the sequence \cref{eqn: fibre sequence of Lie algebras to obtain fibre sequence on gamma} is fibre. \qedhere
\end{enumerate}
\end{proof}


\begin{constr}[Shift functors] \label{constr: shift functors on Syn1}
Corresponding to the shift functors on $\Fil_{\geq 1} \Grp$ are a number of shift functors on $\PSyn$:
\begin{enumerate}
    \item The functor $[-1] \colon \Fil_{\geq 1} \Grp \to \Fil_{\geq 1} \Grp$ restricts to an endofunctor $[-1]$ on $\NSer$; centrality holds since
        \[ (i + 1) + (j + 1) = i + j + 2 \geq (i + j) + 1, \]
    and likewise $p$-filtrations are preserved. Extending by sifted colimits yields $[-1] \colon \PSyn \to \PSyn$.
    
    \item The functor $[+1] \colon \Fil_{\geq 1} \Grp \to \Fil_{\geq 1} \Grp$ does \emph{not} restrict to an endofunctor on $\NSer$. Nevertheless, one obtains $[+1] \colon \Syn \to \Syn$ by shifting the underlying filtered space and then applying $\gamma$.
    
    \item Both multiplicative shift functors restrict to endofunctors on $\NSer$, since multiplication distributes over addition. We write $[\cdot k]$ and $[/k]$ for the induced functors on $\PSyn$; one has
        \[ \tau^{-1} X[\cdot k] \simeq \tau^{-1} X \simeq \tau^{-1} X[/k], \]
    since this holds on generators. On the other hand, while one has $X[\cdot k]/\tau = X/\tau[\cdot k]$, the analogous formula fails for $X[/k]/\tau$.
\end{enumerate}
\end{constr}

\begin{remark}
In the above notation, the categories of $\Z$- and $\F_p$-Curtis spaces fit in the following commutative diagram of algebraic left adjoints:
\[\begin{tikzcd}
	{\mathcal S_*^\conn} & {\PSyn_\Z} & {\PSyn_{\F_p}} \\
	{\Mod_\Z^\conn} & {\sLie_\Z} \\
	{\Mod_{\F_p}^\conn} && {\sLie_{\F_p}}
	\arrow["{\gamma_\Z}", from=1-1, to=1-2]
	\arrow["{\gamma_{\F_p}}", curve={height=-24pt}, from=1-1, to=1-3]
	\arrow["{\widetilde C_*}"', from=1-1, to=2-1]
	\arrow["\restr", from=1-2, to=1-3]
	\arrow["{/\tau}", from=1-2, to=2-2]
	\arrow["{/\tau}", from=1-3, to=3-3]
	\arrow["{\free_{\sLie_{\Z}}}"', from=2-1, to=2-2]
	\arrow["{\F_p \otimes (-)}"', from=2-1, to=3-1]
	\arrow["\restr", from=2-2, to=3-3]
	\arrow["{\free_{\sLie_{\F_p}}}"', from=3-1, to=3-3]
\end{tikzcd}\]
\end{remark}

\subsubsection{Enrichment in filtered spaces} \label{sec: action}
In order to later turn the page, we must equip $\PSyn$ with an enrichment in $\Fil_{\geq 0} \mathcal S$. In the presentable case, enrichment is equivalently encoded in the structure of a module over $(\Fil_{\geq 0} \mathcal S,\Daya)$; by \cite[Theorem~1.2]{heineEquivalenceEnriched$infty$categories2023}, there is an equivalence
    \[ {\Pr}^L_{\Fil_{\geq 0} \mathcal S} \simeq \Mod_{\Fil_{\geq 0} \mathcal S}({\Pr}^L) . \]
The latter notion has also been used by Barkan and Barkan-van Nichtevegt \cite{barkanChromaticHomotopyMonoidally2023,barkanCellularityChromaticSynthetic2025}; from this perspective, familiar constructions of synthetic homotopy theory (for example,  inverting and killing $\tau$) reduce to basechanging to the relevant $\Fil_{\geq 0} \mathcal S$-algebras. In this section, we construct such a module structure on $\PSyn$, using the shift functors of \cref{constr: shift functors on Syn1}.


\begin{warning}
The monoid $\Z^\ds_{\geq 0}$ is freely generated as an $\E_1$-monoid by $1$, and hence $\Gr_{\geq 0} \mathcal S$-linear structures on a given $\mathcal C$ are classified by the choice of an endomorphism $[1]_{\mathcal C} \in \Fun^L(\mathcal C, \mathcal C)$. By contrast, the poset $\Z_{\geq 0}$ is \emph{not} freely generated (as a monoidal \inftycat{}) by the pointed category $\Delta^1$. It would be useful to have an efficient presentation of $\Z_{\geq 0}$ as a monoidal category.
\end{warning}

\begin{lem} \label{lem: enriching Syn}
For any $n$, the functor
	\[ [\cdot n] : \PSyn \to \PSyn \]
extends canonically to a module structure over $\Fil_{\geq 0} \mathcal S_* \in \CAlg(\Pr^L)$.
\end{lem}

\begin{proof}
We write $\End_\Sigma(\PSyn) \subset \End^L(\PSyn) \coloneqq \Fun^L(\PSyn, \PSyn)$ for the subcategory spanned by those functors whose right adjoints preserve sifted colimits; note that this is closed under composition. By \cite[Corollary~4.7.1.41]{ha} and the universal property of Day convolution, $\Fil_{\geq 0} \mathcal S$-module structures on $\PSyn$ are classified by
    \[ \Fun^{L, \otimes}(\Fil_{\geq 0} \mathcal S, \End^L(\PSyn))^{\simeq} \simeq \Fun^\otimes(\Z_{\geq 0}, \End^L(\PSyn))^\simeq. \]
In particular, this contains a subspace spanned by those functors that factor through $\End_\Sigma(\PSyn) \simeq \End(\NSerff)$. The latter is a monoidal $1$-category, and we define a monoidal functor sending
	\[ i \mapsto [\cdot n^i] = [\cdot n]^{\circ i}\]
and $i \leq i+1$ to the canonical map $[\cdot n^i] \to [\cdot n^{i+1}]$ (restricted from $n^i \leq n^{i+1}$ in $\Z_{\geq 0}$). To extend to an action of $\Fil_{\geq 0} \mathcal S_*$, note that $\Fil_{\geq 0} \mathcal S_* = \mathcal S_* \otimes \Fil_{\geq 0} \mathcal S$, and that $\PSyn$ is pointed.
\end{proof}

\begin{remark} \label{rem: mult enrichment}
We will generally use the lemma with $n = p$. Let us make the enrichment slightly more explicit. Note first that the square
\[\begin{tikzcd}
	{\Fil_{\geq 0} \mathcal S_* \otimes \Fil_{\geq 1} \mathcal S_*} & {\Fil_{\geq 0} \mathcal S_* \otimes \PSyn} \\
	{\Fil_{\geq 1} \mathcal S_* \otimes \Fil_{\geq 1} \mathcal S_*} \\
	{\Fil_{\geq 1} \mathcal S_*} & \PSyn
	\arrow["{\id \otimes \gamma \Sigma}", from=1-1, to=1-2]
	\arrow["{[\exp_p] \otimes \id}"', from=1-1, to=2-1]
	\arrow["\Daym", from=1-2, to=3-2]
	\arrow["\Daym"', from=2-1, to=3-1]
	\arrow["{\gamma \Sigma}"', from=3-1, to=3-2]
\end{tikzcd}\]
commutes, since both composites are colimit-preserving functors that restrict on $\Z_{\geq 0} \times \Z_{\geq 1}$ to the functor
	\[ (m,n) \mapsto \gamma \sphere{1}\langle p^mn \rangle. \]
Here $[\exp_p] \coloneqq (\exp_p)_!$ is the left Kan extension of the functor $n \mapsto p^n$, as defined in \cref{def: rescaling functors}. In particular, fixing the second argument identifies the functors
	\[ (-) \Daym \gamma \Sigma X \simeq \gamma \Sigma([\exp_p](-) \otimes X). \]
Passing to right adjoints, we obtain a natural equivalence
	\[ \enrMap(\gamma \Sigma X, -) \simeq [\log_p]\ \enrMap(X, \Omega\forget(-)). \]
For example,
	\[ \enrMap(\gamma \sphere{1},Y)(n) \simeq [\log_p](\Omega Y)(n) = \Omega Y(p^n), \]
so that $\enrMap(\gamma \sphere{1}, Y)$ is a logarithmic contraction of the underlying filtered space of $\Omega Y$.
\end{remark}

\begin{remark}
One could use the same method to extend the functor $[+k]$ to a module structure for any $k \in \Z$. This will be less relevant to us, amongst other reasons since the `multiplicative' action is useful for recording the difference in indexing between the RLCSSS and ASS. To emphasise this choice, we write $\PSyn^{\Daym} \in \LMod_{(\Fil_{\geq 0} \mathcal S, \Daya)}$ for the module structure defined in \cref{lem: enriching Syn} (when $n = p$).
\end{remark}

\begin{remark}
We can similarly define a multiplicative action on $\Fil_{\geq 1} \mathcal S_*^\conn$, which we denotes $\Fil_{\geq 1}^{\Daym} \mathcal S_*^\conn \in \LMod_{(\Fil_{\geq 0} \mathcal S, \Daya)}(\Pr^L)$. The functor $\gamma \colon \Fil_{\geq 1}^{\Daym} \mathcal S_*^\conn \to \PSyn^{\Daym}$ is then $\Fil_{\geq 0} \mathcal S$-linear: indeed, since both actions preserve sifted colimits in each variable, we reduce to the case of N-series, where it is enough to observe that the canonical map
	\[ \gamma(G[\cdot p]) \to \gamma(G)[\cdot p] \]
is an equivalence for any free filtered group $G$, since both have associated graded $\lie(\gr G^\ab)[\cdot p]$ (and clearly have the same underlying group).
\end{remark}

\begin{constr}
Using the module structure defined above, we define
	\[ \PSyn^{\Daym}[[\cdot p]^{-1}] \coloneqq \PSyn^{\Daym} \otimes_{\Fil_{\geq 0} \mathcal S} \Fil \mathcal S. \]
This localisation is not so drastic, in light of the following lemma:
\end{constr}

\begin{lem}
The unit $i_! \colon \Fil_{\geq 0} \mathcal S \to \Fil \mathcal S$ induces a fully faithful left adjoint
	\[ \PSyn^{\Daym} \simeq \PSyn^{\Daym} \otimes_{\Fil_{\geq 0} \mathcal S} \Fil_{\geq 0} \mathcal S \to \PSyn^{\Daym}[[\cdot p]^{-1}]. \label{eqn: fake stabilisation} \numberthis \]
\end{lem}

\begin{proof}
Indeed, since $\Z$ is obtained by inverting $1 \in \Z_{\geq 0}$ we have that
	\[ \Fil \mathcal S \simeq {\colim}^{\Pr^L}(\Fil_{\geq 0} \mathcal S \xrightarrow{[+1]} \Fil_{\geq 0} \mathcal S \xrightarrow{[+1]} \cdots), \]
so that
	\[ \PSyn^{\Daym} [[\cdot p]^{-1}] \simeq {\colim}^{\Pr^L}(\PSyn^{\Daym} \xrightarrow{[\cdot p]} \PSyn^{\Daym} \xrightarrow{[\cdot p]} \cdots). \]
In particular, the unit of the adjunction \cref{eqn: fake stabilisation} is the map to the colimit of the units
	\[ \id \to [/p][\cdot p] \to [/p^2][\cdot p^2] \to \cdots \]
This is an equivalence, since $[\cdot p]$ is fully faithful.
\end{proof}

Essentially, $\PSyn$ is already `prestable' in the $[\cdot p]$ direction.

\subsection{The special fibre} \label{sec: special fibre}
In this subsection, we further study the structure of the special fibre $\sLie$. After its relevance to homotopy theory became apparent through \cite{curtisLowerCentralSeries1963,rectorUnstableAdamsSpectral1966,bousfieldModpLowerCentral1966,bousfieldSpectralSequenceHomotopy1970}, this category was studied (under the guise of \emph{simplicial restricted Lie algebras}) by Priddy \cite{priddyPrimaryCohomologyOperations1970}; see also \cite{konovalovKoszulDualitySimplicial2024,nuitenFormalModuliProblems2024} for more recent references. Here we give some key properties of this category that will be used later in the text, most of which we presume are well-known. These serve to emphasise that $\sLie$ should be thought of as a good approximation to $\mathcal S_*^\conn$, with which it shares many familiar properties. Its structure is also reminiscent of the category $\Lie(\Sp)$ of \emph{spectral Lie algebras}, which plays a role for the Goodwillie tower analogous to that played by $\sLie$ for the LCS tower; the latter is studied in detail in \cite{blansCharacterizationSpectralLie2026}, and we explore the relation between the two in upcoming work with Blans.

\begin{remark}
Explicitly, a shifted (restricted) Lie algebra is equipped with operations
    \[ [-,-]: \mathfrak g(i) \otimes \mathfrak g(j) \to \Sigma \mathfrak g(i+j) \qquad (\text{and} \qquad \xi : \mathfrak g(i) \to \mathfrak g(pi) ) \]
for any $i,j \geq 1$, satisfying the Leibniz and Jacobson identities up to coherent homotopy. In fact, together these refine to maps of graded $k$-modules
	\[ \Lder \Lambda^2_{\Daya}(\mathfrak g) \to \mathfrak g \qquad (\text{or} \qquad \Lder \Gamma^2_{\Daya}(\mathfrak g) \to \mathfrak g) \label{eqn: operations on sLie} \numberthis \]
from the shifted exterior (resp.\ divided) square: for this, recall that we assume that any $\mathfrak g$ is totally isotropic. Using the (classical) homotopy groups of derived exterior and divided powers, we obtain in particular both a graded Lie bracket on any fixed stem $\pi_{s,*} \mathfrak g$, and a bracket
	\[ \pi_{s,i} \mathfrak g \otimes \pi_{t,j} \mathfrak g \to \pi_{s+t-1, i+j} \mathfrak g \]
converging to the Whitehead bracket. The latter \emph{does} satisfy a Koszul sign rule with respect to stem, since this is true of the `swap' symmetry of the functor $\Sq_{\Daya} \colon V \mapsto V \Daya V$.
\end{remark}

The monad $\sLie$ (and in fact the lower central series) fits well in the formalism of \cite{brantnerDeformationTheoryPartition2025}; below recall that a sifted-colimit preserving functor
	\[ F : \Gr_{\geq 1} \Mod_k^\conn \to \Gr_{\geq 1} \Mod_k^\conn \]
is \define{graded admissible} if it preserves the full subcategory $\Gr_{\geq 1}^\pft \Mod_k^{\conn}$ of levelwise finite type modules, as well as totalisations of cosimplicial diagrams $X^\bullet$ whose totalisation in $\Gr_{\geq 1} \Mod_k$ lies in $\Gr_{\geq 1}^\pft \Mod_k^\conn$.

\begin{lem}
Suppose $k = \F_p$. The free shifted Lie algebra monad is graded admissible, and hence extends uniquely to a monad
	\[ \slie: \Gr_{\geq 1} \Mod_{\F_p} \to \Gr_{\geq 1} \Mod_{\F_p} \]
preserving sifted colimits and totalisations that are $m$-coskeletal for some $m$.
\end{lem}

\begin{remark}
Though we restrict to the case $k = \F_p$ so as to fit in the framework of \cite{brantnerDeformationTheoryPartition2025}, we expect that with a little more care the result would extend to $k = \Z$. For this, note that the free Lie algebra monad preserves the category of levelwise free graded abelian groups.
\end{remark}

\begin{proof}
The free (restricted) Lie algebra functor $\lie \colon \Gr_{\geq 1} \Vect_{\F_p}^\omega \to \Mod_{\F_p}$ is a subfunctor of the tensor algebra $\tens V = \bigoplus_n V^{\otimes n}$, which is levelwise of finite degree; the same is thus true for $\lie$, since the operation
	\[ F \mapsto (D_X F : Y \mapsto \fib[F(X \oplus Y)\to F(X)]) \]
preserves subfunctors. Thus $\slie$ is levelwise excisive, right-left extendable and admissible, respectively by \cite[Proposition~3.35, Theorem~3.27 and Proposition~3.47]{brantnerDeformationTheoryPartition2025}. Preservation of $m$-coskeletal totalisations follows from \cite[Proposition~3.38]{brantnerDeformationTheoryPartition2025}.
\end{proof}

\begin{defn}
\begin{enumerate}
	\item For $b \geq 1$, we write $\Lsphere b = \Lsphere{b}_k \coloneqq \slie(\Sigma^b k) \in \sLie_k$ for the \define{Lie algebraic $b$-sphere}. Thus $\Lsphere b = \gamma \sphere{b}/\tau$.
	
    \item We write $\Lambda^b_{n,f} \coloneqq \pi_{n,f} \Lsphere b$, so that $\Lambda^b \cong E^1(\sphere b)$ is the $E^1$-page in the (R)LCSSS.
    
    \item For any $V \in \Gr_{\geq 1} \Mod_k^\conn$ there is an assembly map
        \[ e_V: \slie (V) = \slie(\Omega \Sigma V) \to \Omega \slie (\Sigma V), \]
    in $\sLie$. In particular, this gives rise to maps $e \colon \Lsphere b \to \Omega \Lsphere{b+1}$ and hence $\Lambda^b \to \Omega \Lambda^{b+1}$. Write $\Omega^\infty \LSphere \coloneqq \colim_b \Omega^b \Lsphere b \in \slie$ for the \define{Lie algebraic sphere spectrum}, and $\Lambda_{s,f} \coloneqq \pi_{s,f} \LSphere$. In particular, on homotopy groups we obtain
        \[ \Lambda_{s,f} \coloneqq \colim_b \Lambda^b_{s+b,f}, \] 
    which is filtered by the images $\Lambda_{s + b,f}^b$ for $b \geq 1$.
\end{enumerate}
\end{defn}


\begin{remark}
Since $\Lsphere b = \gamma \sphere b/\tau$, there is a $d^1$-differential
    \[ d : \Lambda^b_{n,f} \to \Lambda^b_{n-1,f+1} \]
which is the image on homotopy groups of the composite
    \[ \Omega (\gamma \sphere b/\tau) \to \gamma \sphere b [-1] \to \gamma \sphere b/\tau [-1]. \]
\end{remark}

\begin{remark}[Rector]
When $k = \F_p$, one may express $\pi_{*,*} \slie(V)$ for $V \in \Gr_{\geq 1} \Mod_k^\conn$ as an explicit subspace of $\pi_* V \otimes \Lambda$; see for example \cite[Theorem~8.8]{curtisSimplicialHomotopyTheory1971}. To do so, one identifies $\pi_* \slie(\Sigma^b V) = \Lambda^b$ as an explicit subalgebra of $\Lambda$, then extends to a functor defined on graded vector spaces according to the Hilton-Milnor splitting. We return to the computation of $\Lambda^b$ and $\Lambda$ in \cref{sec: EHP}.
\end{remark}

The relevant notion of enveloping algebra for a shifted Lie algebra is described below:

\begin{defn} \label{defn: shifted algebras}
The \define{shifted associative algebra monad} is the monad
	\[ \salg : \Gr_{\geq 1}\Mod_k^\conn \to \Gr_{\geq 1}\Mod_k^\conn \]
transported along the equivalence $\Sigma \dashv \Sigma^{-1}$ from $\Lder(\tens)$. We use the term \define{shifted algebra} for an algebra over this monad: that is,
	\[ A \in \Mod_{\salg}(\Gr_{\geq 1} \Mod_k^\conn). \]
The functor $\env$ has a left derived functor, which is the left adjoint in
	\[ \env : \sLie \rightleftarrows \sAlg : \forget \]
As in \cite{haugsengLaxTransformationsAdjunctions2021}, this gives rise to a map of monads $\env \colon \Lder(\lie) \to \Lder(\tens)$, which we may transport to $\env \colon \slie \to \salg$. The \define{shifted enveloping algebra} functor
	\[ \env : \sLie \to \sAlg \]
is the induced functor on categories of algebras, which is left adjoint to the forgetful functor.
\end{defn}

\begin{remark}
Explicitly, a shifted algebra $A$ is equipped with an $\E_1$ $k$-algebra structure, shifted in the sense that the multiplication map restricts to
	\[ A(i) \otimes A(j) \to \Sigma A(i+j). \]
for any $i,j \geq 1$. On homotopy groups, we this leads to an associative multiplication
	\[ \pi_{s,i} A \otimes \pi_{t,j} A \to \pi_{s+t-1,i+j} A. \]
We will have reason to use both the unital and nonunital versions; we denote the latter category by $\sAlg_\nonu$. Note that in the unital case, the unit has topological degree \emph{one}.
\end{remark}

\begin{ex} \label{ex: enveloping algebra of free slie}
Since $\env \circ \lie \simeq \tens$, we deduce that
	\[ \env(\slie(V)) \simeq \salg(V) = \Sigma \tens(\Sigma^{-1} V) \]
is a tensor algebra for any $V \in \Mod_k^\conn$. For example, we obtain
	\[ \pi_{*,*} \env(\Lsphere b) = \pi_{*,*} \Sigma \tens(\Sigma^{b-1} k) = k[\iota_b], \]
with $\iota_b^r$ in bidegree $(s,f) = ((b-1)r+1,r)$. In particular, $\env \Lsphere 1$ is concentrated in topological degree one; given that it is a projective generator, this is as expected.
\end{ex}

Next, we use the results of \cref{sec: weighted theories} to deduce some structural properties of $\sLie$.

\begin{lem}[Commutator sequence] \label{lem: commutator sequence in sLie}
For any $V,W \in \Mod_k^\conn$, the square
\[\begin{tikzcd}[column sep = tiny]
	{\slie(\Sigma^{-1}V \otimes W)} & {\slie(V \oplus W)} \\
	0 & {\slie(V)\times\slie(W)}
	\arrow["{[i_V, i_W]}", from=1-1, to=1-2]
	\arrow[from=1-1, to=2-1]
	\arrow["{(\pi_V,\pi_W)}", from=1-2, to=2-2]
	\arrow[from=2-1, to=2-2]
\end{tikzcd}\]
is cocartesian. 
\end{lem}

\begin{proof}
The cartesian product on $\sLie$ preserves sifted colimits in each variable. The result thus follows directly from \cref{lem: commutator sequence in Lie}, by writing $V$ and $W$ as the geometric realisations of simplicial diagrams of compact projectives in $\Mod_k^\conn$.
\end{proof}

\begin{remark}
A similar sequence is proven for spectral Lie algebras in \cite{blansCharacterizationSpectralLie2026}. On the other hand, consider the following statements:
\begin{enumerate}
	\item \label{item: cartesian mon str on sLie} The cartesian product on $\sLie$ commutes with contractible colimits in each variable,
	\item \label{item: smash mon str on sLie} The smash product defines a nonunital symmetric monoidal structure on $\sLie$,
	\item \label{item: smash mon str on Sp sLie} The smash product defines a symmetric monoidal structure on $\Sp(\sLie)$, with quasi-unit $\LSphere$,
	\item \label{item: Lsphere commutative} $\LSphere$ is canonically a commutative algebra.
	\item \label{item: Lambda commutative} Composition on $\Lambda = \pi_* \LSphere$ is commutative.
\end{enumerate}
There are implications \Cref{item: cartesian mon str on sLie} $\Rightarrow$ \Cref{item: smash mon str on sLie} and \Cref{item: smash mon str on Sp sLie} $\Rightarrow$ \Cref{item: Lsphere commutative} $\Rightarrow$ \Cref{item: Lambda commutative}. It seems reasonable to expect also that \Cref{item: smash mon str on sLie} $\Rightarrow$ \Cref{item: smash mon str on Sp sLie}, though we have not considered this carefully. In particular, this would give \Cref{item: cartesian mon str on sLie} $\Rightarrow$ \Cref{item: Lambda commutative}, but note that $\Lambda$ is \emph{not} commutative. We therefore expect that \Cref{item: cartesian mon str on sLie} fails.
\end{remark}




\subsubsection{The cotangent fibre} \label{sec: homology for sLie}
We will define the (algebraic) cotangent fibre as the left derived functor of abelianisation.

\begin{defn}
Throughout, we denote by $R \in \Alg(\Gr_{\geq 0} \Mod_k^\heartsuit)$ the algebra
    \[ R \coloneqq \left\{ \begin{array}{ll}
        \Z & k = \Z \\
        \F_p[\xi] & k = \F_p
    \end{array} \right. \]
with $d(\xi) = 1$. When we talk about $R$-modules, we always use the \emph{multiplicative} action $\Daym$ of $(\Gr_{\geq 0} \Mod_k^\heartsuit, \Daya)$ on $\Gr_{\geq 1} \Mod_k^{\heartsuit}$ (constructed as in \cref{sec: action}), and we write $\Mod_R^{\heartsuit} \coloneqq \Mod_R(\Gr_{\geq 1} \Mod_k^{\heartsuit}, \Daym)$. Thus
	\[ d(\xi^i x) = p^i \cdot d(x) \]
for any $x \in M \in \Mod_R^{\heartsuit}$. 
\end{defn}

\begin{notation}
Given $V \in \Mod_k$, we will write $V_R \coloneqq V \otimes_k R$.
\end{notation}

\begin{lem}
The forgetful functor
    \[ \Ab(\Lie) \to \Lie \to \Mod_R^{\heartsuit} \]
is an equivalence.
\end{lem}

\begin{proof}
If $\mathfrak g \in \Lie$ is equipped with a unital multiplication, then an Eckmann-Hilton argument shows both that it agrees with $+$ and that the bracket is trivial. In particular, the forgetful functor
    \[ \Ab(\Lie_\Z) \to \Lie_\Z \]
identifies $\Ab(\Lie_\Z)$ with the full subcategory spanned by abelian Lie algebras, which is equivalent to $\Ab$. When $k = \F_p$, the Jacobson formula implies that the the $p$-operation is linear, yielding an equivalence with $\Mod_{\F_p[\xi]}^\heartsuit$.
\end{proof}

\begin{defn}
We define the \define{(algebraic) cotangent fibre} or \define{Quillen homology} of shifted Lie algebras as the functor
		\[ \cot : \sLie \xrightarrow[\Lder (-)^\ab]{} \mathcal P_\Sigma(\Ab(\Lie)) \xrightarrow[\Sigma]{\sim} \Mod_R^\conn , \]
with right adjoint $\triv$. We will also write $\aq_*(X) \coloneqq \pi_* \cot(X)$. By extending from discrete objects, we deduce that the following diagram of left adjoints commutes:
\[\begin{tikzcd}
	& \sLie_k & \\
	{\Gr_{\geq 1} \Mod_k^\conn} && {\Gr_{\geq 1} \Mod_R^\conn}
	\arrow["\cot", from=1-2, to=2-3]
	\arrow["\slie", from=2-1, to=1-2]
	\arrow["{(-)\otimes R}"', from=2-1, to=2-3]
\end{tikzcd}\]
In particular, we will use the name \define{Hurewicz homomorphism} to refer to both maps
	\[ H : \mathfrak g \to \triv \circ \cot(\mathfrak g) \qandq H : \forget(\mathfrak g) \otimes R \to \cot(\mathfrak g), \]
the first being the unit and the second using the counit of the $\free \dashv \forget$ adjunction.
\end{defn}

\begin{ex}
For any $b \geq 1$, we have $\cot(\Lsphere{b}) \simeq \Sigma^b R$. Indeed, both sides are stable under suspension, and the claim for $b = 1$ is evident.
\end{ex}

\begin{remark}
One may define a \define{algebraic cotangent complex}, which is a relative version of the cotangent fibre, as defined for rings in \cite[\S25]{sag}. This is certain presentable fibration $T^\alg(\sLie) \to \sLie$ with fibre $T^\alg_0(\sLie) \simeq \Gr_{\geq 1} \Mod_R^\conn$ over $0$; it admits a `stable Hurewicz homomorphism'
    \[ T(\sLie) \to T^\alg(\sLie) \]
over $\sLie$ from the (topological) cotangent complex. We will not use this, and so leave the definition to the interested reader.
\end{remark}

\begin{remark}
The category $\sLie$ is algebraic, so has an intrinsic notion of connectivity (\cref{sec: algebraic categories}). This allows us to formulate many results familiar from spaces.
\end{remark}

\begin{lem}[Hurewicz lemma]
If $\mathfrak g \in \sLie$ is $m$-connective then so is $\cot(\mathfrak g)$. Moreover, the Hurewicz homomorphism
	\[ \pi_m \mathfrak g \to \aq_m(\mathfrak g) \]
exhibits the target as the abelianisation (in the sense of Lie algebras) of the source.
\end{lem}

\begin{proof}
For connectivity, note that the $\sLie_{\geq m}$ is generated under colimits by $\Lsphere{m}$. Connectivity then follows from the observation that $\cot(\Lsphere m) \in \Mod_{R, \geq m}$. Similarly, writing $\mathfrak g$ as the colimit of a simplicial diagram $X_\bullet$ such that each $X_i$ is a wedge of spheres $\Lsphere b$, we have that
	\[ \aq_m(\mathfrak g) = \pi_m |\cot(X_\bullet)| = \Coeq(\aq_m(X_1) \rightrightarrows \aq_m (X_0)). \]
The result follows since the Hurewicz homomorphism
	\[ \pi_m \left(\coprod \Lsphere m\right) \to \aq_m \left(\coprod \Lsphere m \right) \]
is abelianisation: this is evidently true when $m = 1$, and follows for $m \geq 1$ by suspending.
\end{proof}

Next, we prove a form of the Whitehead theorem for the cotangent fibre. This takes a particularly simple form since shifted Lie algebras are inherently graded.

\begin{lem}[c.f. \cite{brantnerDeformationTheoryPartition2025}, Definition~4.15(3)] \label{lem: LCS for sLie}
The identity functor on $\sLie$ is the limit of a tower
	\[ \id \to \cdots \to (-)^{(i)} \to \cdots \to (-)^{(1)} \]
satisfying the following properties:
\begin{enumerate}
	\item there is a natural equivalence $\mathfrak g^{(1)} \simeq \sqz(\cot(\mathfrak g) \otimes_R k)$,
	\item for $i > 1$, there is a natural equivalence $\mathfrak g^{(i)}/\mathfrak g^{(i+1)} \simeq G_i(\cot(\mathfrak g))$ for $G_i \colon \Mod_R^\conn \to \Mod_R^\conn$ a functor that is admissible and $i$-increasing in the sense of \opcit,
	\item the map $\forget(\mathfrak g) \to \forget(\mathfrak g^{(i)})$ induces an equivalence on graded pieces of internal degree $\leq i$.
\end{enumerate}
\end{lem}

\begin{proof}
We may for example take the lower central series for shifted Lie algebras, defined on free objects by restricting the filtration on $\env \mathfrak g$ to $\mathfrak g$ and in general by left Kan extension; the desired properties follow from those of the filtration $(\tens V)^{(i)} = \bigoplus_{j \leq i}V^{\otimes j}$ of the graded tensor algbra.
\end{proof}

\begin{cor}[Whitehead theorem]
The cotangent fibre
	\( \cot \colon \sLie \to \Mod_R^\conn \)
is conservative.
\end{cor}

\begin{proof}
Given $f \colon \mathfrak g \to \mathfrak g'$, we wish to show that $f$ is an equivalence if $\cot(f)$ is so. This may be checked levelwise, whereupon it follows from \cref{lem: LCS for sLie} by induction on the (levelwise finite) filtration $(-)^{(i)}$.
\end{proof}

We conclude by proving a K\"unneth isomorphism. Since $\sLie$ is pointed, the appropriate tensor product on homology is as defined below:

\begin{constr}[The augmented tensor product]
Following \cite{blansCharacterizationSpectralLie2026}, we define a tensor product $\augtensor_R$ on $\Mod_R$ acting on objects as
	\[ M \augtensor_R N \simeq M \oplus N \oplus M \Daya_R N. \]
To do so, use the equivalence
	\[ (-) \oplus R : \Mod_R \rightleftarrows (\Mod_R)_{R//R} : (-) \ominus R. \]
The right-hand side may be equipped with a unique symmetric monoidal structure for which the forgetful functor to $\Mod_R$ is symmetric monoidal \cite[Remark~2.2.2.5]{ha}; we define $\augtensor$ by transport of structure. Note in particular $\augtensor$ preserves contractible colimits in each variable, since this is true of the forgetful functor. The formula above follows from the definition:
	\[ M \augtensor_R N = ((M \oplus R) \Daya_R (N \oplus R)) \ominus R. \]
\end{constr}

\begin{prop}[K\"unneth formula]
For $\mathfrak g, \mathfrak g' \in \sLie$, there is a canonical equivalence
	\[ \cot(\mathfrak g \times \mathfrak g') \simeq \cot(\mathfrak g) \augtensor_R \cot(\mathfrak g') \]
\end{prop}

\begin{proof}
We consider the norm
	\[ \mathfrak g \sqcup \mathfrak g' \to \mathfrak g \times \mathfrak g' \]
as a natural transformation between functors $\sLie \times \sLie \to \sLie$, and write $C = C(-,-)$ for its cofibre. First observe that $\cot(\Nm)$ admits a retraction by the sum of the projections (since $\Mod_R$ is additive), so that $\cot(\mathfrak g \times \mathfrak g') \simeq \cot(\mathfrak g) \oplus \cot(\mathfrak g') \oplus \cot(C(\mathfrak g, \mathfrak g'))$; it remains to compute the final term. 

If $\mathfrak g, \mathfrak g'$ are free with fixed presentations $\mathfrak g^{(i)} = \slie(V^{(i)})$, then the commutator sequence
	\[ \slie(\Sigma^{-1} V \Daya V') \to \slie(V \oplus V') \to \slie(V) \times \slie(V') \]
determines an equivalence
	\[ \cot(\mathfrak g) \otimes_R \cot(\mathfrak g') \simeq V \otimes V' \otimes R \simeq \cot(\slie(V \otimes V')) \xrightarrow{\sim} C(\mathfrak g, \mathfrak g'), \label{eqn: comparison maps for Kunneth} \numberthis \]
since both are identified with the cofibre of the norm. We claim that this equivalence does not depend on the presentations: given this, it follows that $\cot(- \times - ) \simeq \cot(-) \augtensor_R \cot(-)$ as functors
	\[ (\sLie)^\cp \times (\sLie)^\cp \to \Mod_R \]
(and not just as functors in $(V,V')$), so that we may extend by sifted colimits to obtain the result.

To this end, let us construct the desired map. By definition, the structure of a shifted Lie algebra includes a distinguished map $[-,-]$ on underlying modules, and we will consider the composite
	\[ \Sigma^{-1} \forget(\mathfrak g) \otimes \forget(\mathfrak g) \xrightarrow{\Sigma^{-1} i_1 \otimes i_2} \Sigma^{-1} \forget(\mathfrak g \sqcup \mathfrak g') \otimes \forget(\mathfrak g \sqcup \mathfrak g') \xrightarrow{[-,-]} \forget(\mathfrak g \sqcup \mathfrak g'). \]
We denote by $[i_1,i_2]$ the adjoint map of shifted Lie algebras, which is the first in the following composite:
\[\begin{tikzcd}
	{\slie(\Sigma^{-1} \forget(\mathfrak g) \otimes \forget(\mathfrak g'))} & {\mathfrak g \sqcup \mathfrak g'} & {\mathfrak g \times\mathfrak g'} & {C(\mathfrak g,\mathfrak g')}
	\arrow["{[i_1,i_2]}", from=1-1, to=1-2]
	\arrow["0"', curve={height=18pt}, from=1-1, to=1-3]
	\arrow["\Nm", from=1-2, to=1-3]
	\arrow["0", curve={height=-18pt}, from=1-2, to=1-4]
	\arrow["\can", from=1-3, to=1-4]
\end{tikzcd}\]
The composite of the final two maps admits a canonical nullhomotopy, as the composite of two maps in a cofibre sequence. The composite of the first two is also nullhomotopic: a nullhomotopy may be obtained by Kan extension from generators, since $\mathfrak g$ and $\mathfrak g'$ commute in the product Lie algebra. We write
	\[ f \coloneqq \langle \can, \Nm, [i_1,i_2] \rangle : \slie(\forget(\mathfrak g) \otimes \forget(\mathfrak g')) \to C(\mathfrak g, \mathfrak g') \]
for the Toda bracket of these maps; since $\cot(\slie(V)) \simeq V_R$, we obtain on cotangent fibres a map
	\[ \cot(f) : \forget(\mathfrak g)_R \otimes_R \forget(\mathfrak g')_R \to \cot(C(\mathfrak g, \mathfrak g')). \]
Note that we have constructed $f$ functorially pairs $(\mathfrak g, \mathfrak g')$ (not necessarily free). To deduce that the maps \cref{eqn: comparison maps for Kunneth} are also functorial in maps of shifted Lie algebras, we observe that they factor $\cot(f)$ over the map
	\[ H \otimes H : \forget(\mathfrak g)_R \otimes_R \forget(\mathfrak g')_R \to \cot(\mathfrak g) \otimes_R \cot(\mathfrak g). \]
obtained from the Hurewicz homomorphisms $H$, and are uniquely determined as such. Indeed, when $\mathfrak g, \mathfrak g' \in (\sLie)^\cp$ then both source and target are objects of the $1$-category $\Sigma^2 \Mod_R^{\heartsuit}$ (this follows from the commutator sequence), so that any map
	\[ \cot(\mathfrak g) \otimes_R \cot(\mathfrak g) \to \cot(C(\mathfrak g, \mathfrak g')) \]
is uniquely determined by its restriction to $\forget(\mathfrak g)_R \otimes_R \forget(\mathfrak g')_R$.
\end{proof}

\begin{remark}
One may prove a similar K\"unneth isomorphism at the level of enveloping algebras: in fact, if 
	\[ \mathfrak g \to \mathfrak g' \xrightarrow{\lambda} \mathfrak g'' \]
is a fibre sequence in $\sLie$ such that $\env(\mathfrak g)$ is free as a $k$-module and $\lambda$ admits a $k$-module splitting, then the induced map of left $\env \mathfrak g$-modules
	\[ \env(\mathfrak g) \otimes \env(\mathfrak g'') \to \env(\mathfrak g') \]
is an equivalence, using \cref{lem: exact sequence in Lie gives splitting of enveloping algebras} in the discrete case; however, we will not need this more refined statement.
\end{remark}

%% file: Sections/Synthetic_homotopy.tex

\subsection{Synthetic spaces}
In this section, we `turn the page' so as to define a category of synthetic spaces, whose special fibre is related to the $E^2$-page in the RLCSSS. We then investigate the basic properties of this second category.

\subsubsection{Turning the page}
With a $\Fil \mathcal S$-module structure defined in \cref{sec: action}, we may proceed to `turn the page'. Our definition makes use of Lawson's \emph{successor category} construction
	\[ (-)^\dagger \colon \Cat_{\Fil \mathcal S} \to \Cat_{\Fil \mathcal S}, \]
which we recall in \cref{sec: filtrations}. This functor may be described informally in terms of the d\'ecalage functor $\dec \colon \Fil \mathcal S \to \Fil \mathcal S$ constructed by Lawson \cite{lawsonFilteredSpacesFiltered2024}, which is a mild variant of that constructed stably by Antieau and Hedenlund \cite{antieauSpectralSequencesDecalage2024,hedenlund_thesis}. By design, it has the effect of turning the page on spectral sequences:
	\[ E^r(\dec X) \cong E^{r+1}(X). \]
The successor construction sends a $\Fil \mathcal S$-enriched category $\mathcal C$ to a category $\mathcal C^\dagger$ with the same space of objects, and we write $X^\dagger$ for $X$ viewed as an object of $\mathcal C^\dagger$ to avoid confusion; the mapping objects in $\mathcal C$ are given by the formula $\mathcal C^\dagger$ has $\enrMap(X^\dagger, Y^\dagger) = \dec \enrMap(X,Y)$.

\begin{warning}
Our use of the symbol $X^\dagger$ on objects differs from that in \cite{lawsonFilteredSpacesFiltered2024}. Specifically, Lawson writes $X^\dagger$ for the d\'ecalage of a filtered space $X$, which he \emph{also} terms its successor. Since Lawson shows that this may be constructed via a form of `Beilinson t-structure' analogous to the stable construction, we find it clarifying to use $\dec \colon \Fil \mathcal S \to \Fil \mathcal S$ for the latter, reserving the term `successor' for the categorical construction. Note that \cite[Proposition~3.15]{lawsonFilteredSpacesFiltered2024} ensures there is no ambiguity, in the sense that there is a natural equivalence $\Omega^\infty \Dec \simeq \dec \Omega^\infty$ (though $\dec$ does \emph{not} commute with $\Sigma^\infty_+$, for example when one takes the constant filtration on $\sphere 0$). Moreover, the construction of $\dec$ extends naturally to filtered objects in any regular $\mathcal C$, and this introduces a potential ambiguity when applied in this way to stable $\mathcal C$ with $t$-structure; we write $\dec$ rather than $\Dec$ to disambiguate, since the former uses only the nonnegative part of the $t$-structure.
\end{warning}

\begin{remark}
For any $\Fil \mathcal S$-enriched category $\mathcal C$, there is a functor $\alpha \colon \mathcal C \to \mathcal C^\dagger$ sending $X \mapsto X^\dagger$; this appears implicitly in \cite{lawsonFilteredSpacesFiltered2024}, but is worth spelling out. To define $\alpha$, note that there is a natural transformation
	\[ \alpha \colon \id \to \dec \]
in $\Fun^{\mathrm{lax}}(\Fil \mathcal S, \Fil \mathcal S)$, as described in \cref{lem: definition of alpha}. Passing to enriched categories, we obtain a natural transformation
	\[ \alpha \colon \id \to (-)^\dagger \]
in $\Fun(\Cat_{\Fil \mathcal S}, \Cat_{\Fil \mathcal S})$, which we may evaluate at $\mathcal C \in \Cat_{\Fil \mathcal S}$ to obtain the desired functor. On mapping sets, $\alpha$ recovers the canonical map
	\[ \pi_0 \Map(X,Y) = \pi_0 \enrMap(X,Y)(0) \to \pi_0 \Map(X^\dagger, Y^\dagger) = \im[\pi_0 \enrMap(X,Y)(0) \to \pi_0 \enrMap(X,Y)(1)], \]
where the identification of the codomain is \cite[Proposition~5.14]{lawsonFilteredSpacesFiltered2024}.
\end{remark}

\begin{defn}
We write
    \[ \Syn = \Syn_k \coloneqq (\PSyn^{\Daym}[[\cdot p]^{-1}])^{\dagger}, \]
and $\nu \coloneqq \alpha \circ \gamma \colon \Fil_{\geq 1}\mathcal S_*^\conn \to \Syn$. By construction, $\Syn$ is a enriched in $\Fil \mathcal S$; we also write $[+1]$ for its shift functor (defined as the successor of the shift $[\cdot p]$ on $\PSyn$) and $[-1]$ for its inverse. Note that this is compatible with the enrichment in the sense that
\begin{align*}
	\enrMap(X^\dagger, Y^\dagger [+1]) &\simeq \enrMap(X^\dagger, Y[\cdot p]^\dagger) \\
	&\simeq \dec \enrMap(X, Y[\cdot p]) \\
	&\simeq \dec \enrMap(X, Y)[+1] \\
	&\simeq \enrMap(X^\dagger, Y^\dagger)[+1],
\end{align*}
where we have invoked \cref{lem: Dec1 = 1Dec}. We do not know if the enrichment extends to the structure of a $\Fil \mathcal S$-module. Following \cite{burklundAdamsDifferentialsClasses2025}, we write $\lambda$ for the deformation parameter on $\Syn$: that is, $\lambda \colon X^\dagger[-1] \to X^\dagger$ represents the natural transformation
	\[ \enrMap(-, X^\dagger [-1]) = \enrMap(-, X^\dagger)[-1] \xrightarrow{\tau} \enrMap(-, X^\dagger), \]
where $\tau$ is the deformation parameter on filtered spaces.
\end{defn}

\begin{remark}
\begin{enumerate}
	\item We do not know if $\Syn$ is \emph{cellular}, i.e. generated under colimits by spheres (or even presentable). The full subcategory $\Syn^\cell$ that they generate is presentable, though we do not know if the spheres are $\omega$-compact (this is true after stabilising by \cite[Proposition~8.5]{lawsonFilteredSpacesFiltered2024}).

	\item Viewing $\Fil \mathcal S_*^\conn$ as a $\Fil \mathcal S$-module, we may by naturality of $\alpha$ write $\nu = \gamma^\dagger \circ \alpha$. This emphasises that $\nu$ is the successor of $\gamma$. We sometimes abuse notation by also writing $\nu = \gamma^\dagger$: that is, $\nu$ depends only on $X^\dagger \in (\Fil \mathcal S_*^\conn)^\dagger$, not on $X$ itself.
	
	\item Unlike the protosynthetic case, we don't know if $X^\dagger \{\lambda\}$ deloops in general to an object $X^\dagger/\lambda$; similarly, we know a priori only of a fibre sequence
		\[ X^{\dagger}\{\lambda\} \to X^\dagger[-1] \xrightarrow{\lambda} X^\dagger. \] 
	We abuse notation by writing $\pi_{s,a} X/\lambda \coloneqq \pi_{s-1,a} X^\dagger \{\lambda\}$ for the homotopy groups of the purported delooping, at least when $s \geq 1$, so as to avoid introducing a further needless indexing complication.
\end{enumerate}
\end{remark}

\begin{remark} \label{rem: shift of nu}
Combining the definitions of $\nu$ and $[+1]$ on $\Syn$, we obtain
	\[ \nu(X)[+1] \simeq \gamma(X)^\dagger[+1] \simeq \gamma(X)[\cdot p]^\dagger \simeq \gamma(X[\cdot p])^\dagger \simeq \nu(X [\cdot p]). \label{eqn: shift of nu} \numberthis \]
Moreover, using \cref{app: successor and colimits} we compute that
	\[ \nu(\Sigma X) = \gamma(\Sigma X)^\dagger \simeq (\Sigma \gamma X)^\dagger \simeq \Sigma \nu(X)[+1]. \]
\end{remark}

\begin{defn}	
	The adjunction $\Sigma \dashv \Omega$ on $\PSyn$ induces an adjunction on its successor $\Syn$ that we denote by $\Sigma^\dagger \dashv \Omega^\dagger$. Explicitly, if $\Sigma$ denotes the categorical suspension on $\Syn$ then $\Sigma^\dagger = \Sigma(-)[+1]$ by \cref{app: successor and colimits}.
\end{defn}

\begin{warning}
	We emphasise that $\Sigma^\dagger$ is the functor denoted $\Sigma$ in \cite[\S9.2]{lawsonFilteredSpacesFiltered2024}, which is \emph{not} the categorical suspension on the successor. Lawson denotes the latter by a doubled $\Sigma$, while it is $\Sigma^{1,-1}$ in the notation of \cite{nigtevechtIntroductionFilteredSynthetic2025}.
\end{warning}


\begin{remark}
The category $\Syn$ should be seen as an `$E_2$-page' deformation, and so it makes sense at this point to reindex spheres to reflect this. This reindexing reflects the fact that the spheres $\sphere{s,f}$ in filtered spaces are indexed so that $\pi_{s,f}$ is the group of permanent cycles in bidegree $(s,f)$ of an $E_1$-page (with differential induced by $\tau$), while the spheres $\sphere{s,a}_\syn$ in synthetic spaces should corepresent the permanent cycles in the $(s,a)$-cell in an $E_2$-page. To view the $d^1$-differential on $\Dec X$ as a $d^2$-differential, we must apply the shear
	\[ \left( \begin{array}{cc}
		1 & 0 \\
		-1 & 1
	\end{array} \right) \in \mathrm{GL}_2(\Z) \]
to the indexing on the $E_1$-page, i.e. write $E_2^{s,*}(X) = E_1^{s,*-s}(\Dec X)$; see for example the discussion in \cite[\S 4.3.1]{nigtevechtIntroductionFilteredSynthetic2025}. We further reindex the $E_2$-page by contracting the filtration according to $f = p^a$; this will be achieved by using the multiplicative enrichment over $\Fil \mathcal S$, in light of \cref{rem: shift of nu}.
\end{remark}

\begin{defn}[Synthetic grading] \label{rem: synthetic spheres}
We write
	\[ \sphere{s,a}_\syn \coloneqq \nu(\sphere{s})[+a] \qandq \pi_{s,a}^\syn X^\dagger \coloneqq \pi_0 \Map(\sphere{s,a}_\syn, X^\dagger). \label{eqn: synthetic grading} \numberthis \]
Stably, this agrees with the convention that $\Sphere^{s,a}_\syn \coloneqq \Sigma^{-a}\nu(\Sigma^{s+a}\Sphere)$ as taken for example in \cite[Definition~4.13]{nigtevechtIntroductionFilteredSynthetic2025}: indeed, both identify with $\Sigma^s \nu(\Sphere)[+s+a]$. Note therefore that
	\[\sphere{s,a}_\syn = \gamma(\sphere{s})^\dagger[+a] \simeq \gamma(\sphere{s})[\cdot p^a]^\dagger \simeq \nu(\sphere{s}\langle p^a \rangle) . \label{eqn: synthetic spheres as nu of spheres} \numberthis \]
Since $\Sigma \sphere{s,a}_\syn = \sphere{s+1,a-1}_\syn$, we will write $\pi^\syn_{s,a} X^\dagger/\lambda \coloneqq \pi^\syn_{s-1, a+1} X^\dagger\{\lambda\}$.
\end{defn}

In fact, these homotopy groups recover the $E^2$-page of the (R)LCSSS, reindexed as in \cite{bousfieldModpLowerCentral1966} to match the Adams spectral sequence:

\begin{lem} \label{lem: E1 page of synthetic spaces}
Write $E^1_{s,a}(X)_\times \coloneqq \pi_{s, p^{a}} X/\tau_\times$, and $d^1_\times \colon E^1_{s,a}(X)_\times \to E^1_{s-1,a+1}(X)_\times$ for the map on homotopy groups induced by the composite 
	\[ \Omega X/\tau_\times \to X[/p] \to X/\tau_\times[/p]. \]
There is a canonical isomorphism
	\[ \pi_{s,a}^\syn X^\dagger/\lambda \cong H^{-s}(E^1_{-\bullet,a+s+\bullet}(X)_\times, d^1_\times), \label{eqn: homotopy groups of nu X} \numberthis \]
\end{lem}

\begin{proof}
Since $\enrMap(\sphere{s-1,a+1}_\syn,-)$ preserves limits, we have that
	\[ \enrMap(\sphere{s-1,a+1}_\syn, X^\dagger\{\lambda\})\simeq \enrMap(\gamma(\sphere{s-1} \langle p^{a+1}\rangle)^\dagger, X^\dagger)\{\tau\}. \]
There are moreover canonical equivalences
\begin{align*}
	\enrMap(\gamma(\sphere{s-1} \langle p^{a+1}\rangle)^\dagger, X^\dagger) &\simeq \dec \left(\enrMap(\gamma(\sphere{s-1} \langle p^{a+1}\rangle), X)\right) \\
	&\simeq \dec \left( [\log_p](\Omega^{s-1} X[/p^{a+1}]) \right) \\
	&\simeq \dec \left(\Omega^{s-1}[\log_p](X[/p^{a+1}]) \right) \\
	&\simeq \Omega^{s-1} \dec \left( [\log_p](X[/p^{a+s}]) \right) 
\end{align*}
We have omitted forgetful functors for legibility. For the second equivalence, recall that we use the multiplicative action $\Daym$ in the definition of $\Syn$ so that the filtered space $\enrMap(\gamma \sphere{s-1},X)$ identifies with $[\log_p](\Omega^{s-1} X)$ (\cref{rem: mult enrichment}). Invoking \cref{app: E1 page of Dec} we compute that
\begin{align*}
	\pi^\syn_{s,a} X^\dagger/\lambda &= \pi_{s,0} \left[\dec \left([\log_p](X[/p^{a+s}])\right) \right]/\tau \\
	&\cong H^{-s}(\pi_{-\bullet, \bullet} [\log_p](X[/p^{a+s}])/\tau ,d^1) \\
	&\cong H^{-s}(\pi_{-\bullet, p^{a+s+\bullet}} X/\tau_\times,d^1_\times). \qedhere
\end{align*}
\end{proof}



\begin{notation}
Henceforth, we write $E^2_{s,a}(X)$ for the logarithmically reindexed $E^2$-page, so for example
	\[ E^2_{s,a}(\nu \sphere{b}) = \pi_{s,a}^\syn \nu(\sphere{b})/\lambda = H^{-s}(\Lambda^b_{-\bullet, p^{a+s+\bullet}}). \]
\end{notation}

\begin{remark}[Spiral sequence]
Given $X = Y^\dagger \in \Syn$, the fibre sequence
	\[ X\{\lambda\} \to X[-1] \xrightarrow{\lambda} X \]
induces a spiral exact sequence on homotopy groups, taking the form
	\[ \cdots \to \pi^\syn_{s,a-1} X \xrightarrow{\lambda} \pi^\syn_{s,a} X \to E^2_{s,a}(X) \to \cdots \]
With this in hand we again have an `omnibus theorem'; we restate it for convenience, since the indexing has changed:
\end{remark}

\begin{thm} \label{lem: synthetic omnibus}
Let $X$ be a synthetic space. We consider the map $\pi^\syn_{s,a} X \to \pi^\syn_{s,a} X/\lambda = E^2_{s,a}(X)$.
\begin{enumerate}
    \item  Fix $x \in E^2_{s,a}(X)_\times$. For any $2 \leq r \leq \infty$, the following are equivalent:
        \begin{enumerate}
            \item $x$ is a $t$-cycle for all $t < r$,
            
            \item $x$ lifts to $\pi_{s,a}^\syn X/\lambda^{r-1}$.
        \end{enumerate}

 \item Suppose that $x$ satisfies the equivalent conditions of $(1)$. The following are equivalent:
    \begin{enumerate}
        \item $x$ is the target of a $d^t$ differential for some $t < r$,

        \item $x$ admits a lift $\widetilde x \in \pi_{s,a} X/\lambda^{r-1}$ with $\lambda^{t-1} \widetilde x = 0$.
    \end{enumerate}
    In particular, $x$ survives to $E^{r}$ if and only if $\lambda^{r-2} \widetilde x$ is nonzero for \emph{every} lift.
    
    \item If $x$ survives to $E^\infty$, then:
    	\begin{enumerate}
		\item Any lift $\widetilde x$ is sent under $\pi_{s,a} X \to \pi_{s} \lambda^{-1} X$ to an element detected by $x$.

		\item Conversely, if $\alpha \in \pi_{s} \lambda^{-1} X $ is detected by $x$, we may choose a lift $\widetilde x$ mapping to $\alpha$.
	\end{enumerate}
 

    \item Under convergence hypotheses, the groups $\pi_{*,*} X$ are topologically generated by any suitable choice of lifts $\widetilde x$ for every $x \in Z^\infty_{*,*}(X)$.
\end{enumerate}
\end{thm}

\subsubsection{Stabilisation} 
\label{sec:stab}
Stabilising $\PSyn$ gives a category that is an `$E^1$-page' version of Pstr\k agowski's synthetic spectra. After passing to successors, we give a coarse comparison between the two, on which we elaborate in \cite{morKoszulDualityProtosynthetic2026}.


\begin{defn}
The category of \define{protosynthetic spectra} is defined to be
	\[ \PSyn \Sp \coloneqq \Sp(\PSyn^{\Daym}[[\cdot p]^{-1}]) \in \LMod_{\Fil \Sp}({\Pr}^L). \] 
We also write
	\( \gamma \coloneqq \Sp(\gamma) : \Fil \Sp \to \PSyn \Sp \), 
so that the following square commutes canonically:
\[\begin{tikzcd}
	{\Fil \mathcal S_*^{\conn}} & {\Fil \Sp} \\
	{\PSyn [[\cdot p]^{-1}]} & {\PSyn \Sp}
	\arrow["{\Sigma^{\infty}}", from=1-1, to=1-2]
	\arrow["\gamma"', from=1-1, to=2-1]
	\arrow["{\gamma}", from=1-2, to=2-2]
	\arrow["{\Sigma^{\infty}}"', from=2-1, to=2-2]
\end{tikzcd} \label{fig: protosynthetic stabilisation square} \numberthis \]
We denote by $\K \in \Alg(\Fil \Sp^\cnv)$ the object $\enrEnd(\gamma \Sphere)$. We think of $\K$ as a spectrum-level Koszul resolution of $\Sphere$: for example, we may compute as in \cref{lem: E1 page of synthetic spaces} that
	\[ \pi_{*,*} \K/\tau = [\log_p](\Lambda) \]
is a logarithmic rescaling of the lambda algebra.

We also define the category
	\[ \Syn_k \Sp \coloneqq (\PSyn_k \Sp)^{\dagger}. \]
We will not use this category in the rest of the document, but include a comparison to Pstr\k agowski's category since this may be of interest.
\end{defn}

\begin{remark}
The induced adjunction
	\[ \gamma : \Fil \Sp \rightleftarrows \PSyn \Sp : \forget \]
is monadic and algebraic, by \cref{lem: basechange of algebraic adjunctions}. Since $\gamma$ is also $\Fil \Sp$-linear (with respect to the \emph{multiplicative} actions on source and target), we deduce an equivalence between $\LMod_\K(\Fil \Sp)$ and the full subcategory of $\PSyn \Sp$ spanned by objects whose associated graded is concentrated in degrees $f = p^a$. Note that $\K$ does not generate $\PSyn$ (even in the $\Fil \Sp$-linear sense) since $\Sphere$ does not generate $\Fil^{\Daym} \Sp$, so that this restriction is necessary. Nonetheless, the objects $\enrEnd(\gamma \Sphere^{0,i})$ are all equivalent to $\K$, and do jointly generate $\PSyn \Sp$. As such, identifying $\K$ gives us a relatively precise description of $\PSyn \Sp$.

On the other hand, the passage to the successor category $\Syn$ already incorporates this restriction, so that the statement at $E^2$-level, which we defer to \cite{morKoszulDualityProtosynthetic2026}, is a little cleaner.
\end{remark}

We next give a first indication of the relationship between the category $\Syn \Sp$ defined above and Pstr\k agowski's synthetic spectra, contenting ourselves with an comparison at the level of generators. The following is a modern interpretation of the main result of \cite{bousfieldModpLowerCentral1966}; in the statement (and only there) we write $\nu_{\F_p}$ for the underlying filtered spectrum of Pstr\k agowski's synthetic analogue.

\begin{prop} \label{lem: decalage of Gamma}
When $k = \F_p$ there is an equivalence
    \( \Dec (\K)^\wedge_\tau \simeq \nu_{\F_p} (\Sphere)^\wedge_\tau \)
in $\Alg(\Fil \Sp)$, which may be chosen so as to induce Priddy's isomorphism
    \[ \pi_{*,*} \Dec (\K)/\tau = H_{*,*} \Lambda_\times \cong \Ext^{*,*}_{\steenrod_*}(\F_p, \F_p). \]
\end{prop}

For the proof, recall Miller's construction of Adams resolutions, as in \cite[Construction~3.14]{patchkoriaAdamsSpectralSequences2026}.

\begin{lem}
Let $\mathcal E$ be an epimorphism class and $X, Y$ be $\mathcal E$-Adams towers. Then restricting to degree zero gives a surjection
    \[ \pi_0 \Map_{\Fil_{\geq 0} \mathcal C} (X, Y) \to \pi_0 \Map_{\mathcal C}(X(0),Y(0)). \]
\end{lem}

\begin{proof}
Inductively define $f_{n+1}$ in $h\mathcal C$ as a map on cofibres as below:
\[\begin{tikzcd}[column sep = small]
	{X(n)} & {I(n)} & {X(n+1)} \\
	{Y(n)} & {J(n)} & {Y(n+1)}
	\arrow[from=1-1, to=1-2]
	\arrow[from=1-1, to=2-1, "f_n"']
	\arrow[from=1-2, to=1-3]
	\arrow[from=1-2, to=2-2, "g_n"]
	\arrow[from=1-3, to=2-3, "f_{n+1}"]
	\arrow[from=2-1, to=2-2]
	\arrow[from=2-2, to=2-3]
\end{tikzcd}\]
Here $g_n$ exists since $X(n) \to I(n)$ is $\mathcal E$-monic and $J(n)$ is $\mathcal E$-injective.
\end{proof}

\begin{remark} \label{rem: resolutions are not unique}
The lift of a map $X(0) \to Y(0)$ to $X \to Y$ provided above is rarely unique, even in the homotopy category. Compare the classical fact that injective resolutions are unique up to non-canonical isomorphism, but this indeterminancy vanishes in the derived category since there is a canonical inclusion of $\mathcal A$ as the heart of $\mathcal D_{\geq 0}(\mathcal A)$. To prove the same statement at the level of Adams resolutions one would have to consider the Dwyer-Kan localisation of filtered spectra at `quasi-isomorphisms'. This seems to be related (under Dold-Kan) to the $E^2$-model structure of Blanc-Dwyer-Stover, see also \cite{mazel-geeGoerssHopkinsObstruction2024}. We omit this, since it would take us too far off course.
\end{remark}


\begin{proof}[Proof. (\cref{lem: decalage of Gamma})]
We claim that it suffices to check that $\K$ is an $\F_p$-Adams resolution of $\Sphere$: given any other Adams resolution $X$, we may lift the identity morphism $\Sphere \to \Sphere$ to a map of filtered spectra $f \colon \K \to X$. Observe that $\Dec f$ is necessarily an equivalence:
\begin{enumerate}
    \item it induces the identity map
        \[ \tau^{-1} \Dec \K = \Sphere \to \tau^{-1}\Dec X = \Sphere, \]
    
    \item it induces an isomorphism
        \[ \pi_{*,*}(\Dec \K)/\tau \to \pi_{*,*} (\Dec X)/\tau. \]
    Indeed, under the isomorphism $\pi_{*,*} (\Dec X)/\lambda \cong \Ext^{*,*}_{\steenrod_*}(\F_p, \F_p)$ this identifies with the identity map on $\Ext_{\steenrod_*}^{*,*}(\F_p, \F_p)$ (since it depends functorially on $X$).
\end{enumerate}
Take $X = T(\Sphere) \in \Fil \Sp$ to be the standard Adams filtration in the form described in \cite[\S2.1]{mathew-naumann-noel}, so $T_n(\Sphere) = I^{\otimes n}$ with $I = \ker(\Sphere \to \F_p)$. This is an Adams tower in the sense above, so we obtain the first equivalence in
    \[ \Dec(\K)^\wedge_\tau \simeq \Dec(T(\Sphere))^\wedge_\tau \simeq (\nu \Sphere)^\wedge_\tau. \] 
The second equivalence is \cite[Proposition~C.22]{burklundGaloisReconstructionArtin2026} (see also \cite[Remark~4.64]{pstragowskiSyntheticSpectraCellular2023} for similar construction); see for example \cite[Proposition~2.77]{nigtevechtIntroductionFilteredSynthetic2025} for an identification of the d\'ecalage functor of the tot-tower with Levine's cosimplicial d\'ecalage, which is the functor $\Sh(\tau_{\geq \bullet}; E)$ appearing in \opcit.

It remains to show that $\K$ is indeed an Adams tower. To this end, write $I^\bullet$ for the image of $\K$ under Ariotta's equivalence $\widehat{\Fil} \mathcal C \simeq \Ch(\mathcal C)$ \cite{ariottaCoherentCochainComplexes2021}; we will use the description of $\Lambda_\times$ from \cite{bousfieldModpLowerCentral1966}, which we reprove in our language in \cref{lem: admissible basis} (independently of the results of this section). We must check that:
\begin{enumerate}
    \item each $I(n)$ is $\F_p$-injective, i.e. $H_*(I(n); \F_p)$ is an injective comodule over $\steenrod$. For this, note that each $I(n)$ is an $\F_p$-module, so that $H_*(I(n); \F_p) = V(n) \otimes \steenrod$ is cofree.
    
    \item Each map $\K(n) \to \K(n-1)$ induces the zero map on homology. Equivalently, we must show that $H_*(I^\bullet; \F_p)$ is acyclic in every degree. However, $H_*(I^\bullet; \F_p) = \pi_* (\K/\tau \otimes \F_p) \cong \Lambda \otimes_{\F_p} \steenrod$ via the identifications in \cite[\S7]{priddyKoszulResolutions1970}, \cite[\S7]{bousfieldModpLowerCentral1966}; the latter is is acyclic since $\Lambda$ is the Koszul resolution of $\steenrod$ in the sense of \opcit. \qedhere
\end{enumerate}
\end{proof}

\begin{remark}
Since both $\Dec(\K)$ and $\nu \Sphere$ give $\Sphere$ on inverting $\tau$, we expect that there is in fact an equivalence
	\[ \Dec(\K) \simeq \nu \Sphere \]
before completion. We would also be interested in a less computational proof, perhaps using Koszul duality for $\sLie$ (and its lift to $\PSyn$).
\end{remark}


\begin{remark}
When $k = \F_p$, the category $\Syn_k \Sp$ is in fact equivalent to Pstr\k{a}gowski's category $\Syn_{\F_p} \Sp$ of $\F_p$-synthetic spectra: this may be proven essentially as in \cite[Theorem~11.1]{lawsonFilteredSpacesFiltered2024}, arguing with the Koszul resolution in place of the cobar resolution. This gives an alternative to the definition of $\Z$-synthetic spectra given in \cite{burklundQuiversAdamsSpectral2025}, though we do not know how the two compare.

Moreover, the adjunction $\Sigma^{\infty-1} \dashv \Omega^{\infty-1}$ at protosynthetic level gives rise to an adjunction
	\[ \Sigma^{\infty-1, \dagger} : \Syn_k \rightleftarrows \Syn_k \Sp \simeq \Syn_{\F_p} \Sp : \Omega^{\infty-1, \dagger} \]
This adjunction is not comonadic, but is quite close to being so; the failure of monadicity may be measured by an adjunction relating $\Syn_k$ to the synthetic spaces of \cite{balderramaUnstableSyntheticDeformations2026Malcev}, in particular giving an EHP sequence in that category that recovers the EHP sequence at the level of unstable $\steenrod$-coalgebras. We expect that this adjunction restricts to an equivalence on Bousfield and Curtis' category of `nice' spaces \cite{bousfieldSpectralSequenceHomotopy1970}, and we investigate this question in upcoming work.
\end{remark}

%% file: Sections/EHP.tex

In this section, we finally construct the synthetic EHP sequence
    \[ \Omega^\dagger \nu \sphere{b-1} \to \Omega^{\dagger,2} \nu \sphere b \to \Omega^{\dagger,2} \nu \sphere{2b-1}[+1] \]
We divide this into two parts:
\begin{enumerate}
    \item In \cref{sec: James Hopf invariants}, we define \define{protosynthetic Hilton-Hopf invariants}: these are natural transformations
       \[ h_\psyn : \Omega \gamma \Sigma \to \Omega \gamma \Sigma \Pow_{\Daya}^p \]
    of functors $\Fil_{\geq 1} \mathcal S_* \to \Fil_{\geq 1} \mathcal S_*$, where $\Pow_{\Daya}^p \coloneqq (-)^{\Daya p}$. By construction, it will be clear that these generalise to the classical Hilton-Hopf invariants. On passage to successors, they give rise to the \define{synthetic Hilton-Hopf invariants}
        \[ \Omega^\dagger \nu \Sigma \to \Omega^\dagger \nu \Sigma \Pow_{\Daya}^p. \]
    \item In \cref{sec: protosynthetic EHP}, we specialise to the case $k = \F_2$. We prove that for any $b \geq 2$, the sequence
        \[ \gamma \sphere{b-1} \xrightarrow{e} \Omega \gamma \sphere b \xrightarrow{h} \Omega \gamma \sphere{2b-1}[\cdot 2] \label{eqn: protosynthetic EHP section intro} \numberthis \]
    is $2$-locally fibre. Since $\tau^{-1} h_\psyn = h_\cl$ is the classical Hilton-Hopf invariant (and hence fits in an EHP sequence), this amounts to proving the same for $h_\alg \coloneqq h_\psyn/\tau$. In fact, we prove that the sequence of Lie algebras
        \[ \gamma \sphere{b-1}/\tau \xrightarrow{e} \Omega \gamma \sphere b/\tau \xrightarrow{h} \Omega \gamma \sphere{2b-1}[\cdot 2]/\tau \]
    is \emph{split} exact, which allows us to deduce that \cref{eqn: protosynthetic EHP section intro} remains fibre after passing to successors (at least up to looping once more). This was proven in \cite{bousfieldModpLowerCentral1966}, and we take the opportunity to provide a more conceptual proof. A more-or-less immediate consequence is the computation of the admissible basis for $\Lambda$, as in \opcit.
\end{enumerate}

Finally, in \cref{sec: synthetic EHP} we spell out the precise relations between the EHPSS, SEHPSS and AEHPSS. These allow us to apply the $C\tau$-formalism to computations of the EHPSS, which we do in \cite{morSyntheticSuspensionSequence2026}.

\subsection{Hilton-Hopf invariants} \label{sec: James Hopf invariants}
In this section, we construct Hilton-Hopf invariants internally to the protosynthetic category. Our desired properties for these maps are as follows:
\begin{itemize}
    \item they should generalise to the classical Hilton-Hopf invariants: $\tau^{-1} h_\psyn = h_\cl$,
    \item applied to spheres, they should specialise to the algebraic Hilton-Hopf constructed by Curtis in \cite[\S11]{curtisSimplicialHomotopyTheory1971}: these are maps $\Lambda^b \to \Lambda^{2b-1}$, defined explicitly on the admissible basis.
\end{itemize}
Since both the topological and the algebraic Hilton-Hopf invariants fit in EHP sequences, the same will then be true for $h_\psyn$.

In fact, we do not carry out this approach directly: while it is straightforward forward to define maps $h_\psyn$ with the correct generalisation, it seems tricky to identify these a priori with Curtis' maps on the special fibre. Our approach will instead be to show that the natural definition of $h_\psyn$ fits in a split exact sequence on the special fibre, deducing its action on homotopy groups as a consequence.

\subsubsection{Protosynthetic Hilton-Hopf invariants}
We begin by defining the maps $h_\psyn$.

\begin{remark}
We will define the synthetic Hilton-Hopf invariants using the basic Hilton-Milnor splitting proven in \cref{lem: HM in NSer}. This is also our reason to prefer the Hilton-Hopf invariants to the James-Hopf invariants, whose interaction with the lower central series filtration is less transparent. As such, we adopt the notation of \cref{sec: HM} without further mention.
\end{remark}

\begin{remark}
For an exposition of the EHP sequence via the classical Hilton-Hopf invariants, see \cite[\S11.4]{curtisSimplicialHomotopyTheory1971} or \cite[\S4.3-4 and 5.3]{neisendorferAlgebraicMethodsUnstable2010}.
\end{remark}

\begin{notation}
\begin{enumerate}
    \item For $k \geq 1$, we write $\Pow^k_{\Daya} \coloneqq (-)^{\Daya k} \colon \Fil_{\geq 1} \mathcal S_* \to \Fil_{\geq 1} \mathcal S_*$ for the $k$th power functor induced by the additive Day convolution structure.
    \item Given (possibly filtered) groups $G,G'$, we write $G \rightsquigarrow G'$ for a map between the underlying (filtered) sets. We similarly denote a map between loop-spaces that is not a loop map, or a linear map between shifted Lie algebras.
\end{enumerate}
\end{notation}

\begin{constr}[Protosynthetic Hilton-Hopf invariants]
For every prime $p$, we define a \define{protosynthetic Hilton-Hopf invariant}, which is a natural transformation
    \[ h_\psyn = h^p_{\psyn} : \Omega \gamma \Sigma \rightsquigarrow \Omega \gamma \Sigma \Pow^{p}_{\Daya}. \label{eqn: synthetic JH maps} \numberthis \]
We will define $h_\psyn^p$ by Kan extending a natural map of filtered sets
    \[ h : \nser \rightsquigarrow \nser \Pow_{\Daya}^p \]
defined on the generators, where we recall that $\nser$ denotes the left adjoint 
    \[ \gamma \circ \grp \colon \Fil_{\geq 1} \Set_* \to \NSer \] 
and hence $\Lder(\nser) = \gamma \Sigma$. Since both source and target in \cref{eqn: synthetic JH maps} are composites of functors that preserve sifted colimits, we obtain the desired transformation on passing to derived functors.

To proceed, we use the filtered Hilton-Milnor splitting (\cref{lem: HM in NSer}). Recall that this is a split exact sequence
    \[ 0 \to \nser(T \vee (T \Daya \fmon S))^\wedge \xrightarrow{\hilt} \nser(S \vee T) \xrightleftarrows{p_S}{i_S} \nser S \to 0, \]
and we fix a set-theoretic splitting $s$ to $\hilt$. For concreteness, we set
    \[ s(x) = e_S(x)^{-1} x \in \ker p_S \cong \nser(T \vee (T \Daya \fmon S))^\wedge. \]
Here $e_S$ is the idempotent that splits off $\nser S$. This splitting is natural in $S$ and $T$, since the maps $i_S$ and $p_S$ are so. We also have an inclusion of filtered sets $j_{p-1} \colon T \Daya S^{\Daya p-1} \to T \Daya \fmon S$, with natural retract $q_{p-1}$. Applying $\nser$, we obtain
    \[ \nser (T \Daya S^{\Daya p-1}) \xrightleftarrows{j_{p-1}}{q_{p-1}} \nser(T \Daya \fmon S)^\wedge \]
using completeness of $\nser(T \Daya S^{\Daya p-1})$ for finite $S$ and $T$. Finally, we define $h_\psyn = h^p_\psyn$ as the composite
    \[ \nser T \xrightarrow{\nabla} \nser(T \vee T) \stackrel{s}{\rightsquigarrow} \nser(T \Daya \fmon T)^\wedge \xrightarrow{q_{p-1}} \nser(T^{\Daya p}), \numberthis \label{eqn: filtered JH map} \]
where $\nabla$ classifies the group operation: that is, $\nabla$ is the group homomorphism defined on generators by $t \mapsto t_1 t_2$, with $t_i = t$ in the $i$th copy of $T$.
\end{constr}

\begin{remark}
Explicitly, $h$ acts on $x \in \nser(T')$ as follows: write $\nabla (x)$ as a word in the letters $t_2$ and $(\cdots((t_2,t_{1,1}),\cdots),t_{1,k})$ with each $t_2$ a letter in the second copy of $T$, and each $t_{1,j}$ in the first. Finally, record only the subword 
    \[ \prod_I ((\cdots(t_2, t_{1,1}),\cdots),t_{1,p-1})^{n_I} \]
on brackets of length $p$ (indexed over $I \in T^p$), sending this to
    \[ h(x) = \prod_{I} (t_2 \wedge t_{1,1} \wedge \cdots \wedge t_{1,p-1})^{n_I} \in \nser(T \Daya T^{\Daya p-1}) = \nser(T^{\Daya p}). \]
\end{remark}

\begin{ex} \label{ex: h circ 0 is null}
If $t \in T$, then
    \[ s\nabla(t) = t_1^{-1} t_1 t_2 = t_2, \]
so $h(t) = 1$: that is, the composite
    \[ T \to \nser T \xrightarrow{h^p} \nser(T^{\Daya p}) \]
is zero. Passing to derived functors, we obtain a canonical nullhomotopy of the composite
    \[ \id \xrightarrow{u} \Omega \gamma \Sigma \to \Omega \gamma \Sigma \Pow^p_{\Daya}. \]
\end{ex}

\begin{ex}
Suppose that $p = 2$, and take $x = t^2$ for some $t \in T$. Then
    \[ s\nabla(t^2) = t_1^{-2} (t_1 t_2)^2 = t_2 (t_1,t_2) t_2, \]
so that $h(t^2) = t \wedge t \in \nser(T^{\Daya 2})$. Had we taken instead the splitting $s(x) = xe_1(x)^{-1}$, we would obtain instead
    \[ s \nabla(t^2) = (t_1 t_2)^2 t_1^{-2} = t_2 (t_2, t_1^{-1}) t_2 (t_2, t_1^{-1})^{-1} ((t_2, t_1^{-1}), t_1^{-1}) \equiv t_2 (t_2, t_1)^{-1} t_2 (t_2, t_1)^{-2}, \]
the final equivalence modulo commutators of length at least three. Thus we'd obtain instead $h_2(t^2) = (t \wedge t)^{-3}$; this choice is inconsequential, but noncanonical.
\end{ex}

\begin{lem} \label{lem: synthetic JH maps compatible with top JH}
The protosynthetic Hilton-Hopf invariants generalise to the the classical maps: there is a canonical homotopy
    \[ \tau^{-1} h^p_\psyn \simeq h^p_\cl : \Omega \Sigma \rightsquigarrow \Omega \Sigma \Pow_{\Daya}^p \label{eqn: tau-1 of synthetic Hilton-Hopf} \numberthis \]
in $\Fun(\Delta^1 \times \mathcal S_*, \mathcal S_*)$.
\end{lem}

\begin{proof}
To see that this agrees with the topological Hilton-Hopf invariant, it is enough to check that each of the component maps agrees with its unfiltered counterpart. For $s$ this follows the formula given above and the classical definition of the Hilton-Hopf invariants (constucted for example in \cite{neisendorferAlgebraicMethodsUnstable2010}, with the same indeterminacy in the choice of splitting). The other maps are induced by maps of filtered sets, and so agree by construction with their classical analogues.
\end{proof}


\begin{remark}
To obtain the protosynthetic EHP sequence, we will need a more refined understanding of the interaction of $h_\psyn$ with filtration. While it is difficult to give a general formula, note that when $T$ is concentrated in a single degree (i.e., $T = T'\langle n \rangle$ for some $n$), we have
    \( T^{\Daya k} \cong T^{\wedge k}[\cdot k], \)
and so
    \[ \gamma(T^{\Daya k}) \simeq \gamma(T^{\wedge k})[\cdot k] . \]
By taking colimits, the same is true for any $X$ concentrated in a single weight: that is, if $X = Y \langle n \rangle$ then
    \[ h_\psyn : \Omega \gamma \Sigma Y\langle n \rangle \rightsquigarrow \Omega \gamma(\Sigma Y^{\wedge p} \langle n \rangle)[\cdot p] = \Omega \gamma(\Sigma Y^{\wedge p} \langle np \rangle). \]
For example, we obtain $h_\psyn \colon \Omega \gamma(\sphere{b}) \rightsquigarrow \Omega \gamma(\sphere{p(b-1)+1})[\cdot p]$.
\end{remark}

\subsubsection{Lie algebraic Hilton-Hopf invariants}
In preparation for the proof of the protosynthetic EHP sequence in \cref{sec: protosynthetic EHP}, we investigate the specialisation of $h_\psyn$.

\begin{defn}
Write $h^p_\alg \coloneqq h^p_\psyn/\tau$. In light of the equivalence $\gamma/\tau \simeq \sLie C_*$, this is a natural transformation
    \[ h^p_\alg : \Omega \slie \widetilde C_* (\gr \Sigma; k) \to \Omega \slie \widetilde C_* (\gr \Sigma \Pow_{\Daya}^p;k). \] 
in $\Gr_{\geq 1} \Mod_k^\conn$. 
\end{defn}

\begin{remark}
We will mostly restrict attention to spheres; recall that we write $\Lsphere{b} = \Lsphere{b}_k \coloneqq \slie(\Sigma^b k \langle 1 \rangle)$. Then the algebraic Hilton-Hopf invariant is a map
    \[ h = h^p_\alg \colon \Omega \Lsphere{b} \rightsquigarrow \Omega \Lsphere{p(b-1)+1}[\cdot p]. \] 
For example, when $p = 2$ we obtain on homotopy an algebraic Hopf invariant
    \[ h \colon \Lambda^b_{s, f} \to \Lambda^{2b-1}_{s,\lfloor f/2 \rfloor}. \]
We prove in \cref{lem: admissible basis} that this agrees with Curtis' algebraic Hopf invariant.
\end{remark}

\begin{remark}
Recall that multiplication on N-series specialises to addition on Lie algebras, so that the splitting $s$ specialises to the splitting
    \[ \lie(V \oplus V) \xrightarrow{s} \ker \pi_1 \cong \lie(V \oplus (V \Daya \tensnu V)) \]
sending $x \mapsto x - e_1(x)$, where $e_1$ is the idempotent splitting off the first copy of $V$. Using this, we obtain a more explicit description of $h_\alg$: it is given on generators by the composite map
    \[ \rlie(V) \xrightarrow{\nabla} \rlie(V \oplus V) \xrightarrow{s} \rlie(V \oplus (V \Daya \tensnu V)) \xrightarrow{q_{p-1}} \rlie(V \Daya V^{\Daya p -1}) \]
of graded abelian groups. Here $\nabla$ is the map of (restricted) Lie algebras defined on generators $x \in V$ by $x \mapsto x_1 + x_2$ with $x_i = x$ in the $i$th copy of $V$. Informally, $h_\alg$ sends $x$ to the $[\dots[[V_2,V_1],\dots],V_1]$-component of $\nabla(x) - e_1(\nabla(x))$.
\end{remark}

\begin{ex} \label{ex: Hopf invariant one bracket computation}
Since $\nabla$ is a map of restricted Lie algebras, we obtain when $k = \F_2$ and $x, y \in V$ that
    \[ \nabla([x,y]) = [x_1 + x_2, y_1 + y_2]. \]
Thus on generators $\rlie V$ we deduce the formula
    \[ h_\alg([x,y]) = q_1([x_1, y_2] + [x_2, y_1] + [x_2, y_2]) = x \otimes y + y \otimes x \in \rlie(V \Daya V). \]
\end{ex}

\begin{ex} \label{ex: Hopf invariant one computation}
If $k = \F_p$ then $\nabla$ is a map of restricted Lie algebras. Thus for $x \in V$ we obtain
    \[ \nabla(\xi(x)) = \xi(x_1 + x_2) \qandq s \circ \nabla(x) = \xi(x_1 + x_2) - \xi(x_1) = \xi(x_2) + \Lambda_p(x_1,x_2). \]
For example, when $p = 2$ we have
    \[ \Lambda_2(a,b) \coloneqq (a + b)^2 - a^2 - b^2 = [a,b], \]
and hence obtain on generators $\rlie V$ the formula
    \[ h_\alg(\xi(x)) = q_1(x_2^2 + [x_2,x_1]) = x \otimes x \in \rlie(V \Daya V). \]
More generally, it is classical \cite{jacobsonRestrictedLieAlgebras1941} that
    \[ \Lambda_p(a,b) = \sum_{i=1}^{p} P_i(a,b), \]
with $iP_i(a,b)$ the coefficient of $t^{i-1}$ in $\ad(a + tb)^{p-1}(b)$. Thus $P_1(a,b) = \ad(a)^{\circ p}(b) = [[\dots[b,a],\dots],a]$, and
    \[ h_\alg(\xi(x)) = q_{p-1}(P_1(x_1, x_2)) = x^{\otimes p} \in \rlie(V^{\Daya p}). \]
\end{ex}

We now construct an interesting family of maps in $\sLie$, which we shall use to prove the synthetic EHP sequence. For simplicity, we restrict at this point to $p=2$.

\begin{constr}[Algebraic Hopf maps]
For every $b \geq 0$, we recall that there is an \define{algebraic Hopf map}
    \[ \lambda_{b} : \Lsphere{2b+1}_{\F_2}[\cdot 2] \to \Lsphere{b+1}_{\F_2}, \]
as defined in \cite{bousfieldModpLowerCentral1966} (though note the shift). We will explicate their construction following \cite{dwyerHomotopyOperationsSimplicial1980}, since this will be useful in \cref{lem: algebraic Hopf invariant one}. To this end we consider the commutative square
\[\begin{tikzcd}
	{\Gamma^2_{\Daya}} & {\Sq_{\Daya}} \\
	\rlie & \tens
	\arrow[from=1-1, to=1-2]
	\arrow[from=1-1, to=2-1]
	\arrow["\mu", from=1-2, to=2-2]
	\arrow[from=2-1, to=2-2]
\end{tikzcd}\]
in $\Fun(\Gr_{\geq 1} \Mod_{\F_2}^\heartsuit, \Gr_{\geq 1} \Mod_{\F_2}^\heartsuit)$, where $\Sq_{\Daya}$ denotes the functor $V \mapsto V^{\Daya 2}$ and $\Gamma_{\Daya}^2 = (\Sq_{\Daya})^{\Sigma_2}$ the (graded) divided square; the left-hand vertical map is the inclusion of the second restricted Lie component, and sends
    \[ v^{\otimes 2} \mapsto \xi(v) \qandq v \otimes w + w \otimes v \mapsto [v,w]. \]
Animating (and shifting), we deduce the existence of a similar commutative square of endofunctors on $\Gr_{\geq 1} \Mod_{\F_2}^\conn$.
We remark that our convention demands that
    \[ \Sq_{\Daya} V = \Sigma(\Sigma^{-1} V)^{\otimes 2} = \Sigma^{-1} V^{\otimes 2}\] 
for $V \in \Gr_{\geq 1} \Mod_{\F_p}^\conn$, where $\otimes$ denotes the unshifted Day tensor product on $\Gr_{\geq 1} \Mod_{\F_2}$. In particular, when we evaluate on $V = \Sigma^{b+1} \F_2$, we obtain the commutative square
\[\begin{tikzcd}
	{\Lder \Gamma_{\Daya}^2(\Sigma^{b+1} \F_2)} & {\Sigma^{2b+1}\F_2[\cdot 2]} \\
	{\Lsphere{b+1}_{\F_2}} & {\Asphere{b+1}_{\F_2}}
	\arrow[from=1-1, to=1-2]
	\arrow[from=1-1, to=2-1]
	\arrow[from=1-2, to=2-2]
	\arrow[from=2-1, to=2-2]
\end{tikzcd}
\label{fig: square for identifying lambda with 6A} \numberthis \]
where $\Asphere{b}_{\F_2} \coloneqq \salg \Sigma^b \F_2$. The homotopy of free derived divided powers is well-known, and presented in a convenient form for our purposes in the unpublished notes \cite{bousfieldOperationsDerivedFunctors1967}; see also \cite{nuitenHomotopyOperationsHigher2026} for a more recent account. It may for example be read off from the derived exterior powers using the equivalence
    \[ \Lder \Gamma_{\Daya}^2(V) \simeq \Sigma^{-2}\Lder \Lambda_{\Daya}^2(\Sigma V) \]
due to Illusie (see \cite[Proposition~25.2.4.2]{sag}). In particular, there is a distinguished element
    \[ \gamma_{b}(\iota_{b+1}) \in \pi_{2b+1,2} \Lder \Gamma_{\Daya}^2(\Sigma^{b+1} \F_2), \]
for every $b \geq 0$: when $b \geq 1$ these are constructed in \cite[\S7]{cartanAlgebreDEilenbergMaclane1954} or \cite[\S4]{dwyerHomotopyOperationsSimplicial1980}, and when $b = 0$ we may take $\xi(\iota_1)$. We denote its image in $\pi_{2b+1, 2} \Lsphere{b+1}_{\F_2}$, or the adjoint map of Lie algebras, by $\lambda_{b}$. This agrees with the definition given in \cite{bousfieldModpLowerCentral1966} at the level of simplices by virtue of the commutative square \cref{fig: square for identifying lambda with 6A}, in which the top vertical map sends $\gamma_b(\iota_{b+1}) \mapsto \iota_{2b+1}$.
\end{constr}

\begin{remark}
At odd primes, one has instead maps
    \[  \lambda_{b-1} : \Lsphere{2pb}_{\F_p}[\cdot p] \to \Lsphere{2b+1}_{\F_p} \qandq \mu_{b-1} : \Lsphere{2pb+1}_{\F_p}[\cdot p] \to \Lsphere{2b+1}_{\F_p}. \]
We expect that these may be constructed similarly using the computation of $\Lder \Gamma_{\Daya}^p(\Sigma^{2b+1} \F_p)$, which may also be found \cite{bousfieldOperationsDerivedFunctors1967}. The $p$th divided power may be related to the $p$th Lie component by virtue of \cite[Theorem~1.2.5]{fresseHomotopySimplicialAlgebras2000}.
\end{remark}

\begin{remark}
As we will see, the $\lambda_b$ are candidates in $\sLie$ for Hopf maps in $\mathcal S_*^\conn$. This is well-known, see for example the main theorem of \cite{priddyHomotopyTheorySimplicial1970} (and attributed there to Quillen); the result we need is \cref{lem: algebraic Hopf invariant one}, which is slightly different to what Priddy proves. See also \cite{konovalovAlgebraicGoodwillieSpectral2026} for an application of the Hopf maps to the Goodwillie spectral sequence in $\sLie$.
\end{remark}

\begin{lem}[Algebraic Hopf invariant one] \label{lem: algebraic Hopf invariant one}
For any $b \geq 1$,
    \[ h_\alg \circ \lambda_{b} \simeq \id : \Lsphere{2b+1}_{\F_2}[\cdot 2] \to  \Lsphere{2b+1}_{\F_2}[\cdot 2].\]
\end{lem}

\begin{remark}
This demonstrates the drastic failure\footnote{or success, depending on one's disposition} of Hopf invariant one in $\sLie$. For example, it will be the case that the elements $\lambda_{b-1}$ lift from $\Lsphere b = \sphere b/\tau$ to $\gamma \sphere b/\tau^2$ only when $b = 2^j$, and to $\gamma \sphere b$ only when $b = 1, 2, 4$ or $8$.
\end{remark}

\begin{proof}
We showed in \cref{ex: Hopf invariant one bracket computation,ex: Hopf invariant one computation} that
    \[ h_\alg([x,y]) = x \otimes y + y \otimes x \qandq h_\alg(\xi(x)) = x^{\otimes p} \in \rlie(V^{\Daya p}) \]
on generators $x \in V$. The following diagram of functors $\Mod_{\F_2}^\heartsuit \to \Mod_{\F_2}^\heartsuit$ thus commutes:
\[\begin{tikzcd}
	{\Gamma_{\Daya}^2} & {\Sq_{\Daya}} \\
	\rlie & {\rlie \circ \Sq_{\Daya}}
	\arrow["i", from=1-1, to=1-2]
	\arrow["j"', from=1-1, to=2-1]
	\arrow["u", from=1-2, to=2-2]
	\arrow["{h_\alg}"', from=2-1, to=2-2]
\end{tikzcd}\]
where $i$ is the inclusion of fixed points, $j$ the inclusion of the second graded component, and $u$ the unit. Extending to $\Gr_{\geq 1} \Mod_{\F_2}^\conn$ and passing to adjoints, we deduce that the following square commutes for any $V$:
\[\begin{tikzcd}
	{\slie(\Lder \Gamma_{\Daya}^2 V)} & {\slie(V \Daya V)} \\
	{\slie(V)} & {\slie(V \Daya V)}
	\arrow["{\slie(i)}", from=1-1, to=1-2]
	\arrow["{j^\sharp}"', from=1-1, to=2-1]
	\arrow[no head, equals, from=1-2, to=2-2]
	\arrow["{h_\alg}"', from=2-1, to=2-2]
\end{tikzcd}\]
In particular, the composite $h_\alg \circ j^\sharp$ is a map of shifted Lie algebras. When $V = \Sigma^{b+1} \F_2$, this identifies $h_\alg \circ \lambda_{b}$ with the map induced on shifted Lie algebras by the composite
    \[ \Sigma^{2b+1} \F_2 \xrightarrow{\gamma_{b}(\iota_{b+1})} \Lder \Gamma^2_{\Daya}(\Sigma^{b+1} \F_2) \xrightarrow{i} \Sigma^{2b+1} \F_2, \]
which is the identity.
\end{proof}

Finally, we lift the previous results to the unrestricted setting.

\begin{prop}[\cite{bousfieldModpLowerCentral1966}, 5.2]
For $b \geq 2$, $\lambda_{b}$ lifts canonically along
    \[ \pi_{2b+1,2} \Lsphere{b+1}_\Z \otimes \F_2 \to \pi_{2b+1,2} \Lsphere{b+1}_{\F_2}, \]
to an element $\lambda_{b-1}$ satisfying $h_\alg \circ \lambda_{b} = \iota_{2b+1}[\cdot 2]$.
\end{prop}

\begin{proof}
For $b \geq 1$, the element $\gamma_b(\iota_{b+1})$ is in the image of the derived exterior power $\Lder \Lambda^2(\Sigma^{b+1} \F_2)$ (for example, this image is computed at all primes in \cite[Proposition~5.6 and Proposition~6.7]{bousfieldOperationsDerivedFunctors1967}). Note that there is a commutative diagram
\[\begin{tikzcd}
	{\Lambda^2} & {\Gamma^2} \\
	\lie & \rlie
	\arrow[from=1-1, to=1-2]
	\arrow[from=1-1, to=2-1]
	\arrow[from=1-2, to=2-2]
	\arrow[from=2-1, to=2-2]
\end{tikzcd}\]
in light of our standing assumption that all Lie algebras be totally isotropic. In particular, it follows that $\lambda_{b}$ lifts to the unrestricted Lie sphere so long as $b \geq 1$. The identity $h_\alg \circ \lambda_{b} \simeq \iota_{2b+1}[\cdot 2]$ may then be proven as in the previous lemma.
\end{proof}

\subsection{The algebraic EHP sequence} \label{sec: algebraic EHP}
In this section, we prove that the algebraic EHP sequence is fibre:

\begin{thm} \label{lem: algebraic EHP}
For any $b \geq 2$,
    \[ \Lsphere{b-1}_{\F_2} \xrightarrow{e} \Omega \Lsphere{b}_{\F_2} \xrightarrow{h_\alg} \Omega \Lsphere{2b-1}_{\F_2}[\cdot 2] \label{eqn: algebraic EHP sequence} \numberthis \]
is a \emph{split} fibre sequence in $\Gr_{\geq 1} \Mod_k^\conn$.
\end{thm}

Our proof is rather reminiscent of James' topological proof, with some noteable simplifications. Specifically, it follows from the results of the previous section that there is a map
    \[ \Lsphere{b-1} \to \fib(h_\alg). \]
We will prove that it is an equivalence by computing with Quillen homology, as defined in \cref{sec: homology for sLie}. The basic computation we will need is a Bott-Samelson theorem in $\sLie$, taking the following form:

\begin{prop} \label{lem: homology of Omega Lk}
Suppose that $\mathfrak g \in \sLie$ and $\cot(\mathfrak g)$ is free. Then
    \[ \aq_*(\Omega \Sigma \mathfrak g) \simeq \tensnu \aq_*(\mathfrak g). \]
\end{prop}

\begin{proof}
We write $\Sigma \mathfrak g$ as colimit of its bar resolution
    \[ \Sigma \mathfrak g = |\barcons(0, \mathfrak g, 0)|. \]
Pulling back along $0 \to \Sigma \mathfrak g$, we deduce by universality of sifted colimits in $\sLie$ that the top row in the following diagram is also a colimit diagram:
\[\begin{tikzcd}[column sep=small]
	\cdots & {(\mathfrak g \sqcup \mathfrak g) \times \Omega \Sigma \mathfrak g} & {\mathfrak g \times \Omega \Sigma \mathfrak g} & {\Omega \Sigma \mathfrak g} & 0 \\
	\cdots & {\mathfrak g \sqcup \mathfrak g} & {\mathfrak g} & 0 & {\Sigma \mathfrak g}
	\arrow[shift left, from=1-1, to=1-2]
	\arrow[shift right, from=1-1, to=1-2]
	\arrow[shift left=3, from=1-1, to=1-2]
	\arrow[shift right=3, from=1-1, to=1-2]
	\arrow[from=1-2, to=1-3]
	\arrow[shift left=2, from=1-2, to=1-3]
	\arrow[shift right=2, from=1-2, to=1-3]
	\arrow[from=1-2, to=2-2]
	\arrow[shift left, from=1-3, to=1-4]
	\arrow[shift right, from=1-3, to=1-4]
	\arrow[from=1-3, to=2-3]
	\arrow[from=1-4, to=1-5]
	\arrow[from=1-4, to=2-4]
	\arrow[from=1-5, to=2-5]
	\arrow[shift left, from=2-1, to=2-2]
	\arrow[shift right, from=2-1, to=2-2]
	\arrow[shift left=3, from=2-1, to=2-2]
	\arrow[shift right=3, from=2-1, to=2-2]
	\arrow[from=2-2, to=2-3]
	\arrow[shift left=2, from=2-2, to=2-3]
	\arrow[shift right=2, from=2-2, to=2-3]
	\arrow[shift left, from=2-3, to=2-4]
	\arrow[shift right, from=2-3, to=2-4]
	\arrow[from=2-4, to=2-5]
\end{tikzcd} \label{fig: Bott-Samelson simplicial object} \numberthis \]
Passing to Quillen homology and using K\"unneth, the latter corresponds via Dold-Kan to the chain complex
    \[ \cdots \to 0 \to \aq_*(\mathfrak g) \oplus \aq_*(\mathfrak g) \Daya \aq_*(\Omega \Sigma \mathfrak g) \xrightarrow{\delta} \aq_*(\Omega \Sigma \mathfrak g) \to 0 , \]
in which the differential is left multiplication: note that most simplices in the top row of \cref{fig: Bott-Samelson simplicial object} become degenerate on Quillen homology since $\aq_*(\mathfrak g^{\sqcup n} \times \Omega \Sigma \mathfrak g) \simeq \aq_*(\mathfrak g)^{\oplus n} \otimes^{\aug} \aq_*(\Omega \Sigma \mathfrak g)$. Thus $\delta$ is an isomorphism, which implies that the canonical map
    \[ \tensnu \aq_*(\mathfrak g) \to \aq_*(\Omega \Sigma \mathfrak g) \] 
is an equivalence.
\end{proof}

\begin{remark}
In particular, $\aq_*(\Omega \Lsphere{b})$ is freely generated by the image of $\iota_{b-1}$ under the unit map $e \colon \Lsphere{b-1} \to \Omega \Lsphere b$.
\end{remark}

Equipped with this computation, we proceed to prove that the algebraic EHP sequence is fibre.

\begin{proof}[Proof (\cref{lem: algebraic EHP}).]
We omit the decoration $\F_2$ throughout the proof. We consider the diagram
\[\begin{tikzcd}
	{\Omega \Lsphere{2b-1}[\cdot 2] \times \Lsphere{b-1}} & {\Lsphere{b-1}} & 0 \\
	0 & {\Lsphere{2b-1}[\cdot 2]} & {\Lsphere{b}}
	\arrow[from=1-1, to=1-2]
	\arrow[from=1-1, to=2-1]
	\arrow["\lrcorner"{anchor=center, pos=0.125, rotate=0}, draw=none, from=1-1, to=2-2]
	\arrow[from=1-2, to=1-3]
	\arrow["0"', from=1-2, to=2-2]
	\arrow[from=1-3, to=2-3]
	\arrow[from=2-1, to=2-2]
	\arrow["\lambda_{b-1}"', from=2-2, to=2-3]
\end{tikzcd} \label{fig: trivialisation of lambda} \numberthis \]
in which the left-hand square is cartesian, and the right-hand square is the canonical homotopy witnessing $\Sigma \Lsphere{b-1} \simeq \Lsphere{b}$.  We claim that the map
    \[ (e, \Omega \lambda_{b-1}) : \Lsphere{b-1} \times \Omega \Lsphere{2b-1}[\cdot 2] \to \Omega \Lsphere{b} \label{eqn: splitting Lb} \numberthis \]
induced by \cref{fig: trivialisation of lambda} is an equivalence. To prove the latter, it suffices by the Whitehead theorem to show that $(e,\Omega \lambda_{b-1})$ induces an equivalence on cotangent fibres. This follows from \cref{lem: homology of Omega Lk}: indeed, by that result we may identify $\aq_*(e,\Omega \lambda_{\lambda_{b-1}})$ with a map
    \[ e_* \otimes (\Omega \lambda_{b-1})_* : \Sigma^{b-1} R \otimes^\aug \widetilde R[e(\iota_{2b-2})][\cdot 2] \to \widetilde R[e(\iota_{b-1})]. \]
It is necessarily an equivalence, since $(\Omega \lambda_{b-1})_*$ is an algebra map and
    \[ e_* : \iota_{b-1} \mapsto e(\iota_{b-1}), \qquad (\Omega\lambda_{b-1})_* : e(\iota_{2b-2}) \mapsto e(\iota_{b-1})^2. \]

Given this, it is straightforward to deduce the fibre sequence \cref{eqn: algebraic EHP sequence}. Passing to underlying modules, we obtain an equivalence
    \[ (e, \Omega \lambda_{b-1}) : \Lsphere{b} \oplus \Omega \Lsphere{2b-1}[\cdot 2] \xrightarrow{\sim} \Omega \Lsphere{b}, \]
and the fibre sequence \cref{eqn: algebraic EHP sequence} follows since
    \[ h \circ \lambda_{b-1} \simeq \id \qandq h \circ e \simeq 0. \qedhere \]
\end{proof}

\begin{remark}
The proof also shows that there is a Hopf fibration sequence
    \[ \Lsphere{b-1} \xrightarrow{0} \Lsphere{2b-1}[\cdot 2] \xrightarrow{\lambda_{b-1}} \Lsphere{b} \label{eqn: wrong-way algebraic EHP} \numberthis \]
in $\sLie$, as proven in \cite[\S5.6]{bousfieldModpLowerCentral1966}. Indeed, since $\sLie$ is regular, the right-hand square in \cref{fig: trivialisation of lambda} is cartesian if and only if the total square is: that is, \cref{eqn: wrong-way algebraic EHP} is fibre if and only if the map $(e,\Omega \lambda_{b-1})$ is an equivalence.

\end{remark}

\begin{remark}
An even simpler proof would proceed by applying a Serre spectral sequence directly to the map $\lambda$: in that case, the $E_2$-page would read
    \[ \Sigma^{b} R \augtensor \aq_*(\fib(\lambda_{b-1})) \implies \Sigma^{2b-1} R, \]
from which it follows easily that $\fib(\lambda_{b-1})$ is a homology sphere. Setting up this spectral sequence seems a little more technical than the approach we have taken, but we expect it may be done; see \cite[Theorem~4.5.11]{konovalovKoszulDualitySimplicial2024} for a result in this direction.
\end{remark}

\subsection{The (proto)synthetic EHP sequence} \label{sec: protosynthetic EHP}
Next, we show that the protosynthetic Hilton-Hopf invariants on a sphere fit in protosynthetic EHP sequences. We again restrict attention to $k = \F_2$. We expect that the analogous results also hold for odd primes and in the unrestricted setting over $\Z_{(p)}$, at least once one makes the usual modifications to the EHP sequence.

\begin{defn}
Given $X \in \mathcal \Fil_{\geq 1} \mathcal S_*^\conn$, the \define{protosynthetic EHP sequence} is the sequence of filtered pointed spaces
    \[ \gamma X \xrightarrow{e} \Omega \gamma \Sigma X \xrightarrow{h} \Omega \gamma \Sigma X^{\Daya 2}, \]
where $h = h_\psyn^2$ and $e \colon \id \to \Omega \gamma \Sigma$ is the unit map for the adjunction $\gamma \Sigma \dashv \Omega \circ \forget$.
\end{defn}

We are finally in a position to prove that the protosynthetic EHP sequence is fibre:

\begin{thm}[Protosynthetic EHP sequence] \label{lem: Curtis EHP}
Suppose that $k = \F_2$. For $b \geq 2$, the sequence
    \[ \gamma \sphere{b-1} \xrightarrow{e} \Omega \gamma \sphere{b} \xrightarrow{h} \Omega \gamma \sphere{2b-1}[\cdot 2] \]
in $\Fil_{\geq 1} \mathcal S_*$ is $(2)$-locally fibre.
\end{thm}

\begin{proof}
We check that the protosynthetic EHP sequence is fibre after applying $\tau^{-1}$ and $(-)/\tau$. The former is the classical EHP sequence, defined as in \cite[Corollaries~4.4.3 and 4.4.7]{neisendorferAlgebraicMethodsUnstable2010} using the Hilton-Hopf invariants $\tau^{-1}h_\psyn = h_\cl$. The latter is \cref{lem: algebraic EHP}.
\end{proof}

A posteriori, we may compute the admissible basis for the lambda algebra and Curtis' formula for the algebraic Hilton-Hopf invariant.

\begin{defn}
We say that a tuple $I = (i_1, \dots, i_k)$ is \define{admissible} if $i_{r+1} \leq 2 i_r$ for each $r$. Given an admissible tuple $I$, we define the \define{admissible monomial} $\lambda_I \in \Lambda = \pi_{*,*} \End(\gamma \Sphere)$ inductively by $\lambda_{\varnothing} = 1$ and
    \[ \lambda_{(i_1, \dots, i_k)} = \lambda_{i_1} \circ \lambda_{(i_2,\dots, i_k)}. \]
\end{defn}

\begin{cor}[\cite{bousfieldModpLowerCentral1966}, Theorem~5.3] \label{lem: admissible basis}
Suppose $k = \F_2$. As an abelian group, $\Lambda^b$ is generated by monomials $\lambda_I$ for $I = (i_1, \dots, i_k)$ admissible and $i_1 < b$. With respect to this basis, the algebraic Hilton-Hopf invariant $h \colon \Lambda^{b} \to \Lambda^{2b-1}$ acts by
    \[ h(\lambda_I) = \left\{ \begin{array}{ll}
         \lambda_{(i_2, \dots, i_k)} & i_1 = b-1 \\
         0 & \text{otherwise} 
    \end{array} \right. \]
\end{cor}

\begin{proof}
On homotopy groups, the algebraic EHP sequence is a split exact sequence of $\F_p$-vector spaces. Therefore we have a splitting
    \[ \Lambda^{b}_{s,f} = \Lambda^{b-1}_{s-1,f} \oplus \lambda_{b-1} \Lambda^{2b-1}_{s, \lfloor f/2 \rfloor}. \]
Using $\Lambda^1 = \pi_* \Lsphere{1} = \F_2[\lambda_0]$, the result follows from this very degenerate EHP spectral sequence by double induction on $s$ and $f$.
\end{proof}

\begin{remark}
If $I = (i_1, \dots, i_k)$, we write $\ell(I) \coloneqq k$ and $d(I) \coloneqq \sum_j i_j$. Then $\lambda_I$ has bidegree $(s,f) = (d(I), 2^{\ell(I)})$ in $\Lambda$ and $(d(I) + b,2^{\ell(I)})$ in $\Lambda^b$.
\end{remark}

\subsubsection{The synthetic EHP sequence} \label{sec: synthetic EHP}

Having constructed the EHP sequence at the level of $E_1$-pages, we may apply d\'ecalage to obtain an EHP sequence for $E_2$-pages. To do so, we use a modern version of the Geometric Boundary Theorem:

\begin{thm} \label{lem: decalage and fibres}
Suppose given a fibre sequence $\Omega Z \xrightarrow{z} X \xrightarrow{x} Y \xrightarrow{y} Z$ in $\Fil \mathcal S_*$. If $y$ factors over $\tau$, then the sequence
    \[ \Omega^\dagger Z^\dagger = (\Omega Z)^\dagger \xrightarrow{z^\dagger} X^\dagger \xrightarrow{x^\dagger} Y^\dagger \]
is fibre.
\end{thm}

\begin{proof}
This is an easy consequence of a more refined result \cite[Theorem~2.17]{lawsonFilteredSpacesFiltered2024} describing the behaviour of d\'ecalage on pullbacks (\cref{app: decalage and fibres}). In \cite{morNoteUnstableDecalage2026}, we provide a model-independent proof of the first result.
\end{proof}

\begin{remark}
As mentioned in \cref{rem: synthetic spheres}, it is convenient to label the spheres in $\Syn$ to reflect the fact that it is a deformation based on an $E_2$-page. We also reiterate that we pass to successors along the \emph{multiplicative} enrichment of $\PSyn$ and the \emph{additive} Day convolution on $\Fil \mathcal S$. As such, the passage from $\PSyn$ to $\Syn$ involves a reindexing to match the Adams filtration $f = p^a$.
\end{remark}

\begin{defn}
For any prime $p$, define the \define{synthetic Hilton-Hopf invariant}
    \( h_\syn = h^p_\syn \coloneqq h^{p,\dagger}_\psyn \).
For spheres, this takes the form
    \[ h_\syn : \Omega^\dagger \nu \sphere b \rightsquigarrow \Omega^\dagger \nu \sphere{p(b-1)+1} [+1]. \]
\end{defn}

\begin{thm}[Synthetic EHP sequence] \label{lem: synthetic EHP}
For $b \geq 2$, the sequence
    \[ \Omega^\dagger \nu \sphere{b-1} \xrightarrow{e} \Omega^{\dagger, 2} \nu \sphere{b} \xrightarrow{h} \Omega^{\dagger, 2} \nu \sphere{2b-1}[+1] \]
in $\Syn$ is $(2)$-locally fibre. The synthetic EHP spectral sequence (SEHPSS) takes the form
    \[ E^1_{s,a,b} = \pi^\syn_{s+b, a-1} \nu \sphere{2b-1}_{(2)} \implies \pi^\syn_{s,a} \nu \Sphere_{(2)}, \label{eqn: explicit SEHPSS} \numberthis \]
with differentials $d^r_\syn$ of tridegree $(s,a,b) = (-1,1,-r)$. It is compatible with both the topological and algebraic EHP spectral sequences, in the following sense.
\begin{enumerate}
    \item There is a map from the synthetic EHP spectral sequence to the algebraic EHP spectral sequence, induced by the unit $\Omega X \to X\{\lambda\}$. Both maps
        \begin{align*}
            \pi^\syn_{s+b,a-1} \nu \sphere{2b-1}_{(2)} &\to \pi^\syn_{s+b, a-1} \nu \sphere{2b-1}_{(2)}/\lambda = E^2_{s+b,a-1}(\sphere{2b-1}), \\
            \pi^\syn_{s,a} \nu \Sphere_{(2)} &\to \pi^\syn_{s, a-1} \nu \Sphere_{(2)}/\lambda = E^2_{s,a}(\Sphere)
        \end{align*}
    send a class $\alpha$ to the permanent cycle $x$ detecting it.

    \item There is a map from the synthetic EHP spectral sequence to the topological EHP spectral sequence, induced by the unit $X \to \lambda^{-1} X$. Both maps
        \begin{align*}
            \pi^\syn_{s+b,a-1} \nu \sphere{2b-1}_{(2)} &\to \pi_{s+b} \sphere{2b-1}_{(2)} \otimes \Z[\tau^{\pm 1}], \\
            \pi^\syn_{s,a} \nu \Sphere_{(2)} &\to \pi_s \Sphere_{(2)} \otimes \Z[\tau^{\pm 1}]
        \end{align*}
    are given by algebraically inverting $\lambda$.
\end{enumerate}
\end{thm}

\begin{proof}
For the first claim, we wish to apply \cref{lem: decalage and fibres} to the $(2)$-local fibre sequence
    \[ \Omega \gamma \sphere{b-1} \xrightarrow{\Omega e} \Omega^2 \gamma \sphere{b} \xrightarrow{\Omega h} \Omega^2(\gamma \sphere{2b-1})[\cdot 2] \xrightarrow{-p} \gamma \sphere{b-1}. \label{eqn: log of Curtis EHP} \numberthis \]
Here $p$ is the boundary homomorphism; to show that \cref{eqn: log of Curtis EHP} induces a fibre sequence on d\'ecalage, we must show that $p$ factors over $\tau_\times$. It suffices to show that
    \[ p/\tau_\times \colon \Omega^2 (\gamma \sphere{2b-1})[\cdot 2]/\tau_\times \to \gamma \sphere{b-1}/\tau_\times \]
is null, or that the map
    \[ \Omega h/\tau_\times : \Omega^2 \gamma \sphere{b}/\tau_\times \to \Omega^2 \gamma \sphere{2b-1}[\cdot 2]/\tau_\times \]
admits a section. Such a section is provided by $\lambda_{b-1}$, which lifts to
    \[ \widetilde \lambda_{b-1} \in \pi_{2b-1, 2} \gamma \sphere{b}/\tau_\times = \pi_{2b-1} \gamma_2 \sphere{b}/\gamma_4 \sphere{b} = \pi_{2b-1,2} \gamma \sphere{b}/\tau^2 \] 
since $d^1 \lambda_{b-1} = 0$ for sparsity reasons. To see that $\widetilde \lambda_{b-1}$ is a section, note that any lift of $\iota_{2b-1}/\tau$ lifts further to a unit in $\pi_{2b-1,2}\sphere{2b-1}[\cdot 2] = \Z_{(2)}$. Passing to successors, we deduce the desired $(2)$-local fibre sequence
    \[ \Omega^\dagger \nu \sphere{b-1} \to \Omega^{\dagger, 2} \nu \sphere{b} \to \Omega^{\dagger,2} \nu \sphere{2b-1}[+1]. \]
The SEHPSS \cref{eqn: explicit SEHPSS} is associated to the resulting exact couple
\[\begin{tikzcd}[column sep = tiny]
	{\Omega^\dagger \nu \sphere{1}} & {\Omega^{\dagger,2} \nu \sphere{2}} & {\Omega^{\dagger,3} \nu \sphere{3}} & \cdots & {\Omega^{\dagger, \infty} \nu \Sphere} \\
	& {\Omega^{\dagger,2} \nu \sphere{3}[+1]} & {\Omega^{\dagger,3} \nu \sphere{5}[+1]} & \cdots
	\arrow[from=1-1, to=1-2]
	\arrow[from=1-2, to=1-3]
	\arrow[from=1-2, to=2-2]
	\arrow[from=1-3, to=1-4]
	\arrow[from=1-3, to=2-3]
	\arrow[from=1-4, to=1-5]
	\arrow[from=2-2, to=1-1]
	\arrow[from=2-3, to=1-2]
	\arrow[from=2-4, to=1-3]
\end{tikzcd}\]
where $\Omega^{\dagger, \infty} = \Omega^{\infty, \dagger} \colon (\PSyn \Sp)^\dagger \to \Syn$ is the successor of $\Omega^\infty$. The remaining items follow immediately from the identifications
    \[ \tau^{-1} h_\psyn = h_\cl \qandq h_\psyn/\tau = h_\alg. \qedhere \]
\end{proof}

This gives the foundations for a $C\tau$-formalism in the EHP spectral sequence. In \cite{morSyntheticSuspensionSequence2026} we use this to give elementary proofs of a large number of EHP differentials, reading them off the AEHPSS computed by machine in \cite{tangoraComputingHomologyLambda1985}.

%% file: Sections/Example.tex
We motivate our discussion of the synthetic EHP spectral sequence with an example illustrating the wealth of information it contains. Throughout, we refer to the \href{https://www.chrisvos.net/synthetic-ehp/}{charts} linked in \cref{introthm: basic EHP}; we recommend that the interested reader have these at hand for comparison.

\begin{remark}
We will assume familiarity with the usual dictionary relating synthetic bigraded stems to the Adams spectral sequence. Interpreted in this way, the $b$th row of the charts contains the entire UASS for $\sphere{2b-1}$. To keep the discussion readable, we omit most tildes; there is of course some abiguity in doing so, and we are more careful in \cite{morSyntheticSuspensionSequence2026}. Similarly, we will supress the Adams grading.
\end{remark}

\begin{remark}
Let us summarise the basic features of these charts, to orient the reader. We give here only a minimal dictionary needed to read the charts, defering further discussion to \cite{morSyntheticSuspensionSequence2026}.

The \verb|Category| menu toggles between the synthetic, algebraic and topological EHP spectral sequences; the following conventions apply equally to all. The horizontal axis displays stable stem $s$, and the vertical axis the birth filtration $b$; these are arranged so that the $s$ column of the $E^\infty$-page computes the associated graded of the EHP filtration on $\pi_{s,*} \nu \Sphere$ (or on $\pi_{s + b,*} \nu \sphere{b}$ when one truncates the SEHPSS by checking the \verb|Sphere| box). We display the spectral sequence in the second quadrant so that differentials and $\widetilde 2$-extensions take the familiar Adams form. The region below the dashed red curve is the Freudenthal range, and the region below the antidiagonal is empty for connectivity reasons. The naming scheme is essentially that described in \cite{behrensGoodwillieTowerEHP2012}, though we use $E^1$- or $E^2$-names to avoid certain ambiguities.

On the $E^1$-page, the cell $(s,b)$ displays a collection of generators for $\pi_{s+b,*-1} \nu \sphere{2b-1}$. Synthetically, each circle denotes a $\F_2[\lambda]$-module generator in the $2$-adic associated graded, with $\lambda$ the deformation parameter corresponding to the Adams $d_2$-differential. The line colour of a class indicates its torsion degree on the SEHPSS $E^1$-page, while the fill colour (if any) indicates what survives at $E^\infty$; we have used a standard colouring scheme, in agreement for example with the charts on Dan Isaksen's \href{https://isaksendan.github.io/images/Adamschart.pdf}{webpage} or in \cite[Appendix~A]{burklundBoundariesHighlyConnected2023}. Classes are connected by grey lines indicating $\widetilde 2$-multiplications on the $E^1$ and $E^\infty$-pages; the multiplicative information is at present far from being complete. EHP differentials follow the same colour scheme, so that for example a blue line joining $\alpha$ to $\beta$ indicates a synthetic differential $d^?(\alpha) = \lambda \beta$. In particular, all differentials displayed in black are algebraic (do not involve $\lambda$-multiplication), and are necessarily detected in the AEHPSS. Yellow lines involve hidden $\lambda$-extensions. 
\end{remark}

\begin{remark}
Note that a $\lambda$-torsion survivor on the $E^\infty$-page begets new $\lambda$-torsion classes on the $E^1$-page in later stems. This leads to some of the most interesting behaviours in the SEHPSS, allowing us to determine how far a given Adams differential desuspends.
\end{remark}

\begin{remark}
For purely notational purposes, we write $d^r$ for an (A/S/)EHP differential, and $d_r$ for an (un/stable) Adams differential.
\end{remark}

We now consider a number of classes related to the first Hopf invariant one differential $d_2(h_4) = h_0 h_3^2$, so as to give an extended example of how this plays out. We do not provide proofs, which will appear in \cite{morSyntheticSuspensionSequence2026}; our intention here is only to demonstrate the rich information present in these computations. One upshot of the discussion is that $\theta_4 \in \pi_{30} \Sphere$, which exists by the Adams spectral sequence computations of \cite{mahowaldDifferentialsAdamsSpectral1967}, is born only on $\sphere{23}$; this is in spite of the fact that $h_4^2$ exists already in $E_2(\sphere{16})$.

\begin{enumerate}
    \item The element $h_4 = [\lambda_{15}] \in H_{15,1} \Lambda$ is detected in the AEHPSS by the class $1[15]$ in cell $(15,15)$; in particular, it first appears on the UASS $E_2$-page for $\sphere{16}$. By Adams' solution of the Hopf invariant problem, this class does not survive the stable ASS; the target $h_0 h_3^2 \in H_{14} \Lambda$ is detected in the AEHPSS by $h_1h_3[6]$, and in particular has already been born on $\sphere{16}$. In the rest of the example, we will see how this stable information propagates through the SEHPSS to give interesting unstable information.
    \item In the SEHPSS, the first manifestation of the Hopf invariant one diffential is the following: since $h_4$ does not survive the ASS, $1[15]$ cannot survive the SEHPSS. Similarly, $h_0 h_3^2 \in \pi_{14,3} \nu \Sphere/\lambda$ lifts to $\nu \Sphere$, but only to a $\lambda$-torsion class. In fact, there is a SEHP differential $d^9(1[15]) = \lambda h_1h_3[6]$ which accounts for both. Topologically, one sees the EHP differential $d^9(1[15]) = \eta \nu[6]$, which violates the `expected' shift by one in Adams filtration.
    \item The generator $h_1h_3[6]$ \emph{does} survive the SEHPSS, and detects the class $h_0 h_3^2[b] \in \pi_{13 + 2b, *} \nu \sphere{2b-1}$ for $b \geq 4$; it is born $\lambda$-free, and becomes $\lambda$-torsion on $\sphere{16}$. One can observe this lifecycle by moving down the antidiagonal from $(14,0)$, or by toggling the \verb|ASS| button and shifting through spheres: indeed, one sees that the Hopf invariant one differential is born on $\sphere{16}$.
    \item Algebraically, the Kervaire invariant class $h_4^2 \in H_{30} \Lambda$ is detected by $h_4[15]$, hence again born on $\sphere{16}$. Synthetically, $h_4[15]$ was never born because $1[15]$ did not survive; in fact, this implies that $h_4^2$ does not survive on $\sphere{16}$. Truncating the SEHPSS to $\sphere{16}$ and looking in cell $(30,15)$ gives a good indication of what happened: while the algebraic dimension is nine, only six classes are born synthetically. On the other hand, the algebraic dimension in cell $(29,15)$ is five, and this agrees with the number of synthetic generators; of these, three are $\lambda$-power torsion, accounting for the three missing generators in $(30,15)$. Using sparsity and Adams filtration, we deduce that in the UASS for $\sphere{16}$, the unstable class detected by $h_0 h_3^2[15]$ (and named $h_0 h_3^2 \langle 15 \rangle$) was hit by a $d_2$ supported on $h_4^2$; in particular, $h_4^2$ dies on this sphere and hence $\theta_4$ has not yet been born.
    \item On the other hand, it is well-established that $\theta_4$ \emph{does} exist stably. In fact, $h_4^2 \in H_{53} \Lambda^{23}$ is detected by $\lambda h_1h_3[22]$; the latter survives the SEHPSS, though this requires some chasing. Indeed, there is an algebraic differential
        \[ d^{14}(h_1h_3[22]) = h_2^2h_4[8], \label{diff:h1h3[22]} \numberthis \]
    so that the bottom generator in the claimed degree dies; this also ensures that we only see $h_4^2$ once on the Adams $E_2$-page (detected, as above, by $h_4[15]$). The earlier differential
        \[ d^{8}(\lambda h_3^2[16]) = \lambda h_2^2 h_4 [8], \label{diff:lambdah3^2[16]} \numberthis \]
    detected in the SAHSS, ensures that the claimed class survives to detect $h_4^2$. In fact, the same class also detects $h_4^2$ stably. Topologically, the source of the differential killing $\nu \nu_4[8] = [h_2^2 h_4][8]$ has jumped from $h_1h_3[22]$ (algebraic) to $\sigma^2[16]$ (topological).
    \item Finally, what happened to the $\lambda$-torsion in stem $29$? The $\lambda$-torsion generator $h_0h_3^2[15]$ on $\sphere{16}$ dies on $\sphere{17}$, killed by an algebraic $d^1$ supported on $h_3^2[16]$. On the other hand, a new $\lambda$-torsion class is detected by $h_2^2 h_4[8]$, in light of the synthetic differential \cref{diff:lambdah3^2[16]} (whose domain has just been born). The latter is exactly the class killed by \cref{diff:h1h3[22]}, ensuring that this is a zero-sum game.
\end{enumerate}

While our data do not extend to the next Kervaire class, similar considerations \emph{are} applied to $\theta_5$ in forthcoming work of Baer-Balderrama-Isaksen. Their computations show that $\theta_5$, which again survives stably, supports a $d_2$ differential on $\sphere{30}$ and differentials of increasing length in certain other low dimensions $30 \leq b \ll \infty$. The SEHPSS method taken above gives a way to interpret such phenomena, and thereby a potential method to attack a question raised by the resolution of the Kervaire invariant problem: for a given $j > 6$, on which page does $\theta_j$ die? We thank Francis Baer for bringing to our attention this problem and its relation to the SEHPSS.

%% file: Sections/Algebraic_categories.tex

Throughout the document, we will make frequent use of the theory of sifted cocompletions. By an \define{algebraic category}, we will mean a category $\mathcal C$ generated under colimits by a small category $\mathcal C_0$ of compact projectives. Such categories have a number of good properties, stemming essentially from the fact that any statement involving only limits and sifted colimits holds in $\mathcal C$ if and only if it holds in $\mathcal S$. As an example, algebraicity ensures that $\mathcal C$ is \define{Barr exact} and hence has a good theory of co/connective morphisms. The relation between algebraicity and synthetic homotopy theory is well-established, especially in the unstable setting, for example in \cite{balderramaDeformationsHomotopyTheories2022,balderramaUnstableSyntheticDeformations2026Malcev,raksitDerivedCategoriesAlgebraizations2026}.

In this short section, we recall some facts about algebraic that will be useful in the main body of the text. Some of these may be found in the literature (for example, see \cite{ggn,haugsengAnalyticMonads$infty$operads2023}), while some are classical results in $1$-categorical algebra (where a standard reference is \cite{adamekAlgebraicTheoriesCategorical2010}) for which we are know of no $\infty$-categorical source.


\begin{defn}
Let $\mathcal C$ be a category. An object $C \in \mathcal C$ is \define{compact projective} if the functor $\Map(C, -) \colon \mathcal C \to \mathcal S$ preserves sifted colimits. The compact projectives span a full subcategory $\mathcal C^\cp \subset \mathcal C$, which is closed under finite coproducts and small if $\mathcal C$ is small or presentable. We will say that $\mathcal C$ is \emph{projectively generated} if the smallest subcategory of $\mathcal C$ that contains $\mathcal C^\cp$ and is closed under colimits is $\mathcal C$ itself. We will say that a category is \emph{algebraic} if it is presentable and projectively generated.

When $\mathcal C_0$ is an essentially small category, we write $\mathcal P_\Sigma(\mathcal C_0) \coloneqq \Fun^\times(\mathcal C_0\op, \mathcal S)$ for the category of product-preserving presheaves on $\mathcal C_0$, which is its cocompletion under sifted colimits. 
\end{defn}

\begin{ex}
If $\mathbf C$ is any $1$-category, its \define{animation} is the category
    \[ \Ani(\mathbf C) \coloneqq \mathcal P_{\Sigma}(\mathbf C^{1\cp}), \]
where $\mathbf C^{1\cp}$ is spanned by those objects $C$ for which $\Map(C,-)$ preserves filtered colimits and reflexive coequalisers. Thus by definition, $\Ani(\mathbf C)$ is algebraic.
\end{ex}

\begin{remark} \label{rem:conditions for the sifted cocompletion}
Suppose given a functor $f \colon \mathcal C_0 \to \mathcal D$, with $\mathcal C_0$ essentially small and $\mathcal D$ cocomplete. By \cite[Proposition~5.5.8.22]{htt}, the induced functor $\mathcal P_\Sigma(\mathcal C_0) \to \mathcal D$ is an equivalence precisely when the following requirements are satisfied:
\begin{enumerate}
    \item $f$ is fully faithful,
    \item objects in the essential image of $f$ are compact projective,
    \item the essential image of $f$ generates $\mathcal D$ under sifted colimits.
\end{enumerate}
In particular, a presentable category $\mathcal C$ is algebraic precisely when the canonical functor $\mathcal P_\Sigma(\mathcal C^\cp) \to \mathcal C$ is an equivalence.
\end{remark}

\begin{remark}
Note that $\mathcal C = \mathcal P_\Sigma(\mathcal{C}_0)$ has two universal properties \cite[Proposition~5.5.8.18]{htt}:
\begin{enumerate}
    \item If $\mathcal{D}$ has sifted colimits, then restriction is an equivalence
        \[ \Fun_\Sigma(\mathcal{C}, \mathcal{D}) \xrightarrow{\sim} \Fun(\mathcal{C}_0, \mathcal{D}) \]
    between functors out of $\mathcal C_0$ and functors out of $\mathcal C$ that preserve sifted colimits, which we denote $f \mapsto \Lder f$.
    
    \item If $\mathcal D$ is cocomplete, then restriction is an equivalence
        \[  \Fun^L(\mathcal C, \mathcal D) \xrightarrow{\sim} \Fun^{\sqcup}(\mathcal C_0, \mathcal D) \]
    between functors out of $\mathcal C_0$ that preserve finite coproducts, and cocontinuous functors out of $\mathcal C$. Since $\mathcal C$ is presentable, the latter are left adjoints, and we write $f_! \dashv f^*$ for the adjunction induced by $f \colon \mathcal C_0 \to \mathcal D$.
\end{enumerate}
\end{remark}

\begin{remark}
By the previous remark, we obtain a functor
    \[ \mathcal P_\Sigma : \Cat^{\sqcup} \to {\Pr}^L, \]
whose domain is the category of essentially small categories having finite coproducts, and functors preserving these. This functor is not fully faithful: any functor $f_!$ in its image preserves compact projectives. Equivalently (since the codomain is algebraic), $f^*$ preserves sifted colimits.
\end{remark}

\begin{defn}
An adjunction is \define{algebraic} if the right adjoint preserves preserves sifted colimits. In this case, we refer to the right (respectively left) adjoint as an \define{algebraic right (left) adjoint}.
\end{defn}

\begin{remark}
    \begin{enumerate}
        \item Suppose that $f \colon \mathcal C_0 \to \mathcal D_0$ preserves finite coproducts. If $f$ is essentially surjective, then the adjunction $f_! \dashv f^*$ is monadic. Indeed, the collection of functors $\Map(D,-)$ for $D \in \mathcal D_0$ is jointly conservative; taking $D = f_! C$ as $C \in \mathcal C_0$ varies shows that $f^*$ is conservative, since 
            \[ \Map(f_! C, -) \simeq \Map(C, f^*(-)). \]

        \item Unlike monadic left adjoints, algebraic left adjoints compose. We may therefore make the following definition:
    \end{enumerate}
\end{remark}

\begin{defn}
Define $\Al^L \subset \Pr^L_\omega$ to be the subcategory whose objects are the algebraic categories, and whose morphisms are the algebraic left adjoints.
\end{defn}
    
\begin{remark}
We will sometimes refer to essentially small categories $\mathcal C_0$ with finite coproducts as \define{algebraic theories}, and to functors preserving finite coproducts as \define{homomorphisms}. Note that this is opposite to what would usually be called a theory; we choose to work with the opposite because we think of taking models as operation of cocompleting a category of `free' objects.
\end{remark}

\begin{remark}
The category $\Al^L$ is closely related to the category $\mathfrak{AlgMnd}$ defined by Haugseng \cite[Definition~3.1.7]{haugsengAnalyticMonads$infty$operads2023}. In addition to the obvious difference in variance, Haugseng fixes a functor $S \to \mathcal C_0$ from a groupoid $S$ of `sorts' as part of the data of a theory. Its essential image is required to  generate under finite coproducts, so that by definition the objects of $\mathfrak{AlgMnd}$ are equipped with a monadic adjunction $\mathcal S_{/S} \rightleftarrows \mathcal C$.
\end{remark}

We note some closure properties of $\Al^L$. For $1$-categories, analogous statements are classical and proven in \cite{herrlichRegularCategoriesRegular1974} and \cite[\S6]{adamekAlgebraicTheoriesCategorical2010}.

\begin{lem} \label{lem: algebraic reflections}
Suppose that $\mathcal C$ is algebraic, and $\mathcal D \hookrightarrow \mathcal C$ is a reflective subcategory closed under sifted colimits. Then $\mathcal D$ is algebraic.
\end{lem}

\begin{proof}
By assumption, there is a left adjoint $L \colon \mathcal C \to \mathcal D$ to the inclusion. Since the inclusion preserves sifted colimits, $L$ preserves compact projectives; moreover, $L \mathcal C^\cp \subset \mathcal D^\cp$ generates. 
\end{proof}

\begin{lem} \label{lem: functor categories are algebraic}
If $\mathcal C$ is algebraic, then the following are also algebraic:
\begin{enumerate}
    \item $\Fun(K, \mathcal C)$ for any essentially small simplicial set $K$, \label{item: functor categories are algebraic}
    \item $\Fun^\times(\mathcal D, \mathcal C)$ for any essentially small category $\mathcal D$,
    \item $\mathcal C_{/C}$ for any $C \in \mathcal C$.
\end{enumerate}
\end{lem}

\begin{proof}
Write $\mathcal C \simeq \mathcal P_\Sigma(\mathcal C_0)$. For the first two items, we may identify each with a subcategory of
    \[ \Fun(K \times \mathcal C_0\op, \mathcal S). \]
Indeed, the first is equivalent to the subcategory of functors preserving finite products in the second argument, and the second to the subcategory preserving finite products in each argument. Appealing to \cref{lem: algebraic reflections}, we deduce that both are algebraic. For this, note that the subcategories in question are closed under limits and sifted colimits, since sifted colimits commute with finite products in $\mathcal S$.

For the final item, we claim that ${\mathcal C^\cp}_{/C}$ forms a set of compact projective generators. Generation is straightforward, since the forgetful functor $\mathcal C_{/C} \to \mathcal C$ is conservative. We conclude by showing that these objects are indeed compact projective, so suppose that $p \colon I \to \mathcal C_{/C}$ is a sifted diagram. Write $p_\infty \colon \colim C_i \to C$ for a colimit of $p$. Given $p_0 \colon C_0 \to C$ with $C_0 \in \mathcal C^\cp$, we have that $p_0$ is a compact projective object of $\mathcal C^{[1]}$ by \cref{item: functor categories are algebraic}. Using the description of the mapping space in a slice as a pullback, and universality of colimits in $\mathcal S$, it follows that $\Map(p_0, p_\infty) \simeq \colim \Map(p_0, p_i)$.
\end{proof}

\begin{remark}
Explicitly, a set of compact generators for $\Fun(K, \mathcal C)$ is given by the corepresentables
    \    \[ h^{k} \otimes C : k' \mapsto \Map_{\mathfrak C[K]}(k,k') \otimes C \]
where $k \in K$ and $C \in \mathcal C^\cp$ and $\otimes$ denotes the canonical tensoring over $\mathcal S$. On the other hand, the generators of $\Fun^\times(K, \mathcal C)$ are less explicit, being obtained by localising representable presheaves on $K\op \times \mathcal C_0$.
\end{remark}
    
\begin{ex} \label{ex: C^[1] cp}
Take $K = \Delta^1$. In this case,
    \[ h^0 \otimes C = (C \xrightarrow{\id} C) \quad \text{and} \quad h^1 \otimes C = (\varnothing \to C) \]
for $C \in \mathcal C^\cp$ form a set of generators. More generally, if $K$ is a poset then $\Fun(K, \mathcal C)$ is generated by compact projectives
    \[ h^k \otimes C : k' \mapsto \left\{ \begin{array}{ll}
        \varnothing & k > k' \\
        C & k \leq k'
    \end{array} \right. \]
with all nontrivial morphisms being identities.
\end{ex}

\begin{lem} \label{lem: tensor of algebraic categories is algebraic}
Let $\mathcal C$ and $\mathcal D$ be algebraic categories, and $\mathcal C \otimes \mathcal D$ their tensor product in $\Pr^L$. Then $\mathcal C \otimes \mathcal D$ is algebraic.
\end{lem}

\begin{proof}
Write $\mathcal C = \mathcal P_\Sigma(\mathcal C_0)$ and $\mathcal D = \mathcal P_\Sigma(\mathcal D_0)$. Then
\begin{align*}
    \mathcal C \otimes \mathcal D &\simeq \Fun^R(\mathcal C\op, \mathcal D) \\
    &\simeq \Fun^R(\mathcal P_{\Sigma}(\mathcal C_0)\op, \mathcal P_{\Sigma}(\mathcal D_0)) \\
    &\simeq \Fun^\times(\mathcal C_0, \Fun^\times (\mathcal D_0\op, \mathcal S)) \\
    &\simeq \Fun^{\times, \times}(\mathcal C_0\op \times \mathcal D_0 \op, \mathcal S) \subset \mathcal P( \mathcal C_0 \times \mathcal D_0)
\end{align*}
is the subcategory spanned by those presheaves that preserve finite products separately in each variable. This is closed under limits and sifted colimits in $\mathcal P(\mathcal C_0 \times \mathcal D_0)$, and is thus algebraic.
\end{proof}

\begin{ex}
If $\mathcal C$ is algebraic, then so is its prestablisation $\Sp^\cnv(\mathcal C) = \mathcal C \otimes \Sp^\cnv$: indeed, $\Sp^\cnv$ is algebraic by \cite[Proposition~B.8]{ggn}.
\end{ex}

\begin{lem} \label{lem: basechange of algebraic adjunctions}
Let $F \colon \mathcal C \to \mathcal D$ be an algebraic left adjoint between presentable \inftycats{}, and $\mathcal E$ an algebraic category. Then $F \otimes \mathcal E \colon \mathcal C \otimes \mathcal E \to \mathcal D \otimes \mathcal E$ is also algebraic.
\end{lem}

\begin{proof}
If $G$ denotes a right adjoint to $F$, then $F \otimes \mathcal E$ has right adjoint given by
    \[ \mathcal D \otimes \mathcal E \simeq \Fun^R(\mathcal E\op, \mathcal D) \xrightarrow{G \circ -} \Fun^R(\mathcal E\op, \mathcal C) \simeq \mathcal C \otimes \mathcal E. \]
Since $\mathcal E = \mathcal P_\Sigma(\mathcal E_0)$ is algebraic, we can further identify this with
    \[ \Fun^\times(\mathcal E_0\op, \mathcal D) \xrightarrow{G \circ -} \Fun^\times(\mathcal E_0\op, \mathcal C), \]
and we claim that this preserves sifted colimits. This is clear for postcomposition viewed as a functor $\Fun(\mathcal E_0\op, \mathcal D) \to \Fun(\mathcal E_0\op, \mathcal C)$, and sifted colimits in $\Fun^\times(\mathcal E_0, \mathcal D)$ are computed in $\Fun(\mathcal E_0, \mathcal D)$.
\end{proof}

From the previous two lemmas, we deduce:

\begin{cor}
The tensor product on $\Pr^L$ restricts to a tensor product on the subcategory $\Al^L$.
\end{cor}

\begin{remark}
The tensor product on $\Al^L$ seems to be related to the \emph{Kronecker tensor product} of Lawvere theories, as studied by Berman \cite{bermanHigherLawvereTheories2020} and classically by Freyd.
\end{remark}

\subsection{Regular categories}
In this short subsection, we recall the notion of \define{regularity}, as for example in \cite[\href{https://kerodon.net/tag/04TM}{04TM}]{kerodon} or \cite{stefanichDerived$infty$categoriesExact2023}.

\begin{defn}
An \inftycat{} $\mathcal C$ with finite limits is said to be 
    \define{regular} if it has geometric realisations of \v Cech nerves, and these are stable under base change: given a cartesian square
\[\begin{tikzcd}
	{X'} & X \\
	{Y'} & Y
	\arrow[from=1-1, to=1-2]
	\arrow["{f'}"', from=1-1, to=2-1]
	\arrow["\lrcorner"{anchor=center, pos=0.125}, draw=none, from=1-1, to=2-2]
	\arrow["f", from=1-2, to=2-2]
	\arrow[from=2-1, to=2-2]
\end{tikzcd}\]
    the comparison map $|\check C(f')| \to Y' \times_Y |\check C(f)|$ is an equivalence. 

        
A \define{regular functor} between regular \inftycats{} is one that preserves finite limits and geometric realisations of \v Cech nerves, and we write $\Fun^\reg(\mathcal C, \mathcal D) \subset \Fun(\mathcal C, \mathcal D)$ for the full subcategory spanned by regular functors. The (non-full) subcategory $\Cat_\reg \subset \Cat$ has objects the regular \inftycats{} and morphisms given by regular functors. The full subcategory $\Cat_\exact \subset \Cat_\reg$ is spanned by Barr exact \inftycats{}. 
\end{defn}


\begin{ex}
Any $\infty$-topos is regular, by the Giraud theorem.
\end{ex}

\begin{lem}
Any algebraic \inftycat{} is regular. Any algebraic right adjoint is regular. 
\end{lem}

\begin{proof}
The second claim is immediate, since an algebraic right adjoint preserves \emph{all} geometric realisations. For the first, we must check that
\begin{enumerate}
    \item $\mathcal C$ has finite limits and geometric realisations of \v Cech nerves,

    \item geometric realisations of \v Cech nerves are stable under base-change,

    \item groupoids are effective.
\end{enumerate}
The first point is clear since $\mathcal C$ is presentable. The second can be checked after mapping in any projective generator, whereupon it follows from universality of colimits in $\mathcal S$. Likewise for the third point, existence of a colimit for any groupoid $U_\bullet$ follows from presentability. To conclude, we need to check that the resulting extension $\overline U_\bullet \colon \Delta_+\op \to \mathcal C$ is right Kan extended from $\Delta_{+, \leq 0}\op$. Again this can be checked after mapping in a generator, and then follows from the fact that $\mathcal S$ is a topos.
\end{proof}

\begin{defn}
Let $\mathcal C$ be a regular \inftycat{}.
\begin{enumerate}
    \item A map $f \colon X \to Y$ in $\mathcal C$ is an \define{effective epimorphism} if $|\check C(f)| \xrightarrow{\sim} Y$.
    
    \item The \define{regular topology} on $\mathcal C$ is the Grothendieck topology in which a sieve is covering if and only if it contains an effective epimorphism.
\end{enumerate}
We write $\Sh_\reg(\mathcal C)$ for the \inftycat{} of sheaves in the regular topology. The regular topology is subcanonical, so that the Yoneda embedding $\mathcal C \to \mathcal P(\mathcal C)$ factors through $\Sh_\reg(\mathcal C)$.
\end{defn}

\begin{remark}
As for a topos, regularity allows for an inductive definition of \define{connectivity} for morphisms \cite[Definition~2.1.11]{stefanichDerived$infty$categoriesExact2023}.
\end{remark}

\begin{lem}
The regular Yoneda embedding creates small limits and geometric realisations of \v Cech nerves. In particular, every small regular category admits a regular embedding into a topos.
\end{lem}

\begin{proof}
Certainly the regular Yoneda embedding preserves small limits: this is also true for the usual Yoneda embedding. We next show that it preserves geometric realisations of \v Cech nerves, or equivalently effective epimorphisms. For this, suppose that $X \to Y$ is an effective epimorphism, and write $X_\bullet$ for its \v Cech nerve. For any regular sheaf $F$,
    \[ \Map(|yX_\bullet|, F) \simeq \lim \Map(y X_\bullet, F) \simeq \lim F(X_\bullet) \simeq F(Y) \simeq \Map(yY, F). \]
It also detects both classes, by fully faithfulness.
\end{proof}

For example, the following are immediate consequences:

\begin{lem} \label{lem: regular Yoneda}
Suppose that
\[\begin{tikzcd}
	{A'} & {B'} \\
	A & B
	\arrow["{f'}", from=1-1, to=1-2]
	\arrow["{g'}"', from=1-1, to=2-1]
	\arrow["g", from=1-2, to=2-2]
	\arrow["f"', two heads, from=2-1, to=2-2]
\end{tikzcd}\]
is a cartesian diagram in a regular category, and that $f$ is a regular epimorphism. If $g$ has either of the following properties, then so does $g'$:
\begin{enumerate}
    \item $g'$ is $n$-connective for some $n$,
    \item $g'$ is an equivalence.
\end{enumerate}
\end{lem}

\begin{proof}
The claim is true in a topos, by \cite[Proposition~6.5.1.16 and Lemma~6.2.3.16]{htt} respectively. However, the regular Yoneda embedding preserves and detects the class $n$-connective morphisms, by virtue of \cref{lem: regular Yoneda}.
\end{proof}

As a useful consequence we deduce the following converse to the pasting lemma, proven for regular $1$-categories for example in \cite[Lemma~1.15]{granIntroductionRegularCategories2021}. 
This is used only in the main text to relate \cref{lem: algebraic EHP} to the proof given in \cite{bousfieldModpLowerCentral1966}.

\begin{prop} \label{lem: regular pasting lemma}
Suppose given a diagram
\[\begin{tikzcd}
	{A'} & {B'} & {C'} \\
	A & B & C
	\arrow["{f'}", from=1-1, to=1-2]
	\arrow["a"', from=1-1, to=2-1]
	\arrow["{g'}", from=1-2, to=1-3]
	\arrow["b", from=1-2, to=2-2]
	\arrow["c", from=1-3, to=2-3]
	\arrow["f"', two heads, from=2-1, to=2-2]
	\arrow["g"', from=2-2, to=2-3]
\end{tikzcd} \label{fig: pasting lemma} \numberthis \]
in a regular category $\mathcal C$, where $f$ is a regular epimorphism. If the left and total squares are cartesian, then so is the right square.
\end{prop}

\begin{remark}
Recall that the usual pasting lemma asserts that the \emph{left} square is cartesian, assuming that the right and total squares are.
\end{remark}

\begin{proof}
Write
    \[ b' \colon B' \to B'' \coloneqq B \times_C C' \]
for the induced map; we will show that $b''$ is an equivalence by showing that this is the case in the topos $\Sh_\reg(\mathcal C)$, and here by showing that it is both $(-1)$-truncated and $0$-connective.

For connectivity, we note that there is a commutative square
\[\begin{tikzcd}
	{A''} & {B''} \\
	A & B
	\arrow["{f''}", from=1-1, to=1-2]
	\arrow["{\overline a}"', from=1-1, to=2-1]
	\arrow["{\overline b}", from=1-2, to=2-2]
	\arrow["f"', two heads, from=2-1, to=2-2]
\end{tikzcd} \label{eqn: pasting lemma }\]
where $a' \colon A' \xrightarrow{\sim} A'' \coloneqq A \times_C C'$ and $\overline a$ are defined similarly. This is cartesian by the usual pasting lemma, valid in any category. In particular $f''$, hence $f'' \circ a' \simeq b' \circ f'$, hence $b'$, is $0$-connective.

For truncatedness, we must show that the diagonal $\delta_{b'}$ is an equivalence \cite[Lemma~5.5.6.15]{htt}. Consider the following diagram:
\[\begin{tikzcd}[row sep = large, 
  ]
	{A'} & {A'\times_{A'}A'} & {A'} \\
	{B'} & {B' \times_{B''}B'} & {B''}
	\arrow["\delta_{a'}"', from=1-1, to=1-2]
	\arrow["{a'}", curve={height=-18pt}, from=1-1, to=1-3]
	\arrow["{f'}"', from=1-1, to=2-1]
	\arrow[from=1-2, to=1-3]
	\arrow[from=1-2, to=2-2]
	\arrow["{f''}", from=1-3, to=2-3]
	\arrow["\delta_{b'}", from=2-1, to=2-2]
	\arrow["{b'}"', curve={height=18pt}, from=2-1, to=2-3]
	\arrow[from=2-2, to=2-3]
\end{tikzcd}\]
The total square is cartesian, since both $f'$ and $f''$ are pulled back from $f$. The right-hand square is cartesian: this is universality of pullbacks, which is true for any $\mathcal C$ with pullbacks. By the usual pasting lemma we deduce that the left-hand square is cartesian. In particular, to prove that $\delta_{b'}$ is an equivalence, it suffices to show that $\delta_{a'}$ is so, since the middle vertical arrow $f' \times_{f''} f'$ is an essential epimorphism. However, this is clear: indeed, $a'$ was by assumption an equivalence.
\end{proof}

%% file: Sections/App_sseq.tex
Our definition of $\Syn$ from $\PSyn$ makes use of Lawson's theory of \emph{successor categories} \cite{lawsonFilteredSpacesFiltered2024}. In this section we recall some of its main properties; these are all proven either in \cite{lawsonFilteredSpacesFiltered2024} or in \cite{morNoteUnstableDecalage2026}.

\begin{warning}
Our conventions differ slightly from Lawson's. We will make the differences explicit in the course of the text.
\end{warning}

\subsection{Unstable d\'ecalage} \label{sec: E1 page of Dec}
The successor construction uses an unstable version of the \emph{d\'ecalage} functor of \cite{antieauSpectralSequencesDecalage2024,hedenlund_thesis}. Lawson gives both a point-set construction of unstable d\'ecalage and a `Beilinson t-structure' version; we will focus only on the latter, and its model-independent properties.

\begin{defn}
Suppose that $\mathcal C$ is Barr exact. For $w \in \Z$, say that $X \in \Fil \mathcal C$ is
\begin{enumerate}
	\item of \define{weight} $\geq w$ if for every $i$ the map $X(i) \to X(i-1)$ is $(w-i)$-connective, and define $(\Fil \mathcal C)^B_{\geq w} \subset \Fil \mathcal C$ to be the full subcategory spanned by such filtrations.
	\item of \define{weight} $\leq w$ if for every $i$ the map $X(i) \to X(i-1)$ is $(w-i)$-truncated, and define $(\Fil \mathcal C)^B_{\leq w}$ to be the full subcategory spanned such filtrations.
\end{enumerate}
The inclusions of these subcategories admit adjoints, respectively on the right and left. We denote the associated monads by $\tau_{\geq w}^B$ and $\tau_{\leq w}^B$.
\end{defn}

\begin{remark}
Our indexing conventions differ from Lawson's, but match those used in \cite{antieauSpectralSequencesDecalage2024}.
\end{remark}

\begin{defn}
Define $\dec : \Fil \mathcal C \to \Fil \mathcal C$ so that 
	\[ \dec(X)(w) = \tau_{\geq w}^B X(-\infty). \]
More precisely, $\dec$ is adjunct to the functor $\Z\op \to \Fun(\Fil \mathcal C, \mathcal C)$ sending
    \[ w \mapsto \left(\Fil \mathcal C \xrightarrow{\tau^B_{\geq w}} \Fil \mathcal C \xrightarrow{\ev_{-\infty}} \mathcal C \right) \]
and $w \leq w +1$ to the map induced by the connective cover $\tau_{\geq w+1}^B \to \tau_{\geq w}^B$.
\end{defn}

The following basic properties follow easily from the formula given in \cite{lawsonFilteredSpacesFiltered2024} for the Beilinson connective cover; see \cite[\S2]{morNoteUnstableDecalage2026} for proofs.

\begin{prop} \label{lem: Dec1 = 1Dec}
\begin{enumerate}
	\item There is a canonical equivalence
		\( \dec \circ [+1] \simeq [+1] \circ \dec, \)
	\item There is a canonical equivalence $\dec \circ \ins_i \simeq \tau_{\geq \star}(-)[i]$,
	\item (\cite[Proposition~3.15]{lawsonFilteredSpacesFiltered2024}) There is a canonical equivalence 
		\( \operatorname{\Omega^\infty} \circ \Dec \simeq \dec \circ \operatorname{\Omega^\infty}, \)
	where $\Dec$ denotes the functor constructed in \cite{antieauSpectralSequencesDecalage2024,hedenlund_thesis},
\end{enumerate}
\end{prop}

The `Beilinson t-structure' construction of d\'ecalage leads to the following expected result:

\begin{prop}[\cite{lawsonFilteredSpacesFiltered2024}, Proposition~4.5]
Decalage lifts to a lax symmetric monoidal functor
	\[ \dec : \Fil^{\Daya} \mathcal S \to \Fil^{\Daya} \mathcal S. \]
\end{prop}

The following is used implicitly in \cite{lawsonFilteredSpacesFiltered2024}:

\begin{lem} \label{lem: definition of alpha}
There is a distinguished natural transformation $\alpha \colon \id_{\Fil \mathcal C} \to \dec$ in $\Fun^{\mathrm{lax}}(\Fil \mathcal C, \Fil \mathcal C)$. For any $X$, the map $\alpha_X \colon X \to \dec X$ is an essential epimorphism.
\end{lem}

\begin{remark}
This differs from the stable setting, and indeed Lawson's formula uses triviality of $\mathcal S_{\leq -2}$. A classical analogue is the map $C_0 \to H_0$, which exists when $C_*$ is a chain complex concentrated in nonnegative degrees.
\end{remark}

\begin{proof}[Sketch.]
The natural transformation comes from the description of the Beilinson connective cover: this ensures that
	\[ (\tau_{\geq w}^B X)(n) = X(n) \]
for $n \geq w$, so that in particular there is a canonical map
	\[ X(w) \to (\dec X)(w) = \colim_n (\tau_{\geq w} X(n)) \qedhere \]
\end{proof}

The following theorem gives the key property of d\'ecalage: namely, it `turns the page' in the underlying spectral sequence. This should be compared to \cite[Lemma~4.9]{antieauSpectralSequencesDecalage2024}.

\begin{thm}[\cite{morNoteUnstableDecalage2026}] \label{app: E1 page of Dec}
If $X \in \Fil \mathcal S$, then there is a natural isomorphism
    \[ \pi_{s+w,w} (\dec X)/\tau = H^{-s}(\pi_{w-\bullet,\bullet} X/\tau, d^1), \]
compatible with differentials.
\end{thm}

\begin{remark}
In the statement, recall that we write $\pi_{s,a} (\dec X)/\tau \coloneqq \pi_{s-1,a} (\dec X)\{\tau\}$, without asserting that $(\dec X)/\tau$ deloops.
\end{remark}

\begin{remark}
Using the cubical set model for d\'ecalage, Lawson proves the closely related \cite[Theorem 2.13]{lawsonFilteredSpacesFiltered2024}, computing the homotopy groups of $\Dec X$ itself. The above result should also follow by combining this computation with a $\tau$-Bockstein spectral sequence argument. He also provides a sketch of \cref{app: E1 page of Dec} in the stable setting.
\end{remark}


Using \cref{app: E1 page of Dec}, one may describe the behaviour of d\'ecalage on pullbacks. The following result (and the corollary after it) is reminiscent of the following familiar property of synthetic spectra: the synthetic analogue does not preserve \emph{all} fibre sequences, but it does preserve those that induce short exact sequences on homology.

\begin{thm}[\cite{lawsonFilteredSpacesFiltered2024}, Theorem~2.17] \label{app: decalage and pullbacks}
Fix a square in $\Fil \mathcal S$ as below:
\[\begin{tikzcd}
	{X'} & X \\
	{Y'} & Y
	\arrow["p", from=1-1, to=1-2]
	\arrow["{f'}"', from=1-1, to=2-1]
	\arrow["f", from=1-2, to=2-2]
	\arrow["q"', from=2-1, to=2-2]
\end{tikzcd} \label{fig: square for decalage of pullbacks app} \numberthis \]
If the square below left is cartesian, then so is the square below right.
\[\begin{tikzcd}
	{X'} & X \\
	{Y'} & {Y[1]}
	\arrow["p", from=1-1, to=1-2]
	\arrow["{f'}"', from=1-1, to=2-1]
	\arrow["{\tau \circ f}", from=1-2, to=2-2]
	\arrow["{\tau \circ q}"', from=2-1, to=2-2]
\end{tikzcd} \qquad
\begin{tikzcd}[column sep=small]
	{\dec(X')} & {\dec(X)} \\
	{\dec(Y')} & {\dec(Y)}
	\arrow["p", from=1-1, to=1-2]
	\arrow["{f'}"', from=1-1, to=2-1]
	\arrow["f", from=1-2, to=2-2]
	\arrow["q"', from=2-1, to=2-2]
\end{tikzcd}
\label{fig: comparison of cartesian squares for decalage of pullbacks app} \numberthis \]
\end{thm}

Again, we offer in \cite{morNoteUnstableDecalage2026} a model-independent proof. We will only explain how the result implies the following (possibly more familiar) corollaries:

\begin{cor} \label{app: decalage and fibres}
Suppose that $X \in \Fil \mathcal S_*$.
\begin{enumerate}
    \item There is a canonical equivalence $\dec(\Omega X) \simeq \Omega \dec(X)[-1]$, \label{item: decalage and loops}

    \item Suppose given a fibre sequence $\Omega Z \xrightarrow{z} X \xrightarrow{x} Y \xrightarrow{y} Z$. If $y$ factors over $\tau$, then the sequence
        \[ \dec(\Omega Z) \xrightarrow{\dec(z)} \dec(X) \xrightarrow{\dec(x)} \dec(Y) \]
	is fibre.
    \label{item: decalage and fibres}
\end{enumerate}
\end{cor}

\begin{remark}
Item \Cref{item: decalage and fibres} uses only the \emph{property} that $y$ factors, not a choice of factorisation. The implicit nullhomotopy of $\dec(x) \circ \dec(z)$ is just the d\'ecalage of that for $x \circ z$.
\end{remark}

\begin{proof}
Item \Cref{item: decalage and loops} is already implicit in the proof of \cref{app: decalage and pullbacks}, and may be deduced explicitly by setting $X = Y' = 0$. For \cref{item: decalage and fibres}, consider the diagram
\[\begin{tikzcd}
	{\Omega Z} & X & 0 \\
	0 & Y & Z
	\arrow["z", from=1-1, to=1-2]
	\arrow[from=1-1, to=2-1]
	\arrow[from=1-2, to=1-3]
	\arrow["x", from=1-2, to=2-2]
	\arrow[from=1-3, to=2-3]
	\arrow[from=2-1, to=2-2]
	\arrow["y"', from=2-2, to=2-3]
\end{tikzcd}\]
in which both squares are cartesian. Since $y/\tau \simeq 0$, we may choose a factorisation $y \simeq \tau \circ \widetilde y$. By \cref{app: decalage and pullbacks}, the outer and righthand squares below are cartesian:
\[\begin{tikzcd}
	{\dec(\Omega Z)} & {\dec(X)} & 0 \\
	0 & {\dec(Y)} & {\dec(Z[-1])}
	\arrow["{\dec(z)}", from=1-1, to=1-2]
	\arrow[from=1-1, to=2-1]
	\arrow[from=1-2, to=1-3]
	\arrow["{\dec(x)}", from=1-2, to=2-2]
	\arrow[from=1-3, to=2-3]
	\arrow[from=2-1, to=2-2]
	\arrow["{\dec(\widetilde y)}"', from=2-2, to=2-3]
\end{tikzcd} \]
Hence by the pasting lemma, the lefthand square is cartesian too.
\end{proof}

\subsection{Successor categories} \label{sec: successor categories}
Following \cite{lawsonFilteredSpacesFiltered2024}, we apply the results of \cref{sec: E1 page of Dec} to define the successor of a $\Fil \mathcal S$-enriched category. 

\begin{constr}
Suppose that $\mathcal C$ is a $\Fil \mathcal S$-enriched category. We define a category $\mathcal C^\dagger$, called its \define{successor}, having the following informal description: $\mathcal C^\dagger$ has the same space of objects, and we write $X^\dagger \in \mathcal C^\dagger$ for $X \in \mathcal C$ viewed as an object of $\mathcal C^\dagger$. The $\Fil \mathcal C$-enrichment is described by the formula
	\[ \enrMap(X^\dagger,Y^{\dagger}) = \dec \enrMap(X,Y). \]
More precisely, consider the (very large) category $\widehat{\Cat}_{\Fil \mathcal S}$ of large $\Fil \mathcal S$-enriched categories. We define a functor
	\[ (-)^\dagger \coloneqq \dec_! \colon \widehat{\Cat}_{\Fil \mathcal C} \to \widehat{\Cat}_{\Fil \mathcal C} \]
by using functoriality of the constructions in \cite{gepnerEnriched$infty$categoriesNonsymmetric2015,heineEquivalenceEnriched$infty$categories2023} to transfer the enrichment along the lax symmetric monoidal functor $\dec$ (see also \cite[Appendix~C]{heyer$6$FunctorFormalismsSmooth2024}, and especially Lemma~C.3.3 therein). Moreover, the natural transformation $\alpha \colon \id \to \dec$ gives rise to a natural transformation 
	\[ \alpha_! \colon \id_{\widehat{\Cat}_{\Fil \mathcal S}} \to (-)^\dagger, \] 
hence an enriched functor $\alpha_{\mathcal C} \colon \mathcal C \to \mathcal C^\dagger$ for any $\mathcal C \in \widehat{\Cat}_{\Fil \mathcal S}$.
\end{constr}

\begin{remark}
Unwinding definitions gives the following further properties:
\begin{enumerate}
	\item For any $X, Y \in \mathcal C$ we have
		\[ \Map(X^\dagger, Y^\dagger) = \ev_{-\infty} \tau_{\geq 0}^B \enrMap(X,Y). \]
	\item If $F \colon \mathcal C \to \mathcal D$ is a $\Fil \mathcal S$-enriched functor, the functor $F^\dagger$ acts on objects as $F^\dagger(X^\dagger) = F(X)^\dagger$.
	\item The functor $\alpha_{\mathcal C}$ acts on objects as $X \mapsto X^\dagger$, and applies $\alpha$ on mapping objects. In particular, the induced map $\pi_0 \Map(D,D') \to \pi_0 \Map(D^\dagger, D'^\dagger)$ is onto.
\end{enumerate}
\end{remark}

\begin{remark}
Our notation diverges here from \cite{lawsonFilteredSpacesFiltered2024}, in a potentially confusing way. To emphasise the relation to the stable d\'ecalage functor, we have used $\Dec X$ for what he calls $X^\dagger$. Furthermore, Lawson does not distinguish between objects of $\mathcal D$ and $\mathcal D^\dagger$, which has been a source of confusion for the author; we find it illuminating to write $X^\dagger \in \mathcal D^\dagger$ so as to disambiguate, although this clashes with his notation.
\end{remark}

\begin{prop}[\cite{lawsonFilteredSpacesFiltered2024}, Proposition~7.12]
Suppose that $F \colon \mathcal D \to \mathcal E$ admits a $\Fil \mathcal S$-enriched right adjoint $G$. Then $G^\dagger$ is a $\Fil \mathcal S$-enriched right adjoint of $F^\dagger$.
\end{prop}

From the interaction of d\'ecalage with limits, one deduces the properties of the successor construction:

\begin{lem}[\cite{lawsonFilteredSpacesFiltered2024}, \S5.5-7] \label{app: successor and colimits}
Let $\mathcal C \in \LMod_{\Fil \mathcal S}(\Pr^L)$. There are canonical equivalences
\begin{itemize}
	\item $\coprod_I X_i^\dagger \xrightarrow{\sim} (\coprod_I X_i)^\dagger$ for any set $I$ and $X_i \in \mathcal C$,
	\item $X^\dagger \sqcup_{Z^\dagger} Y^\dagger \xrightarrow{\sim} (X \sqcup_{Z[-1]} Y)^\dagger$ for any span $X \leftarrow Z \to Y$,
	\item $(\prod_I X_i)^\dagger \xrightarrow{\sim} \prod_I X_i^\dagger$ for any set $I$ and $X_i \in \mathcal C$,
	\item $(X \times_{Z[+1]} Y)^\dagger \xrightarrow{\sim} X^\dagger \times_{Z^\dagger} Y^\dagger$ for any cospan $X \to Z \leftarrow Y$.
\end{itemize}
Moreover, these are also $\Fil \mathcal S$-enriched (co)limits. In particular, the following are preserved by $F^\dagger$ whenever they are preserved by $F$:
\begin{itemize}
	\item (enriched) coproducts,
	\item (enriched) pushouts,
	\item (enriched) products,
	\item (enriched) pullbacks.
\end{itemize}
Thus if $F$ is (co)continuous, so is $F^\dagger$.
\end{lem}

\begin{cor} \label{app: successor and fibres}
Suppose that $\mathcal C \in \LMod_{\Fil \mathcal S}(\Pr^L)$.
\begin{enumerate}
    \item Suppose that $X \in \mathcal C$. There are canonical equivalences
		\[ \Omega^\dagger X^\dagger = (\Omega X)^\dagger \simeq \Omega(X^\dagger)[-1] \qandq \Sigma^\dagger X^\dagger = (\Sigma X)^\dagger \simeq \Sigma(X^\dagger)[+1]. \label{item: successor and loops} \]

    \item \label{item: successor and fibres}
	Suppose given a fibre sequence $\Omega Z \xrightarrow{z} X \xrightarrow{x} Y \xrightarrow{y} Z$. If $y$ factors over $\tau$, then there is a fibre sequence
        \[ (\Omega Z)^\dagger \xrightarrow{z^\dagger} X^\dagger \xrightarrow{x^\dagger} Y^\dagger. \]

    \item \label{item: successor and cofibres}
	Suppose given a cofibre sequence $X \xrightarrow{x} Y \xrightarrow{y} Z \xrightarrow{z} \Sigma X$. If $x$ factors over $\tau$, then there is a cofibre sequence
        \[ Y^\dagger \xrightarrow{y^\dagger} Z^\dagger \xrightarrow{z^\dagger} (\Sigma X)^\dagger. \]
    
\end{enumerate}
\end{cor}